\documentclass[11pt]{article}
\usepackage{bbm}
\usepackage{mathrsfs}
\usepackage{amsfonts}
\usepackage{amssymb}
\usepackage{amssymb,amsmath,amsthm, amsfonts}
\usepackage{indentfirst}
\usepackage{titlesec}
\usepackage{geometry}
\usepackage{cite}
\usepackage{verbatim}

\makeatletter
\@addtoreset{equation}{section}
\newtheorem{theorem}{Theorem}[section]

\newtheorem{example}[theorem]{Example}
\newtheorem{lemma}[theorem]{Lemma}
\newtheorem{remark}[theorem]{Remark}
\newtheorem{definition}[theorem]{Definition}
\newtheorem{proposition}[theorem]{Proposition}

\makeatother

\titleformat*{\section}{\large\bfseries}
\titleformat*{\subsection}{\normalsize\bfseries}
\def\sqr#1#2{{\vcenter{\vbox{\hrule height.#2pt
              \hbox{\vrule width.#2pt height#1pt \kern#1pt \vrule width.#2pt}
              \hrule height.#2pt}}}}
\def\3n{\negthinspace \negthinspace \negthinspace }
\def\2n{\negthinspace \negthinspace }
\def\1n{\negthinspace }

\def\={\buildrel \triangle \over =}

\def\max{\mathop{\rm max}}

\def\exp{\mathop{\rm exp}}
\def\sup{\mathop{\rm sup}}
\def\inf{\mathop{\rm inf}}

\def\({\Big (}
\def\){\Big )}
\def\[{\Big[}
\def\]{\Big]}
\def\be{\begin{equation}}

\def\ee{\end{equation}}

\def\square#1{\vbox{\hrule\hbox{\vrule height#1%
     \kern#1\vrule}\hrule}}
\def\rectangle#1#2{\vbox{\hrule\hbox{\vrule height#1%
     \kern#2\vrule}\hrule}}

\font\tenbb=msbm10 \font\sevenbb=msbm7 \font\fivebb=msbm5

\newfam\bbfam
\scriptscriptfont\bbfam=\fivebb \textfont\bbfam=\tenbb
\scriptfont\bbfam=\sevenbb

\begin{document}

\title{Mean-field approximation under $G$-expectation}
 \author{Rainer Buckdahn$^{1,2}$,\,\, Juan Li$^{3,1,\ast,\dagger}$,\,\, Shige Peng$^{1,4}$,\,\, Wei Peng$^{3,\dagger}$ \\
	{$^1$\small  Research Center for Mathematics and Interdisciplinary Sciences, Shandong University,}\\
	{\small Qingdao 266237, P. R. China.}\\
{\small $^2$Laboratoire de Math\'{e}matiques de Bretagne Atlantique, Univ Brest, }\\
{\small UMR CNRS 6205, 6 avenue Le Gorgeu, 29200 Brest, France.}\\
{$^3$\small  Shandong Province Key Laboratory of Financial Risk, School of Mathematics and Statistics,}\\
{\small Shandong University, Weihai, Weihai 264209, P. R. China.}\\
{$^4$\small  School of Mathematics, Shandong University, Jinan 250100, P. R. China.}\\	
 {\small{\it E-mails:  rainer.buckdahn@univ-brest.fr; juanli@sdu.edu.cn;
 		peng@sdu.edu.cn; wei.peng@mail.sdu.edu.cn.}}
 \date{December 4, 2026}}
\renewcommand{\thefootnote}{\fnsymbol{footnote}}
\footnotetext[1]{Juan Li is supported by the Key R and D Program of Shandong Province, P.R.China [No. 2026CXPT234], and supported by the NSF of P.R.China [Nos. W2511002, 12031009], the NSF of Shandong province [No.ZR2023ZD35].
}
\footnotetext[2]{Corresponding authors.}
\maketitle
%\begin{CJK*}{GBK}{song}
% inline
% environment
\noindent\textbf{Abstract.}
In this paper, we study by a purely stochastic approach two different models of  large stochastic  systems of
individuals of  different generations with interaction in the framework of Peng's $G$-expectation.
In the first model the coefficients of the system depend on  the empirical measure of the dynamics of the individuals,
and in the second one the coefficients depend on the distribution of  the empirical measure under $G$-expectation.
By using the mean-field theory and  the $G$-expectation theory, we introduce two novel types of mean-field stochastic differential equations driven by a $G$-Brownian motion with the objective to characterize under uncertainty of the underlying probability the limit behavior of large systems of individuals of different generations.

\vskip 0.5cm

%\noindent AMS subject classifications. 60H10, 60K35


\vskip 1cm
%\newpage
\section{Introduction.}
The present paper is situated at the interface of mean-field approximation and mean-field SDEs on the one hand and Peng's theory of $G$-expectation, and here, in particular, Peng's law of large numbers \cite{P19-1}  and further going studies by Song \cite{S21} on the other hand.
While classical mean-field approaches are formulated under a fixed probability measure and make systematic use of the linearity of the expectation and, related with, the absence of chronology in the definition of independence of a sequence of random variables, as well as the classical law of large numbers,
the $G$-expectation as a kind of worst-case expectation in models with uncertainty of the underlying probability measure is sublinear. It has as consequence that the independence in Peng's sense of a sequence of random variables $\xi_n,$ $n\geq1$, has a chronological character: The independence of a random variable $\xi_n$ of a random vector $(\xi_1,\ldots,\xi_{n-1})$, for $n\ge2,$ excludes the converse independence, i.e., that of $(\xi_1,\ldots,\xi_{n-1})$ of $\xi_n$, apart from very special cases. This chronology in the independence of sequences of random variables and the sublinearity of the $G$-expectation change radically the nature of mean-field approximation.

Mean-field stochastic differential equations (MF-SDEs in short), also known as McKean-Vlasov SDEs, were introduced by Kac \cite{Kac1956} in 1956.
Recently, the seminal work of Lasry and Lions \cite{LL07} on mean-field games, motivated by applications in economics, finance, and game theory, has given novel impulses to this area and led to a dynamical development of the research on different related topics. For example, in mean-field approximation \cite{BDLP2009,GV17, F21},
stochastic optimal control \cite{L2012,BLM1,BLM2}, and partial differential equations \cite{RJSC2017,K1995,L2018}.
Notably, Buckdahn, Li et al.  \cite{BDLP2009, BLP2009} introduced the theory of mean-field backward SDEs.

On the other hand, motivated by measuring risk and other financial problems with volatility uncertainty, Peng \cite{P04} was the first to propose a theory of consistent nonlinear expectation. Based on this pioneering work, Peng \cite{P07, P08} constructed a  time-consistent
sublinear expectation space $(\Omega_{T},L_{ip}(\Omega_{T}),\mathbb{\hat{E}},(\mathbb{\hat{E}}_{t})_{t\in [0,T]})$, called ${G}$-expectation space,
which is a generalization of a probability space. In this $G$-expectation framework, he introduced the related $G$-normal distribution,  which plays the same important role in the theory of sublinear expectation as that of normal distribution in the classic probability theory. He also introduced a new type of Brownian motion called $G$-Brownian motion and developed the stochastic calculus with respect to this $G$-Brownian motion. The $G$-Brownian motion generalizes non-trivially the classical one. For instance, the quadratic variation process  of a $G$-Brownian motion is no longer a deterministic process, but a stochastic process with independent increments  in Peng's sense. Since the seminal works by Peng, a lot of researchers have been working on the extension of his results to different aspects of the $G$-stochastic analysis (see \cite{BM25, BHL25,HJ16,HTW22} and the references therein).
 
As a theoretical foundation within the framework of $G$-expectation, Peng \cite{P19-1} established the  law of large numbers  and the central limit theorem under $G$-expectation. These limit theorems identify the limiting distributions arising from repeated observations of independent events when the mean or the variance is uncertain and not characterized by a single probability measure. Subsequently, Fang and Peng et al. \cite{FPSM19} established a new law of large numbers and a new central limit theorem with rate of convergence under the sublinear expectation. Recently, Song \cite{S21} obtained an error estimate of Peng's law of large numbers by using Stein's method. These works are fundamental in our derivation of the limiting equation and the establishment of convergence rates in the present paper.

The objective of the present paper is to investigate two different models of  large stochastic systems of individuals of different generations
with interaction in the framework of $G$-expectation. By using the mean-field theory and tools of the $G$-expectation theory,
we introduce two novel types of mean-field $G$-SDEs to characterize the limit behavior of individuals. More precisely, given a sequence of $G$-Brownian motions $B^i,$
$i\ge1,$ independent in Peng's sense,
we first consider systems where the behavior of every individual depends  on the interaction
$\overline{X}^N_t:=\frac{1}{N}\sum_{j=1}^N{X_t^{j,N}}=\int_{\mathbb{R}}xdm^N_t(x)$, where $m^N_t:=\frac{1}{N}\sum_{ j=1}^N\delta_{X_t^{j,N}}$  denotes the empirical measure. In view of the chronological structure inherent in Peng's notion of independence (see Remark \ref{re-mot}), we investigate the following system:
\begin{equation}\label{intro-1}
    \begin{aligned}
    	X_t^{i,N}=x&+\int_0^tb(s,\hat{\mathbb{E}}[\varphi(\overline{X}^N_s)|B^1,\cdots,B^i])ds\\
    	&
    	+\int_0^t\sigma(s,X_s^{i,N},\hat{\mathbb{E}}[\psi(\overline{X}^N_s)|B^1,\cdots,B^i])dB^i_s,~t\in[0,T],~1\le{i}\le{N},
    \end{aligned}
\end{equation}
where $b:[0,T]\times\mathbb{R}\to\mathbb{R}$, $\sigma:[0,T]\times\mathbb{R}^2\to\mathbb{R}$ and $\varphi,~\psi:\mathbb{R}\to\mathbb{R}$ are given deterministic functions.
To establish the well-posedness of system \eqref{intro-1}, we introduce the conditional $G$-expectation $\hat{\mathbb{E}}[\cdot|B^1,\cdots,B^i]$
and the corresponding $G$-It\^{o} integral $\int_0^t\cdot~{d}B^i_s$, and we derive several useful properties of these objects (see Subsection \ref{sec3-1}).
The conditional $G$-expectation $\hat{\mathbb{E}}[\cdot|B^1,\cdots,B^i]$ expresses that the $i$-th individual's dynamics $X^{i,N}$ in this system depends directly on those of the individuals of the preceding generations $1\leq j\leq i$, but those of the future individuals $i+1\leq j\leq N$ enter only through the conditional expectation $\hat{\mathbb{E}}[\cdot|B^1,\cdots,B^i]$ knowing the past. Based on these results, we prove that the limit equation  to system \eqref{intro-1}, as $N\to\infty$, is the mean-field SDE driven by a $G$-Brownian motion:
\begin{equation*}
	\begin{aligned}
		X_t^i=x+\int_0^t b(s,\varphi(\hat{\mathbb{E}}[X_s^i]))ds+\int_0^t \sigma(s,X_s^i,\psi(\hat{\mathbb{E}}[X_s^i]))dB^i_s,\ t\in[0,T],\ i\geq1.
	\end{aligned}
\end{equation*}
When the coefficients depend directly on the empirical measure $m^N_t=\frac{1}{N}\sum_{ j=1}^N\delta_{X_t^{j,N}}$, an interesting and challenging problem is how to study the limit of $m^N_t$ and the corresponding error estimates in the $G$-expectation framework, which will be left to our future work.

In a following step, we consider the setting with common noise. In view of the chronological structure inherent in Peng's notion of independence, it is natural to consider two distinct types of common-noise regimes:

\noindent(i)
 ${B}^0$ is a common $G$-Brownian motion, and $\{B^i\}_{i\ge1}$ is independent of it;

\noindent(ii)
$\widetilde{B}$ is a common $G$-Brownian motion which is independent of $\{B^i\}_{i\ge1}$.

\noindent
In each of these two regimes, we derive the limiting equation for the
corresponding stochastic systems (see the Theorems \ref{th-com1} and \ref{th-com2}). In particular, under regime (i), the
limit is characterized by a conditional mean-field $G$-SDE with
common noise:
\begin{equation*}
	\begin{aligned}
		X_t^{i}&=x+\int_0^t\{A_sX_s^{i}+b(s,\varphi_1(\hat{\mathbb{E}}[X_s^{i}|B^0]))\}ds
		+\int_0^th_0(s,\varphi_2(\hat{\mathbb{E}}[X_s^{i}|B^0]))d\langle{B}^0\rangle_s\\
		&\quad
		+\int_0^t\sigma_0(s,\varphi_3(\hat{\mathbb{E}}[X_s^{i}|B^0]))dB^0_s+\int_0^t\sigma(s,X_s^{i},\varphi_4(\hat{\mathbb{E}}[X_s^{i}|B^0]))dB^i_s,~t\in[0,T],~i\geq1,
	\end{aligned}
\end{equation*}
where $\hat{\mathbb{E}}[\cdot|B^0]$ denotes the $G$-expectation conditioned with respect to $B^0$ (see Definition \ref{con-G}). To the best of our knowledge, this is the first work to derive such a conditional mean-field $G$-SDE from an interacting particle system driven jointly by idiosyncratic and common $G$-Brownian noises.

The interaction of the second type of system we investigate is of mean-field type. We first introduce
${F}_{m^N_t}$ (see Subsection \ref{sec4-2}) as the distribution of the
empirical measure $m^N_t$ under the $G$-expectation,  in order to consider then
\begin{equation}\label{intro-2}
             \begin{split}
           X_t^{i,N}=x&+\int_0^tb(s,X_s^{i,N},{F}_{m^N_s})ds
           +\int_0^th(s,X_s^{i,N},{F}_{m^N_s})d\langle{B^i}\rangle_s\\
          &+\int_0^t\sigma(s,X_s^{i,N},{F}_{m^N_s})dB^i_s,~t\in[0,T],~1\le{i}\le{N}.
             \end{split}
\end{equation}
 By using the mean-field theory, Peng's law of large numbers  and its error estimates (see Song \cite{S21}), we obtain the limit equation of system \eqref{intro-2},
\begin{equation}\label{intro-3}
	 \begin{split}
           X_t^i=x&+\int_0^t b(s,X_s^i,\mathbb{F}_{X_s^i})ds+\int_0^t h(s,X_s^i,\mathbb{F}_{X_s^i})d\langle{B^i}\rangle_s\\
           &
           +\int_0^t \sigma(s,X_s^i,\mathbb{F}_{X_s^i})dB^i_s,~t\in[0,T],~i\geq1,
      \end{split}
\end{equation}
 where  $\mathbb{F}_{\xi}:{{Lip}}(\mathbb{R};\mathbb{R})
\times{{Lip}}(\mathbb{R};\mathbb{R})\to\mathbb{R}$ with $\mathbb{F}_\xi(\varphi,\psi)=\sup_{P\in\mathcal{P}}\psi(E_P[\varphi(\xi)])$, $\xi\in{L}^1_G(\Omega_T).$ We identify the limiting functional selected by the empirical measures and establish a  convergence rate in the metric 
$d$ (see Theorem \ref{th4-2}).
Last but not least, for tagged-particle interactions, the full empirical average can fail to produce the proposed limit because Peng's independence is chronological. Therefore, we use an average over later particles (see \eqref{SDE5}) and prove convergence for every fixed generation, with an explicit generation-dependent rate (see Theorem \ref{th4-3}). 

The paper is organized as follows. In Section \ref{sec2}, we recall some notations and results of the $G$-expectation framework. In Section \ref{sec3}, we study large interacting stochastic systems whose interaction is given by  the empirical measure of the dynamics of the individuals, considering both the classical setting and the common-noise setting. Finally, in Section \ref{sec4}, we study large stochastic  systems with mean-field interaction and  introduce a new class of mean-field $G$-SDE, in order to characterize the limit behavior of the individuals.

%%%%%%%%%%%%%%%%%%%%%%%%%%%%%%%%%%%%%%%%%%%%%%%%%%%%%%%%%%%%%%%%%%%%%%%
%%%%%%%%%%%%%%%%%%%%%%%%%%%%%%%%%%%%%%%%%%%%%%%%%%%%%%%%%%%%%%%%%%%%%%%
\section{Preliminaries.}\label{sec2}
In this section, we review some basic notions and results of the $G$-expectation theory. The reader is referred
to \cite{P07,P19} for more details.
%%%%%%%%%%%%%%%%%%%%%%%%%%%%%%%%%%%%%%%%%%%%%%%%%%%%%%%%%%%%%%%%%%%%%%%
%%%%%%%%%%%%%%%%%%%%%%%%%%%%%%%%%%%%%%%%%%%%%%%%%%%%%%%%%%%%%%%%%%%%%%%
\subsection{$G$-expectation space.}\label{sec2-1}
 Let $\Omega$ be a given non empty set and $\mathcal{H}$ be a linear space of real-valued functions on $\Omega$ such that, for all $d\ge 1$, if $X_{1}, \ldots, X_{d} \in \mathcal{H}$, then also $\varphi(X_{1}, X_{2}, \ldots, X_{d}) \in \mathcal{H}$ for every $\varphi \in C_{b . L i p}(\mathbb{R}^{d})$. Here
$C_{b . L i p}(\mathbb{R}^{d})$ denotes the space of bounded Lipschitz functions on $\mathbb{R}^{d}$. The set $\mathcal{H}$ is interpreted as the space of random variables.
\begin{definition}\rm
A sublinear expectation $\hat{\mathbb{E}}$ on $\mathcal{H}$ is a mapping $\hat{\mathbb{E}}: \mathcal{H} \rightarrow \mathbb{R}$ satisfying the following properties: for every $X, Y \in \mathcal{H}$,

(i) Monotonicity: $\hat{\mathbb{E}}[X] \geq \hat{\mathbb{E}}[Y]$, if $X \geq Y$;

(ii) Constant preserving: $\hat{\mathbb{E}}[c]=c$, for $c \in \mathbb{R} ;$

(iii) Sub-additivity: $ \hat{\mathbb{E}}[X+Y] \leq \hat{\mathbb{E}}[X]+\hat{\mathbb{E}}[Y];$

(iv) Positive homogeneity: $\hat{\mathbb{E}}[\lambda X]=\lambda \hat{\mathbb{E}}[X]$, for all real $\lambda \geq 0$.

\noindent The triple $(\Omega, \mathcal{H}, \hat{\mathbb{E}})$ is called a sublinear expectation space.
\end{definition}
\begin{definition}\rm
Let $X_{1}$ and $X_{2}$ be two $d$-dimensional random vectors defined on the
sublinear expectation space $(\Omega_{1}, \mathcal{H}_{1}, \hat{\mathbb{E}}_{1})$ and $(\Omega_{2}, \mathcal{H}_{2}, \hat{\mathbb{E}}_{2})$, respectively. They are
called identically distributed, denoted by $X_{1} \stackrel{d}{=} X_{2}$, if
$$
\hat{\mathbb{E}}_{1}[\varphi(X_{1})]=\hat{\mathbb{E}}_{2}[\varphi(X_{2})],  \text { for every } \varphi \in C_{b . L i p}(\mathbb{R}^{d}).
$$
\end{definition}
\begin{definition}\label{def2.3}\rm
On the sublinear expectation space $(\Omega, \mathcal{H}, \hat{\mathbb{E}})$, an $n$-dimensional random vector $Y$ is said to be independent of  another $d$-dimensional random vector $X$ under $\hat{\mathbb{E}}$, denoted by $Y \perp X$, if
$$\hat{\mathbb{E}}[\varphi(X, Y)]=\hat{\mathbb{E}}[\hat{\mathbb{E}}[\varphi(x, Y)]_{x=X}], \text { for every } \varphi \in C_{b. L i p}(\mathbb{R}^{d+n}).$$
A $d$-dimensional random vector $\overline{X}$ is said to be an independent copy of $X$, if $\overline{X} \stackrel{d}{=} X$ and $\overline{X} \perp X$.
\end{definition}
It is worth noting that in a sublinear expectation space, the fact $Y \perp X$ does not imply $X \perp Y.$
Moreover, let $X,~Y\in\mathcal{H}$ be such that $\hat{\mathbb{E}}[Y]=-\hat{\mathbb{E}}[-Y]$. Then we have
$\hat{\mathbb{E}}[X+Y]=\hat{\mathbb{E}}[X]+\hat{\mathbb{E}}[Y].$

 Next, we introduce the definition of independent and identically distributed (i.i.d. in short) random variables.
\begin{definition}\label{def2.4}\rm
A sequence of random variables $\{X^i\}_{i\geq1}$ is called i.i.d., if, for every $i\geq1,$ $X^{i+1}$ is independent of $(X^1,\cdots,X^i)$ and $X^{i+1}\overset{d}=X^{i},\ i\geq1.$
It is called i.i.d$.$$<$, if, for every $i,~k\geq1,~X^{i}$ is independent of $(X^{i+1},\cdots,X^{i+k})$ and
$X^{i}\overset{d}=X^{i+1},~i\geq1.$
\end{definition}
\begin{definition}\rm
 A $d$-dimensional random vector $X$ defined on a sublinear expectation space $(\Omega, \mathcal{H}, \hat{\mathbb{E}})$ is called $G$-normally distributed if
$$
a X+b \overline{X} \stackrel{d}{=} \sqrt{a^{2}+b^{2}} X, \text { for any }a, b \geq 0,
$$
where $\overline{X}$ is an independent copy of $X$. Here the sublinear function $G:\mathbb{S}_d\to\mathbb{R}$
is defined by $G(A):=$ $\frac{1}{2} \hat{\mathbb{E}}[\langle A X, X\rangle]$, for $A \in \mathbb{S}_d$, where $\mathbb{S}_d$ is the space of all $d \times d$ symmetric matrices.
\end{definition}

In this paper, let $\Omega:=C([0, \infty) ; \mathbb{R}^{d})$ be the space of all $\mathbb{R}^{d}$-valued continuous paths $(\omega_{t})_{t \geq 0}$ with $\omega_{0}=0$, equipped with the distance
$$
\rho_{d}(\omega^{1}, \omega^{2}):=\sum_{i=1}^{\infty} \frac{1}{2^{i}}(\|\omega^{1}-\omega^{2}\|_{C([0, i] ; \mathbb{R}^{d})} \wedge 1),
$$
where $\|\omega^{1}-\omega^{2}\|_{C([0, T] ; \mathbb{R}^{d})}:=\displaystyle\max _{t \in[0, T]}|\omega_{t}^{1}-\omega_{t}^{2}|,$ for $T>0 .$ For every fixed $T>0$, we  define
$\Omega_{T}:=\{(\omega_{t \wedge T})_{t \geq 0}: \omega \in \Omega\}.$

Let $B_{t}(\omega):=\omega_{t}$, $\omega \in \Omega,$ $ t \geq 0$, be the coordinate process on $\Omega$. For any $T>0$, we set
\begin{equation*}
\begin{aligned}
L_{i p}(\Omega_{T}):=\{\varphi(B_{t_{1}}, \cdots, B_{t_{n}}-B_{t_{n-1}}): n \in \mathbb{N},
~0 \leq t_{1}<t_{2} \cdots<t_{n} \leq T, ~\varphi \in C_{b . L i p}(\mathbb{R}^{d \times n})\},
\end{aligned}
\end{equation*}
and
$\displaystyle
L_{i p}(\Omega):=\bigcup_{m=1}^{\infty} L_{i p}(\Omega_{m}) .
$

Given  a  monotone  and sublinear function $G : \mathbb{S}_{d}\rightarrow \mathbb{R}$ (recall that $\mathbb{S}_{d}$ denotes the set of
all the $d \times d$ symmetric matrices), Peng \cite{P07,P19} constructed a consistent sublinear expectation space
$(\Omega_{T},L_{ip}(\Omega_{T}),\mathbb{\hat{E}},(\mathbb{\hat{E}}_{t})_{t\in [0,T]})$, called ${G}$-expectation space. The conditional sublinear ${G}$-expectation on $L_{ip}(\Omega_{T})$ is defined by
$$
\mathbb{\hat{E}}_{t_{N-1}}[\varphi(B_{t_{1}},\ldots,B_{t_{N-1}}-B_{t_{N-2}},B_{t_{N}
}-B_{t_{N-1}})]=\psi(B_{t_{1}},\ldots,B_{t_{N-1}}-B_{t_{N-2}}),
$$
where $\psi(x_{1},\ldots,x_{N-1})=u^{\varphi(x_{1},\ldots,x_{N-1},\cdot
	)}(t_{N}-t_{N-1},0)$ and $u^{\varphi(x_{1},\ldots,x_{N-1},\cdot)}$ is the
viscosity solution of the following $G$-heat equation:
\begin{equation*}
		\partial_{t}u-{G}(D_{x}^{2}u)=0,~u(0,x)=\varphi(x_{1},\ldots,x_{N-1},x).
\end{equation*}
Then under $\hat{\mathbb{E}}$, the coordinate process $B_{t}=(B_{t}^{1}, \ldots, B_{t}^{d})$ is a $d$-dimensional $G$-Brownian motion.
\begin{remark}\label{re-linear}\rm
Especially, if  $G(A)=\frac{1}{2} \operatorname{tr}(A)$, then the $G$-expectation is just the linear expectation with respect to the Wiener measure $P$, i.e., $\hat{\mathbb{E}}=E_{P}$, and the $G$-Brownian motion is a classical Brownian motion over $(\Omega,\mathcal{B}(\Omega),P)$ ($\mathcal{B}(\Omega)$ denotes the Borel $\sigma$-field over $(\Omega,\rho_d)$).
\end{remark}

For every $p \geq 1$, we denote by $L_{G}^{p}(\Omega_{t})$ $(L_{G}^{p}(\Omega),$ resp.) the completion of $L_{i p}(\Omega_{t})$ $(L_{i p}(\Omega),$ resp.) under the norm $\|X\|_{p}:=(\hat{\mathbb{E}}[|X|^{p}])^{1 / p} .$ Now, we recall the following representation theorem, Peng's law of large numbers under $G$-expectation and its error estimates.
\begin{theorem}[\!\!\cite{HP09,P19}]\label{th-rep}
Let {$\mathcal{P}=\{P$  probability on $(\Omega_T, \mathcal{B}(\Omega_T)): E_{P}[X] \leq \hat{\mathbb{E}}[X]$,
for all $X \in L_{G}^{1}(\Omega_T)\}$.}
Then $\mathcal{P}\not=\emptyset$ is convex, weakly compact, and
$$
\hat{\mathbb{E}}[\xi]=\sup _{P \in \mathcal{P}} E_{P}[\xi],  \text { for all } \xi \in L_{G}^{1}(\Omega_T).
$$
$\mathcal{P}$ is called a set that represents $\hat{\mathbb{E}}$.
\end{theorem}
The capacity associated with $\mathcal{P}$ is defined by%
$$
c(A):=\sup_{P\in \mathcal{P}}P(A),\text{ for }A\in \mathcal{F}_T:=\sigma(\{B_s,~s\le{T}\}).
$$
A set $A\in  \mathcal{F}_T$ is called polar, if $c(A)=0$. A property holds
\textquotedblleft quasi-surely" (q.s. for short), if it holds outside a polar
set. Moreover, we do not distinguish two random variables $X$ and $Y$, if $X=Y$, q.s.

\begin{theorem}[\!\!\cite{P19}]\label{th-lln}
Let $\{\xi_i\}_{i=1}^\infty$ be a sequence of i.i.d. $\mathbb{R}$-valued random variables on
$(\Omega, \mathcal{H}, \hat{\mathbb{E}}).$ We assume further the following uniform
integrability condition:
$
\lim_{\lambda\to\infty}\hat{\mathbb{E}}[(|\xi_1|-\lambda)^+]=0.
$
Then, we have
$$
\lim_{n\to\infty}\hat{\mathbb{E}}\[\varphi\(\frac{\xi_1+\cdots+\xi_n}{n}\)\]
=\sup_{y\in[\underline{\mu},\bar{\mu}]}\varphi(y),
$$
for all $\varphi\in C_{b.L i p}(\mathbb{R}),$ where $\underline{\mu}:=-\hat{\mathbb{E}}[-\xi_1],\
\bar{\mu}:=\hat{\mathbb{E}}[\xi_1]$.
\end{theorem}

\begin{theorem}[\!\!\cite{S21}]\label{th-err}
Let $\{\xi_i\}_{i=1}^\infty$ be a sequence of i.i.d. $\mathbb{R}$-valued random variables on
$(\Omega, \mathcal{H}, \hat{\mathbb{E}})$ with $\hat{\mathbb{E}}[|\xi_1|^2]<+\infty$.
Then, we have
$$
\sup_{|\varphi|_{Lip}\le1}\Big|\hat{\mathbb{E}}\[\varphi\(\frac{\xi_1+\cdots+\xi_n}{n}\)\]
-\sup_{y\in[\underline{\mu},\bar{\mu}]}\varphi(y)\Big|
\le {C}n^{-\frac{1}{2}},
$$
 where $\underline{\mu}:=-\hat{\mathbb{E}}[-\xi_1],\
\bar{\mu}:=\hat{\mathbb{E}}[\xi_1]$ and $C$ is a constant only depending on $\hat{\mathbb{E}}[|\xi_1|^2]$.
\end{theorem}

The following definition introduces the notion of distribution of random variables under $G$-expectation.
\begin{definition}\rm
Let $X=(X_{1}, \cdots, X_{n})$ be a given $n$-dimensional random vector on a $G$-expectation space $(\Omega, \mathcal{H}, \hat{\mathbb{E}}).$ We define a functional on  the space of Lipschitz functions ${L i p}(\mathbb{R}^{n})$ by putting
$$
{F}_{X}[\varphi]:=\hat{\mathbb{E}}[\varphi(X)], ~ \varphi \in {L i p}(\mathbb{R}^{n}).
$$
The triple $(\mathbb{R}^{n}, {L i p}(\mathbb{R}^{n}), {F}_{X})$ forms a nonlinear expectation space, and ${F}_{X}$ is called the distribution of $X$ under $\hat{\mathbb{E}}$.
\end{definition}
We shall also introduce the space

$\begin{array}{lll}
M_{G}^{p,0}(0, T )&=&\{\eta_{s}(\omega)=\displaystyle{\sum}_{i=0}^{N-1} \xi_{i}(\omega) I_{(s_{i}, s_{i+1}]}(s): N\geq1,~s_{0}< \cdots< s_{N}\\
& & \qquad\mbox{ partition of } [0,T],\ \xi_{i} \in L_{G}^p(\Omega_{s_{i}}), 0\le i\le N-1\},
\end{array}$

\noindent and we denote by  ${M}_{G}^{p}(0, T )$ the completion of $M_{G}^{p,0}(0, T )$ under the norm  $\| \cdot \|_{{M}_{G}^{p}}:= (\int_{0}^{T} \hat{\mathbb{E}}[|\cdot |^{p} ]d s)^{\frac{1}{p}}.$ Let us define
$$
S_{G}^{0}(0, T):=\{\eta_{s}:=h(s, B_{s_{1} \wedge s}, \ldots, B_{s_{n} \wedge s}): s_{1}, \ldots, s_{n} \in[0, T],\thinspace  h \in C_{b.Lip }(\mathbb{R}^{n+1})\}.
$$
 For $p \geq 1$, we denote by $S_{G}^{p}(0, T)$ the
completion of $S_{G}^{0}(0, T)$ with respect to the norm $\displaystyle\|\eta\|_{S_{G}^{p}}:=(\hat{\mathbb{E}}[\sup _{s \in[0, T]}|\eta_s|^{p}])^{\frac{1}{p}},$ $\eta\in{S}_G^0(0,T)$.

We now recall the stochastic integration under the $G$-expectation.
Let us set
$
\int_0^T\eta_t^n dB_t
:=
\sum_{i=0}^{n-1}\xi_i^n(B_{t_{i+1}}-B_{t_i}),\mbox{ for }\eta_t^n
=
\sum_{i=0}^{N_n-1}
\xi_i^n I_{(t_i,t_{i+1})}(t)
\in M_G^{2,0}(0,T),
$
and for $\eta\in M_G^2(0,T)$ with $\|\eta^n-\eta\|_{M_G^2}\rightarrow0
~(n\rightarrow\infty)$
we define
$\int_0^T\eta_s dB_s
:=
L_G^2-\lim_{n\rightarrow\infty}
\int_0^T\eta_s^n dB_s$,
where $L_G^2$ indicates the convergence in $L_G^2(\Omega_T)$:
$\hat{\mathbb{E}}
[
|
\int_0^T\eta_s^n dB_s
-
\int_0^T\eta_s dB_s
|^2
]
\rightarrow0,
$ $n\rightarrow\infty$.

Similarly, we define
$\int_0^T \xi_s d\langle B\rangle_s$
and
$\int_0^T \xi_s ds$
for
$\xi\in M_G^1(0,T)$,
where $\langle B\rangle$ denotes the cross-variation process of $B$.
%%%%%%%%%%%%%%%%%%%%%%%%%%%%%%%%%%%%%%%%%%%%%%%%%%%%%%%%%%%%%%%%%%%%%%%
%%%%%%%%%%%%%%%%%%%%%%%%%%%%%%%%%%%%%%%%%%%%%%%%%%%%%%%%%%%%%%%%%%%%%%%
\subsection{SDEs driven by $G$-Brownian motion.}\label{sec2-2}
For simplicity, we only consider the one-dimensional case $d=1$, and so also the $G$-Brownian motion is supposed to be one-dimensional. But our results and methods still hold for the case $d > 1$.
Recall that in this one-dimensional case we have
$
G(a)=\frac12 \hat{\mathbb{E}}[a|B_1|^2]=\frac12\big(\overline{\sigma}^2a^+-\underline{\sigma}^2a^-\big),
$
where $\overline{\sigma}^2:=\hat{\mathbb{E}}[|B_1|^2]$ and $\underline{\sigma}^2:=-\hat{\mathbb{E}}[-|B_1|^2]$.
Throughout the paper, we assume that 
$0 < \underline{\sigma} \leq \overline{\sigma} < \infty$. Whenever strict volatility uncertainty is required, we additionally assume that $\underline{\sigma} < \overline{\sigma}$. 

We consider the following $G$-SDE:
\begin{equation}\label{GSDE}
X_{t}=x+\int_0^tb(s, X_{s}) ds+ \int_0^th(s, X_{s}) d\langle B\rangle_{s}+ \int_0^t\sigma(s, X_{s}) d B_{s}, \ t\in[0, T],
\end{equation}
where $b, ~h,~ \sigma:\Omega_T \times [0, T] \times  \mathbb{R} \rightarrow \mathbb{R}$ are given  functions satisfying the following assumptions:
\begin{itemize}
\item[\bf{(A1)}]
 For some $p\geq2,$ $b(\cdot,x),$ $h(\cdot,x),$ $\sigma(\cdot,x)\in{M}_G^p(0,T)$, for all $x\in\mathbb{R}$.

\item[\bf{(A2)}] There exists a constant $L>0$ such that, for all $x, x' \in \mathbb{R}$, $t\in[0,T]$,
$$
|b(t,x)-b(t,x')|+|h(t,x)-h(t,x')|+|\sigma(t,x)-\sigma(t,x')| \leq L|x-x'|.
$$
\end{itemize}
%We have the following estimates for $G$-SDE (\ref{GSDE}) which can be found in \cite{P19}.
\begin{lemma}[\!\!\cite{P19}]\label{le2-1}
Assume that  $(\rm A1)$ and $(\rm A 2)$ hold true. Then $G$-SDE \eqref{GSDE} has a unique solution $(X_{t})_{t \in[0, T]} \in{S}_{G}^{p}(0, T )$.
\end{lemma}

In the following, we  study large stochastic  systems of
individuals of  different generations
with interaction in the framework of $G$-expectation.
For the purpose of using  tools in the $G$-expectation framework, we make the following assumptions:
\begin{itemize}
	\item[\bf{(M1)}]
	$B^i,\ i\geq1,$ are $G$-Brownian motions which are i.i.d. (in the sense that $B^{i+1}$ is independent of $(B^1,\cdots,B^i)$ and $B^{i+1}\overset{d}=B^{i},\ i\geq1$).
	
	\item[\bf{(M2)}]
	$B^i,\ i\geq1,$ are $G$-Brownian motions which are i.i.d$.$$<$ (in the sense that $B^{i}$ is independent of $(B^{i+1},\cdots,B^{i+k})$ and $B^{i}\overset{d}=B^{i+1},~i,~k\geq1$).
\end{itemize}
\begin{remark}\label{re-iid}\rm
	We can construct random vectors
	with given ``marginal distributions" and with a specific direction of independence. The reader is referred to \cite{P19} for more details.
	Let
	$(\Omega_i, \mathcal{H}_i, \hat{\mathbb{E}}_i)$, $i=1,2$, be two sublinear expectation spaces. We define
	\begin{equation*}
		\begin{aligned}
			\mathcal{H}_1\bigotimes\mathcal{H}_2:=\{Z(\omega_1,\omega_2)
			=\varphi(X(\omega_1),Y(\omega_2)):~&(\omega_1,\omega_2)\in\Omega_1\times\Omega_2,~X\in\mathcal{H}^m_1,~Y\in\mathcal{H}^n_2,\\
			&\varphi\in{C}_{b. L i p}(\mathbb{R}^{m+n}),~ m,n=1,2,\cdots\},
		\end{aligned}
	\end{equation*}
	and
	$$
	\hat{\mathbb{E}}_1\bigotimes\hat{\mathbb{E}}_2[Z]:=
	\hat{\mathbb{E}}_1[\hat{\mathbb{E}}_2[\varphi(x,Y)]|_{x=X}],\,Z(\omega_1,\omega_2)
	=\varphi(X(\omega_1),Y(\omega_2)).
	$$	
	In this way, we can define the product space which is characterized by the fact that $Y(\omega_1,\omega_2)=Y(\omega_2)$ is independent of $X(\omega_1,\omega_2)=X(\omega_1)$ for $X\in\mathcal{H}^m_1,~Y\in\mathcal{H}^n_2.$
	Following Proposition 1.3.17 in \cite{P19}, let
	$(\Omega_i, \mathcal{H}_i, \hat{\mathbb{E}}_i)=(\Omega_1, \mathcal{H}_1, \hat{\mathbb{E}}_1)$ be a sublinear expectation space and $\widetilde{B}^i$  a $G$-Brownian motion on $(\Omega_i, \mathcal{H}_i, \hat{\mathbb{E}}_i)$, $1\le{i}\le{n}.$ We
	define the product space
	$$
	(\Omega, \mathcal{H}, \hat{\mathbb{E}}):=\(\prod_{i=1}^n\Omega_i,\bigotimes_{i=1}^n\mathcal{H}_i,
	\bigotimes_{i=1}^n\hat{\mathbb{E}}_i\)
	$$
	in the same sense as we have introduced $(\Omega_1\times\Omega_2,\mathcal{H}_1\bigotimes\mathcal{H}_2,\hat{\mathbb{E}}_1\bigotimes\hat{\mathbb{E}}_2)$,
	and let $B^i(\omega_1,\cdots,\omega_n):=\widetilde{B}^i(\omega_i)$, $1\le{i}\le{n}.$
	Then we obtain that $(\Omega, \mathcal{H}, \hat{\mathbb{E}})$ is  a sublinear expectation space and $B^i,$ $1\le{i}\le{n},$ are $G$-Brownian motions which are i.i.d.
	
	In the above construction the integer $n$ can also be infinity. In this
	case each random variable $X\in\bigotimes_{i=1}^\infty\mathcal{H}_i$ belongs to $(\prod_{i=1}^k\Omega_i,\bigotimes_{i=1}^k\mathcal{H}_i,
	\bigotimes_{i=1}^k\hat{\mathbb{E}}_i)$
	for some positive integer $k<\infty$ and, for this $X$, we have
	$\bigotimes_{i=1}^\infty\hat{\mathbb{E}}_i[X]=\bigotimes_{i=1}^k\hat{\mathbb{E}}_i[X].$ In particular, 
	$$
	(\Omega, \mathcal{H}, \hat{\mathbb{E}}):=\(\prod_{i=1}^\infty\Omega_i,\bigotimes_{i=1}^\infty\mathcal{H}_i,
	\bigotimes_{i=1}^\infty\hat{\mathbb{E}}_i\)
	$$
	is  a sublinear expectation space,
	and (M1)  holds on $(\Omega, \mathcal{H}, \hat{\mathbb{E}}).$
	Moreover, by a symmetric argument, we can also construct an example for which (M2)  holds.
	
\end{remark}

Finally,  we make the following  convention: For a given set of parameters $\alpha$, $C(\alpha)$ will denote a positive
constant only depending on these parameters and may change from line to line.
%%%%%%%%%%%%%%%%%%%%%%%%%%%%%%%%%%%%%%%%%%%%%%%%%%%%%%%%%%%%%%%%%%%%%%%
%%%%%%%%%%%%%%%%%%%%%%%%%%%%%%%%%%%%%%%%%%%%%%%%%%%%%%%%%%%%%%%%%%%%%%%
%%%%%%%%%%%%%%%%%%%%%%%%%%%%%%%%%%%%%%%%%%%%%%%%%%%%%%%%%%%%%%%%%%%%%%%
%%%%%%%%%%%%%%%%%%%%%%%%%%%%%%%%%%%%%%%%%%%%%%%%%%%%%%%%%%%%%%%%%%%%%%%
\section{Large stochastic systems with interaction.}\label{sec3}
In this section, we study large stochastic  systems of
individuals of  different generations
with interaction in the framework of $G$-expectation, where
the coefficients
depend on  the empirical measure of the dynamics of the individuals.

\subsection{Some auxiliary tools and results.}\label{sec3-1}
In this paper we mainly work under (M1).
Recall that, in the current setting,
\begin{equation*}
\begin{aligned}
	L_{i p}(\Omega_{T})=\{&\varphi\big((B^1_{t_{1}}, \cdots, B^1_{t_{n}}-B^1_{t_{n-1}}),\cdots,
	(B^m_{t_{1}}, \cdots, B^m_{t_{n}}-B^m_{t_{n-1}})\big):\\
	&\qquad m,~n \in \mathbb{N},
	~0 \leq t_{1}<t_{2}< \cdots<t_{n} \leq T, ~\varphi \in C_{b . L i p}(\mathbb{R}^{m\times n})\},
\end{aligned}
\end{equation*}
and also  the corresponding  definition of $L_{G}^{p}(\Omega_T)$ and ${M}_{G}^{p}(0, T ),$ $p\ge1.$
Let us introduce the spaces
\begin{equation*}
	\begin{aligned}
		L^{(i)}_{i p}(\Omega_{t}) :=\{&\varphi\big((B^1_{t_{1}},  \cdots, B^1_{t_{n}}-B^1_{t_{n-1}}),\cdots,(B^i_{t_{1}},  \cdots, B^i_{t_{n}}-B^i_{t_{n-1}})\big): \\
		&
		n \in \mathbb{N},~0 \leq t_{1}<t_{2} \cdots<t_{n} \leq t, ~\varphi \in C_{b . L i p}(\mathbb{R}^{i\times n})\},~t\in[0,T],~i\ge1,
	\end{aligned}
\end{equation*}
and
\begin{equation*}
	\begin{aligned}
		M_{G}^{(i),p,0}(0, T )&:=\{\eta_{s}(\omega)=\displaystyle{\sum}_{j=0}^{N-1} \xi^i_{j}(\omega) I_{(s_{j}, s_{j+1}]}(s): N\geq1,~s_{0}< \cdots< s_{N}\\
		&  \qquad\mbox{ partition of } [0,T],\ \xi^i_{j} \in L_{G}^{(i),p}(\Omega_{s_{j}}), 0\le j\le N-1\},~i\ge1,
	\end{aligned}
\end{equation*}
where $L_{G}^{(i),p}(\Omega_{t})$ is the completion of $L^{(i)}_{i p}(\Omega_{t})$ with respect to the norm  $\|X\|_{p}:=(\hat{\mathbb{E}}[|X|^{p}])^{1 / p}.$
We denote by  ${M}_{G}^{(i),p}(0, T )$   the completion of $M_{G}^{(i),p,0}(0, T )$ under the norm $\| \cdot \|_{{M}_{G}^{p}}:= (\int_{0}^{T}\hat{\mathbb{E}}[ |\cdot |^{p}] d s)^{\frac{1}{p}}.$ Obviously, ${M}_{G}^{(i),p}(0, T )\subset{M}_{G}^{(i+1),p}(0, T )\subset{M}_{G}^{p}(0, T )$ for all $i\ge1$.

Let us begin with the following interesting result.
\begin{lemma}\label{le-BN}
	Assume that {\rm (M1)} holds true.  For every $N\ge1$, we define $\widetilde{B}^N_t:=\frac{1}{\sqrt{N}}\sum_{i=1}^{N}B^{i}_t,$ $t\ge0.$ Then we have for the quadratic variation process
	\begin{equation}\label{tildeB}
		\langle \widetilde{B}^N\rangle_{s+t}-\langle \widetilde{B}^N\rangle_s
		\leq {\bar{\sigma}^2t},\mbox{ for all }s,t\in[0,T]\mbox{ with }s+t\le{T},~N\ge1.
	\end{equation}
\end{lemma}
\begin{proof}
	Without loss of generality, we put $s=0.$
	For  $t\in[0,T],$ and $M\ge1$, we set $t_l:=\frac{lt}{M},~0\leq l\leq M.$
	As $\{B^i\}_{i\ge 1}$ is i.i.d. in Peng's sense, it follows  that
	\begin{equation*}
		\begin{aligned}
			&\hat{\mathbb{E}}\[\Big|\sum_{l=0}^{M-1}\(B^{i+1}_{t_{l+1}}-B^{i+1}_{t_{l}}\)
			\(B^{i}_{t_{l+1}}-B^{i}_{t_{l}}\)\Big|^2\]\\
			=\ &
			\hat{\mathbb{E}}\[\sum_{l,k=0}^{M-1}\(B^{i+1}_{t_{l+1}}-B^{i+1}_{t_{l}}\)
			\(B^{i+1}_{t_{k+1}}-B^{i+1}_{t_{k}}\)
			\(B^{i}_{t_{l+1}}-B^{i}_{t_{l}}\)\(B^{i}_{t_{k+1}}-B^{i}_{t_{k}}\)\]\\
			\leq\ &
			\sum_{l,k=0}^{M-1}\hat{\mathbb{E}}\[\(B^{i+1}_{t_{l+1}}-B^{i+1}_{t_{l}}\)
			\(B^{i+1}_{t_{k+1}}-B^{i+1}_{t_{k}}\)
			\(B^{i}_{t_{l+1}}-B^{i}_{t_{l}}\)\(B^{i}_{t_{k+1}}-B^{i}_{t_{k}}\)\]\\
			=\ &
			\sum_{l,k=0}^{M-1}\hat{\mathbb{E}}\[
			\hat{\mathbb{E}}\[\(B^{i+1}_{t_{l+1}}-B^{i+1}_{t_{l}}\)
			\(B^{i+1}_{t_{k+1}}-B^{i+1}_{t_{k}}\)x\]\Big|_{x=\(B^{i}_{t_{l+1}}-B^{i}_{t_{l}}\)
				\(B^{i}_{t_{k+1}}-B^{i}_{t_{k}}\)}\].
		\end{aligned}
	\end{equation*}
	Note that
	\begin{equation*}
		\begin{aligned}
			\hat{\mathbb{E}}\[\(B^{i+1}_{t_{l+1}}-B^{i+1}_{t_{l}}\)
			\(B^{i+1}_{t_{k+1}}-B^{i+1}_{t_{k}}\)x\]
			=\hat{\mathbb{E}}\[\hat{\mathbb{E}}\[\(B^{i+1}_{t_{l+1}}-B^{i+1}_{t_{l}}\)
			yx\]\Big|_{y=\(B^{i+1}_{t_{k+1}}-B^{i+1}_{t_{k}}\)}\]=0,\ l>k,
		\end{aligned}
	\end{equation*}
	which implies that
	\begin{equation*}
		\begin{aligned}
			&\hat{\mathbb{E}}\[\Big|\sum_{l=0}^{M-1}\(B^{i+1}_{t_{l+1}}-B^{i+1}_{t_{l}}\)
			\(B^{i}_{t_{l+1}}-B^{i}_{t_{l}}\)\Big|^2\]
			\leq
			\sum_{l=0}^{M-1}\hat{\mathbb{E}}\[\hat{\mathbb{E}}\[\(B^{i+1}_{t_{l+1}}-B^{i+1}_{t_{l}}\)^2x
			\]\Big|_{x=\(B^{i}_{t_{l+1}}-B^{i}_{t_{l}}\)^2}\]\\
			=~&
			\sum_{l=0}^{M-1}\hat{\mathbb{E}}\[\bar{\sigma}^2(t_{l+1}-t_{l})\(B^{i}_{t_{l+1}}-B^{i}_{t_{l}}\)^2\]
			=
			\bar{\sigma}^4\sum_{l=0}^{M-1}(t_{l+1}-t_{l})^2=\bar{\sigma}^4\frac{t^2}{M}\to0,\ M\to\infty.
		\end{aligned}
	\end{equation*}
	Consequently, $\langle B^{i+1},B^i\rangle_t=0,$ and analogously, $\langle B^{k},B^l\rangle_t=0,\ k\neq l.$ This allows  to conclude
	\begin{equation*}
		\langle \widetilde{B}^N\rangle_t=\langle \frac{1}{\sqrt{N}}\sum_{i=1}^{N}B^i\rangle_t
		=\frac{1}{N}\sum_{k,\ l=1}^{N}\langle B^k,\ B^l\rangle_t=\frac{1}{N}\sum_{k=1}^{N}\langle B^k\rangle_t
		\leq {\bar{\sigma}^2t},~N\ge1.
	\end{equation*}
	The proof is complete now.
\end{proof}
\begin{remark}\label{re-M2}\rm
	By a symmetric argument, it is easy to check that
	Lemma \ref{le-BN} holds still true when (M1)  is replaced by (M2).
\end{remark}

\begin{remark}\label{re-BN}\rm
	In the classical case $\underline{\sigma}=\overline{\sigma}$, it is well known that $\widetilde{B}^N$ is a Brownian motion for every $N\ge1$.
	However,  under the framework of $G$-expectation, we do not have this result,
	i.e., in general, $\widetilde{B}^N$ is not a $G$-Brownian motion under (M1). The essential reason is that, for instance, for $N=2$,
	$B^2\perp{B^1}$ does not imply that $\widetilde{B}^2$ has independent increments. Indeed, fix $s,$ $ t > 0$ with $s + t \leq T.$ 
	By (M1), $(B_s^2, B_{s+t}^2 - B_s^2)$ is independent of $(B_s^1, B_{s+t}^1 - B_s^1)$. For fixed $a, u \in \mathbb{R}$,  it follows from
	 $(B_{s+t}^2 - B_s^2)\perp B_s^2$ and $\hat{\mathbb{E}}[B_{s+t}^2 - B_s^2] = \hat{\mathbb{E}}[-(B_{s+t}^2 - B_s^2)] = 0$ that
	$$
	\hat{\mathbb{E}}[(a + B_s^2)^2(u + B_{s+t}^2 - B_s^2)] = \hat{\mathbb{E}}[u(a + B_s^2)^2]=a^2 u + \hat{\mathbb{E}}[u (B_s^2)^2]
	= a^2 u + s(\overline{\sigma}^2 u^+ - \underline{\sigma}^2 u^-),
	$$
	which together with $(B_s^2, B_{s+t}^2 - B_s^2)\perp (B_s^1, B_{s+t}^1 - B_s^1)$ implies that
\begin{equation*}
	\begin{aligned}
		&\hat{\mathbb{E}}[(B_s^1 + B_s^2)^2((B_{s+t}^1 - B_s^1) + (B_{s+t}^2 - B_s^2))]\\
		 =~& \hat{\mathbb{E}}[(B_s^1)^2(B_{s+t}^1 - B_s^1) + s(\overline{\sigma}^2(B_{s+t}^1 - B_s^1)^+ - \underline{\sigma}^2(B_{s+t}^1 - B_s^1)^-)] \\
		= ~&s\hat{\mathbb{E}}[\overline{\sigma}^2(B_{s+t}^1 - B_s^1)^+ - \underline{\sigma}^2(B_{s+t}^1 - B_s^1)^-] \\
		= ~&s\hat{\mathbb{E}} [(\overline{\sigma}^2 - \underline{\sigma}^2)(B_{s+t}^1 - B_s^1)^++\underline{\sigma}^2(B_{s+t}^1 - B_s^1)] \\
		=~&s(\overline{\sigma}^2 - \underline{\sigma}^2)\hat{\mathbb{E}}[(B_{s+t}^1 - B_s^1)^+]
		>0,\mbox{ for }s,~t>0.
\end{aligned}
\end{equation*}
Recalling that
	$$
	\widetilde{B}_s^2 = \frac{B_s^1 + B_s^2}{\sqrt{2}}, \qquad \widetilde{B}_{s+t}^2 - \widetilde{B}_s^2 = \frac{(B_{s+t}^1 - B_s^1) + (B_{s+t}^2 - B_s^2)}{\sqrt{2}},
	$$
	we therefore obtain
 \begin{equation}\label{independ1}
	\hat{\mathbb{E}}\left[(\widetilde{B}_s^2)^2(\widetilde{B}_{s+t}^2 - \widetilde{B}_s^2)\right] = \frac{s}{2\sqrt{2}}(\overline{\sigma}^2 - \underline{\sigma}^2)\hat{\mathbb{E}}[(B_{s+t}^1 - B_s^1)^+] > 0.
\end{equation}
	On the other hand, if we had $(\widetilde{B}_{s+t}^2 - \widetilde{B}_s^2)\perp  \widetilde{B}_s^2$, then
	 \begin{equation}\label{independ2}
	\hat{\mathbb{E}}[(\widetilde{B}_s^2)^2(\widetilde{B}_{s+t}^2 - \widetilde{B}_s^2)]=\hat{\mathbb{E}}[\hat{\mathbb{E}}[x^2(\widetilde{B}_{s+t}^2 - \widetilde{B}_s^2)]|_{x=\widetilde{B}_s^2}]=0.
\end{equation}
Strictly speaking, the test function 
$\varphi(x,y) = x^2 y$ does not belong to $C_{b,\text{Lip}}(\mathbb{R}^2).$
However, since the random variables involved have finite moments of every order, the independence identity in Definition \ref{def2.3} extends to this test function by a standard truncation argument. The same argument justifies the use of unbounded test functions in the preceding computations.
\end{remark}

Following Peng's definition of the conditional $G$-expectation,
we now introduce the conditional $G$-expectation of a random variable $X\in	L_{i p}(\Omega_{T})$
with respect to $(B^1,\cdots,B^i)$, $i\ge1$.
\begin{definition}\label{con-G}\rm
	For every $i\ge1$ and $X\in	L_{i p}(\Omega_{T})$ with
	$$
	X=\varphi\big((B^1_{t_{1}}, \cdots, B^1_{t_{n}}-B^1_{t_{n-1}}),\cdots,
	(B^m_{t_{1}}, \cdots, B^m_{t_{n}}-B^m_{t_{n-1}})\big),
	$$
	for some $m\ge{i},~n \in \mathbb{N},$
	$0 \leq t_{1}<t_{2} \cdots<t_{n} \leq T, $ and $\varphi \in C_{b . L i p}(\mathbb{R}^{m \times n})$, the  conditional $G$-expectation of
	$X$ with respect to $(B^1,\cdots,B^i)$  is defined by
	\begin{equation*}
		\begin{aligned}
			&\hat{\mathbb{E}}[X|B^1,\cdots,B^i]
			=\hat{\mathbb{E}}[\varphi\big((B^1_{t_{1}}, \cdots, B^1_{t_{n}}-B^1_{t_{n-1}}),\cdots,
			(B^m_{t_{1}}, \cdots, B^m_{t_{n}}-B^m_{t_{n-1}})\big)|B^1,\cdots,B^i]\\
			:=~&\psi\big((B^1_{t_{1}}, \cdots, B^1_{t_{n}}-B^1_{t_{n-1}}),\cdots,
			(B^i_{t_{1}}, \cdots, B^i_{t_{n}}-B^i_{t_{n-1}})\big),
		\end{aligned}
	\end{equation*}
	where
	\begin{equation*}
		\begin{aligned}
			&\psi\big((x^1_1, \cdots, x^1_n),\cdots,(x^i_1, \cdots, x^i_n)\big)\\
			=~&\hat{\mathbb{E}}[\varphi\big((x^1_1, \cdots, x^1_n),\cdots,(x^i_1, \cdots, x^i_n),
			(B^{i+1}_{t_{1}}, \cdots, B^{i+1}_{t_{n}}-B^{i+1}_{t_{n-1}}),\cdots,
			(B^m_{t_{1}}, \cdots, B^m_{t_{n}}-B^m_{t_{n-1}})\big)].
		\end{aligned}
	\end{equation*}
\end{definition}

By the definition of $\hat{\mathbb{E}}[\cdot|B^1,\cdots,B^i]$,   the following properties hold true.
\begin{proposition}\label{prop3-1}
For every $i\ge1$ and $X,$ $Y\in{L}_{i p}(\Omega_{T})$,
\begin{description}
	\item[{\rm (i)}]  $\hat{\mathbb{E}}[X|B^1,\cdots,B^i]\ge\hat{\mathbb{E}}[Y|B^1,\cdots,B^i],$
	if $X\ge{Y};$
	
	\item[{\rm (ii)}]
	$\hat{\mathbb{E}}[X|B^1,\cdots,B^i]=X$, if $X\in L^{(i)}_{i p}(\Omega_{T});$
	
	\item[{\rm (iii)}]
	$\hat{\mathbb{E}}[X|B^1,\cdots,B^i]-\hat{\mathbb{E}}[Y|B^1,\cdots,B^i]
	\le\hat{\mathbb{E}}[X-Y|B^1,\cdots,B^i];$
	
	\item[{\rm (iv)}]
	If $X\in L^{(i)}_{i p}(\Omega_{T}),$ then
	$$
	\hat{\mathbb{E}}[{X}Y|B^1,\cdots,B^i]=X^+\hat{\mathbb{E}}[Y|B^1,\cdots,B^i]+X^-\hat{\mathbb{E}}[-Y|B^1,\cdots,B^i];
	$$
	
	\item[{\rm (v)}]
	$\hat{\mathbb{E}}[\hat{\mathbb{E}}[X|B^1,\cdots,B^i]]=\hat{\mathbb{E}}[X];$
	
	\item[{\rm (vi)}]
	$|\hat{\mathbb{E}}[X|B^1,\cdots,B^i]|^2\le\hat{\mathbb{E}}[|X|^2|B^1,\cdots,B^i].$
\end{description}
\end{proposition}

For every $i\ge1$ and $X,$ $Y\in{L}_{i p}(\Omega_{T})$, we remark that
\begin{equation*}
	\begin{aligned}
		|\hat{\mathbb{E}}[X|B^1,\cdots,B^i]-\hat{\mathbb{E}}[Y|B^1,\cdots,B^i]|
		\le\hat{\mathbb{E}}[|X-Y| |B^1,\cdots,B^i].
	\end{aligned}
\end{equation*}
Thus, we obtain that
$\hat{\mathbb{E}}[\cdot|B^1,\cdots,B^i]$ can  be extended as a continuous mapping $\hat{\mathbb{E}}[\cdot|B^1,\cdots,B^i]:L_{G}^{1}(\Omega_{T})
\to{L}_{G}^{(i),1}(\Omega_{T}).$ In particular, by a standard approximation argument, we immediately get the following result.
\begin{proposition}\label{prop3-2}
	For every $i\ge1$ and $X,$ $Y\in{L}_{G}^{1}(\Omega_T)$,
	\begin{description}
		\item[{\rm (i)}]  $\hat{\mathbb{E}}[X|B^1,\cdots,B^i]\ge\hat{\mathbb{E}}[Y|B^1,\cdots,B^i],$
		if $X\ge{Y};$
		
		\item[{\rm (ii)}]
		$\hat{\mathbb{E}}[X|B^1,\cdots,B^i]=X$, if $X\in {L}_{G}^{(i),1}(\Omega_{T});$
		
		\item[{\rm (iii)}]
		$\hat{\mathbb{E}}[X|B^1,\cdots,B^i]-\hat{\mathbb{E}}[Y|B^1,\cdots,B^i]
		\le\hat{\mathbb{E}}[X-Y|B^1,\cdots,B^i];$
		
		\item[{\rm (iv)}]
		If $X\in {L}_{G}^{(i),2}(\Omega_{T})$ and $Y\in{L}_{G}^{2}(\Omega_T)$, then
		$$
		\hat{\mathbb{E}}[{X}Y|B^1,\cdots,B^i]=X^+\hat{\mathbb{E}}[Y|B^1,\cdots,B^i]+X^-\hat{\mathbb{E}}[-Y|B^1,\cdots,B^i];
		$$
		
		\item[{\rm (v)}]
		$\hat{\mathbb{E}}[\hat{\mathbb{E}}[X|B^1,\cdots,B^i]]=\hat{\mathbb{E}}[X];$
		
		\item[{\rm (vi)}]
		$|\hat{\mathbb{E}}[X|B^1,\cdots,B^i]|^2\le\hat{\mathbb{E}}[|X|^2|B^1,\cdots,B^i],$ for $X\in{L}_{G}^{2}(\Omega_T).$
	\end{description}
\end{proposition}

The following property is very useful.
\begin{proposition}\label{prop3-3}
Let $X,~Y\in L_G^1(\Omega_T)$ be such that
$
\hat{\mathbb{E}}[Y| B^1,\cdots,B^i]
=
-\widehat{\mathbb{E}}[-Y| B^1,\cdots,B^i],
$
for some $i\ge1$. Then we have
$$
\hat{\mathbb{E}}[X+Y|B^1,\cdots,B^i]
=
\hat{\mathbb{E}}[X|B^1,\cdots,B^i]
+
\hat{\mathbb{E}}[Y|B^1,\cdots,B^i].
$$
In particular, if
$\hat{\mathbb{E}}[Y|B^1,\cdots,B^i]=
\hat{\mathbb{E}}[-Y|B^1,\cdots,B^i]=0,$
then
$$
\hat{\mathbb{E}}[X+Y|B^1,\cdots,B^i]
=
\hat{\mathbb{E}}[X|B^1,\cdots,B^i].
$$
\end{proposition}
\begin{proof}
By using (iii) in Proposition \ref{prop3-2} we obtain that
\begin{equation*}
	\begin{aligned}
	\hat{\mathbb{E}}[X+Y|B^1,\cdots,B^i]
	\le\hat{\mathbb{E}}[X|B^1,\cdots,B^i]+
		\hat{\mathbb{E}}[Y|B^1,\cdots,B^i],
	\end{aligned}
\end{equation*}
while
\begin{equation*}
	\begin{aligned}
		\hat{\mathbb{E}}[X+Y|B^1,\cdots,B^i]
		&\ge\hat{\mathbb{E}}[X|B^1,\cdots,B^i]-
		\hat{\mathbb{E}}[-Y|B^1,\cdots,B^i]\\
		&=\hat{\mathbb{E}}[X|B^1,\cdots,B^i]+
		\hat{\mathbb{E}}[Y|B^1,\cdots,B^i].
	\end{aligned}
\end{equation*}
The proof is complete now.
\end{proof}

We next construct the $G$-It\^{o} integral of $X^i\in{M}_{G}^{(i),2}(0, T )$ with respect to $B^i$, for $i\ge1$ .
\begin{definition}\label{sim-ito}\rm
Let $i\ge1$ and $X^i\in	M_{G}^{(i),2,0}(0, T )$ with $
X^i={\sum}_{j=0}^{N-1} \xi^i_{j}(\omega) I_{(t_{j}, t_{j+1}]}(s),
$
for some $N \in \mathbb{N},$
$0 \leq t_{1}<t_{2} \cdots<t_{N} \leq T, $  and  $\xi^i_{j} \in L_{G}^{(i),2}(\Omega_{t_{j}}), 0\le j\le N-1.$ We define
\begin{equation}
	\begin{aligned}
		I^i(X^i)=\int_0^TX^i_sdB^i_s
		:={\sum}_{j=0}^{N-1} \xi^i_{j}(B^i_{t_{j+1}}-B^i_{t_{j}}).
	\end{aligned}
\end{equation}
\end{definition}

\begin{lemma}\label{le-sim}
For every $i\ge1$,
the mapping $I^i:M_{G}^{(i),2,0}(0,T)\mapsto L_{G}^{(i),2}(\Omega_{T})$ is a continuous linear mapping and, thus, can be continuously extended to $I^i:M_{G}^{(i),2}(0,T)\mapsto L_{G}^{(i),2}(\Omega_{T})$. In particular,
for every $X^i\in{M}_{G}^{(i),2,0}(0,T)$,  we have
\begin{equation}\label{sim}
	\begin{aligned}
		\hat{\mathbb{E}}\[\int_0^TX^i_sdB^i_s\]=0,\mbox{ and }
			\hat{\mathbb{E}}\[\(\int_0^TX^i_sdB^i_s\)^2\]\le{
				\overline{\sigma}^2}\hat{\mathbb{E}}\[\int_0^T|X^i_s|^2ds\].
	\end{aligned}
\end{equation}
\end{lemma}
\begin{proof}
For every $i\ge1$ and $X^i\in	M_{G}^{(i),2,0}(0, T )$  of the form
$
X^i={\sum}_{j=0}^{N-1} \xi^i_{j}(\omega) I_{(t_{j}, t_{j+1}]}(s),
$
we have
\begin{equation}\label{sim-1}
	\begin{aligned}
	\hat{\mathbb{E}}\[\int_0^TX^i_sdB^i_s\]
	=\hat{\mathbb{E}}\[{\sum}_{j=0}^{N-1} \xi^i_{j}(B^i_{t_{j+1}}-B^i_{t_{j}})\].
	\end{aligned}
\end{equation}
From the definition of $L_{G}^{(i),2}(\Omega_{t_{j}})$ and (M1) we see that
$(B^i_{t_{j+1}}-B^i_{t_{j}}) \perp \xi^i_{j}$, and so
$\hat{\mathbb{E}}[ \pm \xi^i_{j}(B^i_{t_{j+1}}-B^i_{t_{j}})]=0,$
for every $0\le j\le N-1.$ This together with \eqref{sim-1} implies that
$\hat{\mathbb{E}}[\int_0^TX^i_sdB^i_s]=0.$ On the other hand,
\begin{equation*}
	\begin{aligned}
		&\hat{\mathbb{E}}\[\(\int_0^TX^i_sdB^i_s\)^2\]
		=\hat{\mathbb{E}}\[\({\sum}_{j=0}^{N-1} \xi^i_{j}(B^i_{t_{j+1}}-B^i_{t_{j}})\)^2\]\\
		=~&\hat{\mathbb{E}}\[{\sum}_{j=0}^{N-1} |\xi^i_{j}|^2\cdot|B^i_{t_{j+1}}-B^i_{t_{j}}|^2
		+2{\sum}_{0\le{j}<k\le{N-1}} \xi^i_{j}(B^i_{t_{j+1}}-B^i_{t_{j}})
		\xi^i_{k}(B^i_{t_{k+1}}-B^i_{t_{k}})\].
	\end{aligned}
\end{equation*}
Note that $(B^i_{t_{k+1}}-B^i_{t_{k}}) \perp \xi^i_{j}(B^i_{t_{j+1}}-B^i_{t_{j}})
\xi^i_{k}$, ${0\le{j}<k\le{N-1}}$, and so it follows from Proposition \ref{prop3-3} that
\begin{equation}\label{sim-2}
	\begin{aligned}
		&\hat{\mathbb{E}}\[\(\int_0^TX^i_sdB^i_s\)^2\]
		=\hat{\mathbb{E}}\[{\sum}_{j=0}^{N-1} |\xi^i_{j}|^2\cdot|B^i_{t_{j+1}}-B^i_{t_{j}}|^2\]\\
		=~&\hat{\mathbb{E}}\[{\sum}_{j=0}^{N-1} |\xi^i_{j}|^2\cdot(|B^i_{t_{j+1}}-B^i_{t_{j}}|^2-{\overline{\sigma}^2}|t_{j+1}-t_{j}|)+{\sum}_{j=0}^{N-1} |\xi^i_{j}|^2\cdot{\overline{\sigma}^2}|t_{j+1}-t_{j}|\]\\
		\le~&{\sum}_{j=0}^{N-1}\hat{\mathbb{E}}\[ |\xi^i_{j}|^2\cdot(|B^i_{t_{j+1}}-B^i_{t_{j}}|^2-{\overline{\sigma}^2}|t_{j+1}-t_{j}|)\]+\hat{\mathbb{E}}\[{\sum}_{j=0}^{N-1} |\xi^i_{j}|^2\cdot{\overline{\sigma}^2}|t_{j+1}-t_{j}|\].
	\end{aligned}
\end{equation}
As $(B^i_{t_{j+1}}-B^i_{t_{j}}) \perp \xi^i_{j}$, for every $0\le j\le N-1,$
we see that
\begin{equation*}
	\begin{aligned}
		&\hat{\mathbb{E}}[ |\xi^i_{j}|^2\cdot(|B^i_{t_{j+1}}-B^i_{t_{j}}|^2-{\overline{\sigma}^2}|t_{j+1}-t_{j}|)]
		=\hat{\mathbb{E}}[\hat{\mathbb{E}}[ x\cdot(|B^i_{t_{j+1}}-B^i_{t_{j}}|^2-{\overline{\sigma}^2}|t_{j+1}-t_{j}|)]|_{x=|\xi^i_{j}|^2}]\\
		=~&\hat{\mathbb{E}}[|\xi^i_{j}|^2
		\hat{\mathbb{E}}[ (|B^i_{t_{j+1}}-B^i_{t_{j}}|^2-{\overline{\sigma}^2}|t_{j+1}-t_{j}|)]]
		=0,~0\le j\le N-1,
	\end{aligned}
\end{equation*}
which together with \eqref{sim-2} implies that
\begin{equation}\label{sim-3}
	\begin{aligned}
		\hat{\mathbb{E}}\[\(\int_0^TX^i_sdB^i_s\)^2\]
		\le\hat{\mathbb{E}}\[{\sum}_{j=0}^{N-1} |\xi^i_{j}|^2\cdot{\overline{\sigma}^2}|t_{j+1}-t_{j}|\]
		={\overline{\sigma}^2}\hat{\mathbb{E}}\[\int_0^T|X^i_s|^2ds\].
	\end{aligned}
\end{equation}
Finally, from \eqref{sim-3} we obtain that the mapping $I^i:M_{G}^{(i),2,0}(0,T)\mapsto L_{G}^{(i),2}(\Omega_{T})$ is a continuous linear mapping and thus can be continuously extended to $I^i:M_{G}^{(i),2}(0,T)\mapsto L_{G}^{(i),2}(\Omega_{T})$.
\end{proof}
By a similar argument as that used for the proof of Proposition 4.3 in \cite{S11}, we obtain the following result.
\begin{lemma}\label{le-BDG}
	For every $i\ge1$ and $X^i\in{M}_{G}^{(i),2}(0,T)$,  we have
	\begin{equation}\label{bdg}
		\begin{aligned}
			\hat{\mathbb{E}}\[\sup_{t\in[0,T]}\Big|\int_0^tX^i_sdB^i_s\Big|^2\] \le{C(
				\overline{\sigma})}\hat{\mathbb{E}}\[\int_0^T|X^i_s|^2ds\].
		\end{aligned}
	\end{equation}
\end{lemma}
\begin{definition}\label{gen-ito}\rm
For every $i\ge1$ and $X^i\in{M}_{G}^{(i),2}(0, T )$, let $X^{i,n}\in M_{G}^{(i),2,0}(0, T ),$ $n\ge1,$ be such that
$
\lim_{n\to\infty}\hat{\mathbb{E}}[ \int_0^T|X^{i,n}_s-X^i_s|^2ds]=0.
$
We define
$$
\int_0^TX^i_sdB^i_s:=L_{G}^{(i),2}-\lim_{n\to\infty}\int_0^TX^{i,n}_sdB^i_s.
$$
Here $L_{G}^{(i),2}$ indicates the convergence in $L_{G}^{(i),2}(\Omega_{T}):
\hat{\mathbb{E}}[|\int_0^TX^{i,n}_sdB^i_s-\int_0^TX^{i}_sdB^i_s|^2]\to0$,
$n\to\infty.$

Similarly, we define $\int_0^TX^i_sd\langle{B}^i\rangle_s$ and $\int_0^TX^i_sds$ for $X^i\in	M_{G}^{(i),2}(0, T ),$
where $\langle B^i\rangle$ denotes
the quadratic variation process of $B^i.$
\end{definition}

\begin{remark}\label{re-gen}\rm
It is easy to check that $\int_0^TX^i_sdB^i_s$ defined above does not depend on the choice of approximating sequence $X^{i,n},$ $n\ge1.$ It can also be easily verified that
 \eqref{sim} still holds for every $i\ge1$ and $X^i\in	M_{G}^{(i),2}(0, T )$.
\end{remark}

The following two lemmas play a key role in the derivation of the mean-field limit equation.
\begin{lemma}\label{le-cross}
	For every  $X^i\in{M}^{(i),2}_G(0,T)$ and $Y^k\in{M}^{(k),2}_G(0,T)$ for $k\neq i$, we have
	\begin{equation}
		\hat{\mathbb{E}}\Big[\int_0^T X^i_sd{B}^i_s\int_0^T Y^k_sd{B}^k_s\Big]=0.
	\end{equation}
\end{lemma}
\begin{proof}
	Without loss of generality, we may assume that $k>{i}.$ Then, for   $X^i\in	M_{G}^{(i),2,0}(0, T )$  of the form
	$X^i={\sum}_{j=0}^{N-1} \xi^i_{j}(\omega) I_{(t_{j}, t_{j+1}]}(s),$
	and $Y^k\in	M_{G}^{(k),2,0}(0, T )$  of the form
	$Y^k={\sum}_{j=0}^{N-1} \eta^k_{j}(\omega) I_{(t_{j}, t_{j+1}]}(s),$
	we have
	\begin{equation}\label{cross-1}
		\begin{aligned}
			&\hat{\mathbb{E}}\Big[\int_0^T X^i_sd{B}^i_s\int_0^T Y^k_sd{B}^k_s\Big]
			=\hat{\mathbb{E}}\[{\sum}_{j=0}^{N-1} \xi^i_{j}(B^i_{t_{j+1}}-B^i_{t_{j}}){\sum}_{j=0}^{N-1} \eta^k_{j}(B^k_{t_{j+1}}-B^k_{t_{j}})\]\\
			=~&\hat{\mathbb{E}}\[\sum_{j,l=0}^{N-1}\xi^i_{l}(B^i_{t_{l+1}}-B^i_{t_{l}})\eta^k_{j}(B^k_{t_{j+1}}-B^k_{t_{j}})\].
		\end{aligned}
	\end{equation}
	However, as $B^k_{t_{j+1}}-B^k_{t_{j}}\perp\xi^i_{l}(B^i_{t_{l+1}}-B^i_{t_{l}})\eta^k_{j}$, we have
	\begin{equation}\label{cross-4}
		\begin{aligned}
			&\hat{\mathbb{E}}\[\pm\(\xi^i_{l}(B^i_{t_{l+1}}-B^i_{t_{l}})\eta^k_{j}\)\(B^k_{t_{j+1}}-B^k_{t_{j}}\)\]=0,~0\le{j,~l}\le{N-1}.
		\end{aligned}
	\end{equation}
	(Recall that here $k>i$). Hence, we conclude from  \eqref{cross-1} and \eqref{cross-4} that
	\begin{equation*}
		\begin{aligned}
			\hat{\mathbb{E}}\Big[\int_0^T X^i_sd{B}^i_s\int_0^T Y^k_sd{B}^k_s\Big]
			=0,~\mbox{ for every }X^i\in	M_{G}^{(i),2,0}(0, T ),~Y^k\in	M_{G}^{(k),2,0}(0, T ).
		\end{aligned}
	\end{equation*}
	Finally, by a standard approximation argument, we obtain the stated results.
\end{proof}

\begin{lemma}\label{le-con-G}
	For every $1\le{i}<k,$ and  $Y^k\in{M}^{(k),2}_G(0,T)$, we have
	$$
	\hat{\mathbb{E}}\[\int_0^TY^k_sdB^k_s|B^1,\cdots,B^i\]=0.
	$$
\end{lemma}
\begin{proof}
Note that,
for every $\eta^k\in{M}_{G}^{(k),2,0}(0, T )$ with
$
\eta^k={\sum}_{j=0}^{N-1} \xi^k_{j}(\omega) I_{(t_{j}, t_{j+1}]}(s),
$
for some $N \in \mathbb{N},$
$0 \leq t_{1}<t_{2} \cdots<t_{N} \leq T, $  and  $\xi^k_{j} \in L_{G}^{(k),2}(\Omega_{t_{j}}), 0\le j\le N-1,$ it follows that
\begin{equation}\label{con-G-1}
	\begin{aligned}
		\hat{\mathbb{E}}\[\int_0^T\eta^k_sdB^k_s|B^1,\cdots,B^i\]
		=\hat{\mathbb{E}}\[ {\sum}_{j=0}^{N-1} \xi^k_{j}(B^k_{t_{j+1}}-B^k_{t_{j}})|B^1,\cdots,B^i\].
	\end{aligned}
\end{equation}
We claim that
\begin{equation}\label{con-G-2}
	\begin{aligned}
		\hat{\mathbb{E}}[  \xi^k_{j}(B^k_{t_{j+1}}-B^k_{t_{j}})|B^1,\cdots,B^i]=0,\mbox{ for all }0\le j\le N-1.
	\end{aligned}
\end{equation}
Indeed, for every fixed $0\le j\le N-1$,
there exists a sequence $\{\xi_j^{k,m}\}_{m=1}^\infty\subset L^{(k)}_{i p}(\Omega_{t_j})$ such that
\begin{equation}\label{lim}
	\hat{\mathbb{E}}[|\xi^{k,m}_j-\xi^k_j|^2]\to0,\mbox{ as }m\to\infty.
\end{equation}
For every  $m\ge1$, by the definition of $L^{(k)}_{i p}(\Omega_{t_j})$,
there exists $n\in \mathbb{N}$ and $\varphi \in C_{b . L i p}(\mathbb{R}^{k \times n})$ such that 
$0 \leq t_{1}<t_{2} \cdots<t_{n} \leq t_j,$ and
$$
\xi^{k,m}_j=\varphi\big((B^1_{t_{1}}, \cdots, B^1_{t_{n}}-B^1_{t_{n-1}}),\cdots,(B^k_{t_{1}}, \cdots, B^k_{t_{n}}-B^k_{t_{n-1}})\big).
$$
By using the definition of $\hat{\mathbb{E}}[\cdot|B^1,\cdots,B^i]$ (see {Definition} \ref{con-G}), we obtain that
\begin{equation*}
	\begin{aligned}
		&\hat{\mathbb{E}}[  \xi^{k,m}_{j}(B^k_{t_{j+1}}-B^k_{t_{j}})|B^1,\cdots,B^i]\\
		=~&\hat{\mathbb{E}}[\varphi\big((B^1_{t_{1}}, \cdots, B^1_{t_{n}}-B^1_{t_{n-1}}),\cdots,(B^k_{t_{1}}, \cdots, B^k_{t_{n}}-B^k_{t_{n-1}})\big)(B^k_{t_{j+1}}-B^k_{t_{j}})|B^1,\cdots,B^i]\\
		=~&\psi\big((B^1_{t_{1}}, \cdots, B^1_{t_{n}}-B^1_{t_{n-1}}),\cdots,(B^i_{t_{1}}, \cdots, B^i_{t_{n}}-B^i_{t_{n-1}})\big),
	\end{aligned}
\end{equation*}
where
\begin{equation*}
	\begin{aligned}
		&\psi\big(x^1,\cdots,x^i\big)\\
		=~&\hat{\mathbb{E}}[\varphi\big(x^1,\cdots,x^i,(B^{i+1}_{t_{1}}, \cdots, B^{i+1}_{t_{n}}-B^{i+1}_{t_{n-1}}),\cdots,(B^k_{t_{1}}, \cdots, B^k_{t_{n}}-B^k_{t_{n-1}})\big)(B^k_{t_{j+1}}-B^k_{t_{j}})].
	\end{aligned}
\end{equation*}
As $(B^k_{t_{j+1}}-B^k_{t_{j}})\perp ((B^{i+1}_{t_{1}}, \cdots, B^{i+1}_{t_{n}}-B^{i+1}_{t_{n-1}}),\cdots,(B^k_{t_{1}}, \cdots, B^k_{t_{n}}-B^k_{t_{n-1}}))$, it follows that
\begin{equation}\label{con-G-3}
	\begin{aligned}
		\hat{\mathbb{E}}[  \xi^{k,m}_{j}(B^k_{t_{j+1}}-B^k_{t_{j}})|B^1,\cdots,B^i]=0,\mbox{ for all }m\ge1.
	\end{aligned}
\end{equation}
This together with (iii) in Proposition \ref{prop3-2} and \eqref{lim} implies that
\eqref{con-G-2} holds. By a similar argument, we also obtain that
\begin{equation}\label{con-G-4}
	\begin{aligned}
		\hat{\mathbb{E}}[-  \xi^k_{j}(B^k_{t_{j+1}}-B^k_{t_{j}})|B^1,\cdots,B^i]=0,\mbox{ for all }0\le j\le N-1.
	\end{aligned}
\end{equation}
Thanks to Proposition \ref{prop3-3} and \eqref{con-G-3}-\eqref{con-G-4} we see that
\begin{equation*}
	\begin{aligned}
		\hat{\mathbb{E}}\[\int_0^T\eta^k_sdB^k_s|B^1,\cdots,B^i\]
		={\sum}_{j=0}^{N-1}\hat{\mathbb{E}}\[  \xi^k_{j}(B^k_{t_{j+1}}-B^k_{t_{j}})|B^1,\cdots,B^i\]
		=0.
	\end{aligned}
\end{equation*}
Finally, by a standard approximation argument, we obtain the stated results.
\end{proof}
%%%%%%%%%%%%%%%%%%%%%%%%%%%%%%%%%%%%%%%%%%%%%%%%%%%%%%%%%%%%%%%%%%%%%%%
%%%%%%%%%%%%%%%%%%%%%%%%%%%%%%%%%%%%%%%%%%%%%%%%%%%%%%%%%%%%%%%%%%%%%%%
\subsection{Mean-field approximation under $G$-expectation.}\label{sec3-2}
Given a sequence of independent $G$-Brownian motions $B^i,$ $i\ge1$ (in the sense of (M1)),  in this subsection we first consider the following large stochastic  systems with interaction:
\begin{equation}\label{SDE1}
	\begin{aligned}
		X_t^{i,N}=x&+\int_0^tb(s,\hat{\mathbb{E}}[\varphi(\overline{X}^N_s)|B^1,\cdots,B^i])ds\\
		&
		+\int_0^t\sigma(s,X_s^{i,N},\hat{\mathbb{E}}[\psi(\overline{X}^N_s)|B^1,\cdots,B^i])dB^i_s,~t\in[0,T],~1\le{i}\le{N},
	\end{aligned}
\end{equation}
where $\hat{\mathbb{E}}[\cdot|B^1,\cdots,B^i]$ denotes the $G$-expectation conditioned with respect to $(B^1,\cdots,B^i)$ (see Definition \ref{con-G}),
and $\overline{X}^N_s:=\frac{1}{N}\sum_{j=1}^{N}X_s^{j,N}.$ 
Let $m^N_s:=\frac{1}{N}\sum_{ j=1}^N\delta_{X_s^{j,N}}$ denote the empirical measure. Then, $\langle{m^N_s,f}\rangle:=\int_{\mathbb{R}}f(x)dm^N_s(x)=\overline{X}^N_s$, when we choose $f(x)=x.$ Here, 
The coefficients $\varphi,$ $\psi:\mathbb{R}\to\mathbb{R}$,
$b:[0,T]\times\mathbb{R}\to\mathbb{R}$, $\sigma:[0,T]\times\mathbb{R}^2\to\mathbb{R}$ are  given
Borel measurable functions satisfying the following assumptions:
\begin{itemize}
	\item[\bf{(H1)}]
	There exists some positive constant $L$ such that for all $t\in [0,T],$
	$ x,~x',~y,~y'\in\mathbb{R}$,
	\begin{equation*}
		\begin{aligned}
		&|\varphi(x)-\varphi(x')|\vee|\psi(x)-\psi(x')|\vee	|b(t,x)-b(t,x')|\leq L|x-x'|,\\
		&|\sigma(t,x,y)-\sigma(t,x',y')|\le{L}(|x-x'|+|y-y'|),~|\varphi(0)|\vee|\psi(0)|\vee|b(t,0)|\vee|\sigma(t,0,0)|\le{L}.
		\end{aligned}
	\end{equation*}
	\item[\bf{(H2)}]
	$\sigma$ is bounded by $L$.
\end{itemize}

\begin{remark}\label{re-mot}\rm
We remark that $B_{s+h}^i-B_s^i,$ $ h>0,$ is not independent, in Peng's sense, of
$\overline{X}^N_s=\frac{1}{N}\sum_{j=1}^{N}X_s^{j,N},$
for $1\leq i< N$.
Indeed, $X_s^{j,N}$ depends namely on $B^j_{\cdot\wedge{s}}$,
and so $B_{s+h}^i-B_s^i$ is not independent of $X_s^{j,N}$,
for $i<j\leq N.$
Therefore, for every $1\leq i< N$, the stochastic integral $\int_0^t\sigma(s,\overline{X}^N_s) dB^i_s$ cannot be defined.

The $G$-Brownian motions $B^i$, $i\geq 1$, are i.i.d. in Peng's sense,
his definition of independence expresses a chronological order:
The future $G$-Brownian motion $B^j$, $j\geq i$, is independent of the past ones $B^\ell$, $1\leq \ell<i$, but the converse does not hold.
This chronological order  also imposes to the individuals
whose dynamics is described by \eqref{SDE1}, and it is natural to speak
of individuals of different generation.
In the $N$-generation system \eqref{SDE1}, the individual of the
$i$-th generation has its dynamics described by equation \eqref{SDE1} governed by $B^i$, and it is influenced by the average dynamics
$\overline{X}^N_s.$
However, relative to individual $i$, the future generations
$i<j\leq N$ whose dynamic are known to $i$ only  in the future
influence the dynamics of $X^{i,N}$ only through their
$G$-expected dynamics knowing the past
$B^1,\ldots,B^i,$
because they are not known yet.
This leads us to consider system \eqref{SDE1} instead of system
\begin{equation*}
	\begin{aligned}
		X_t^{i,N}=x+\int_0^tb(s,\overline{X}^N_s)ds
		+\int_0^t\sigma(s,X_s^{i,N},\overline{X}^N_s)dB^i_s,~t\in[0,T],~1\le{i}\le{N}
	\end{aligned}
\end{equation*}
for which the stochastic integral even can not be defined.
\end{remark}

Our objective is to understand the behavior of individual  $X^{i,N}$ of the $i$-th generation in \eqref{SDE1}, as  $N$ tends to infinity.  We begin with an auxiliary result.
\begin{lemma}\label{le-wp1}
Assume that {\rm (M1)} and {\rm (H1)} hold true. Then, for every $N\ge1$, system \eqref{SDE1} has a unique
solution $X^{i,N}\in{M}_{G}^{(i),2}(0,T;\mathbb{R}),$ $1\le{i}\le{N}.$
\end{lemma}
\begin{proof}
For every fixed $N\ge1,$ we give a classical fixed point argument on the space 
$
{\mathcal{M}}_G^2(0,T;\mathbb{R}^N):=\prod_{i=1}^N {M}_{G}^{(i),2}(0,T;\mathbb{R}).
$
Let $\alpha=(\alpha^{1,N},\cdots,\alpha^{N,N})\in{\mathcal{M}}_{G}^{2}(0,T;\mathbb{R}^N)$ and denote by 
$$
X=(X^{1,N},\cdots,X^{N,N})\in{\mathcal{M}}_{G}^{2}(0,T;\mathbb{R}^N)
$$
the solution of
\begin{equation}\label{wp1-1}
	\begin{aligned}
		X_t^{i,N}=x&+\int_0^tb(s,\hat{\mathbb{E}}[\varphi(\overline{\alpha}^N_s)|B^1,\cdots,B^i])ds\\
		&
		+\int_0^t\sigma(s,\alpha_s^{i,N},\hat{\mathbb{E}}[\psi(\overline{\alpha}^N_s)|B^1,\cdots,B^i])dB^i_s,~t\in[0,T],~1\le{i}\le{N},
	\end{aligned}
\end{equation}
where $\overline{\alpha}^N_s:=\frac{1}{N}\sum_{j=1}^{N}\alpha_s^{j,N}.$
We define the map $I:{\mathcal{M}}_{G}^{2}(0,T;\mathbb{R}^N)\rightarrow{\mathcal{M}}_{G}^{2}(0,T;\mathbb{R}^N)$
by putting $I(\alpha)=X=(X^{1,N},\cdots,X^{N,N})$.
Given any $\alpha=(\alpha^{1,N},\cdots,\alpha^{N,N})$, $\beta=(\beta^{1,N},\cdots,\beta^{N,N})\in{\mathcal{M}}_{G}^{2}(0,T;\mathbb{R}^N)$, let $X=(X^{1,N},\cdots,X^{N,N})=I(\alpha)$, $Y=(Y^{1,N},\cdots,Y^{N,N})=I(\beta),$
and put
\begin{equation*}
	\begin{aligned}
		&\hat{b}^i_s:=b(s,\hat{\mathbb{E}}[\varphi(\overline{\alpha}^N_s)|B^1,\cdots,B^i])-b(s,\hat{\mathbb{E}}[\varphi(\overline
		{\beta}^N_s)|B^1,\cdots,B^i]),~\overline{\beta}^N_s:=\frac{1}{N}\sum_{j=1}^{N}\beta_s^{j,N},\\
		&\hat{\sigma}^i_s:=\sigma(s,\alpha_s^{i,N},\hat{\mathbb{E}}[\psi(\overline{\alpha}^N_s)|B^1,\cdots,B^i])-\sigma(s,\beta_s^{i,N},\hat{\mathbb{E}}[\psi(\overline{\beta}^N_s)|B^1,\cdots,B^i]).
	\end{aligned}
\end{equation*}
Then we have
\begin{equation}\label{wp1-2}
	\begin{aligned}
		X_t^{i,N}-Y_t^{i,N}=\int_0^t\hat{b}^i_sds
		+\int_0^t\hat{\sigma}^i_sdB^i_s,~t\in[0,T],~1\le{i}\le{N}.
	\end{aligned}
\end{equation}
On the other hand, we deduce from (H1) and (vi) in Proposition \ref{prop3-2} that
\begin{equation}\label{wp1-3}
	\begin{aligned}
	|\hat{b}^i_s|^2&\le{C(L)}\hat{\mathbb{E}}[|\varphi(\overline{\alpha}^N_s)-\varphi(\overline
	{\beta}^N_s)|^2|B^1,\cdots,B^i]\\
	&\le
	{C(L)}\hat{\mathbb{E}}[|\overline{\alpha}^N_s-\overline
	{\beta}^N_s|^2|B^1,\cdots,B^i]
	\le{C(L)}{N}^{-1}	\hat{\mathbb{E}}[
	|\alpha_s-\beta_s|^2|B^1,\cdots,B^i].
	\end{aligned}
\end{equation}
In a similar way, we see
\begin{equation}\label{wp1-4}
	\begin{aligned}
		|\hat{\sigma}^i_s|^2&\le
		{C(L)}|\alpha_s^{i,N}-\beta_s^{i,N}|^2+
		{C(L)}{N}^{-1}	\hat{\mathbb{E}}[
		|\alpha_s-\beta_s|^2|B^1,\cdots,B^i]\\
		&\le
		{C(L)}|\alpha_s-\beta_s|^2+
		{C(L)}{N}^{-1}	\hat{\mathbb{E}}[
		|\alpha_s-\beta_s|^2|B^1,\cdots,B^i].
	\end{aligned}
\end{equation}
Consequently, by \eqref{wp1-2}-\eqref{wp1-4} we get
\begin{equation*}
	\begin{aligned}
		&\hat{\mathbb{E}}[|X_t^{i,N}-Y_t^{i,N}|^2]
		\le{C(T,\overline{\sigma})}\int_0^t\hat{\mathbb{E}}[|\hat{b}^i_s|^2+|\hat{\sigma}^i_s|^2]ds\\
		\le~&{C}{N}^{-1}\int_0^t\hat{\mathbb{E}}[
		|\alpha_s-\beta_s|^2]ds,~t\in[0,T],~1\le{i}\le{N},
	\end{aligned}
\end{equation*}
for some positive constant $C$  depending on $L,~T,~\bar{\sigma},~N$.
Hence,
\begin{equation}\label{wp1-5}
	\begin{split}
		&\int_0^Te^{-2Ct}\hat{\mathbb{E}}[|X_t-Y_t|^2]dt
		\le\sum_{i=1}^N\int_0^Te^{-2Ct}\hat{\mathbb{E}}[|X_t^{i,N}-Y^{i,N}_t|^2]dt\\
		\le~&{C}\int_0^Te^{-2Ct}
		\int_0^t\hat{\mathbb{E}}[|\alpha_s-\beta_s|^2]dsdt
		=\frac{1}{2}\int_0^T(e^{-2Cs}-e^{-2CT})\hat{\mathbb{E}}[|\alpha_s-\beta_s|^2]ds\\
		\le~&\frac{1}{2}\int_0^Te^{-2Cs}\hat{\mathbb{E}}[|\alpha_s-\beta_s|^2]ds.
	\end{split}
\end{equation}
This proves that for ${\mathcal{M}}_G^{2}(0,T;\mathbb{R}^N)$ endowed with the norm
$$
||X||:=\(\int_0^Te^{-2Cs}\hat{\mathbb{E}}[|X_s|^2]ds\)^{\frac{1}{2}},~X\in{\mathcal{M}}_G^{2}(0,T;\mathbb{R}^N),
$$
the map
$I$
is a contraction, and its unique fixed point $X=(X^{1,N},\cdots,X^{N,N})\in{\mathcal{M}}_{G}^{2}(0,T;\mathbb{R}^N)$ is the unique solution of \eqref{SDE1}.
The proof is complete now.
\end{proof}

\begin{theorem}\label{th3-1}
Suppose that $(\rm M1)$ and ${\rm(H1)}$-${\rm(H2)}$ hold true. Then,  for all $T>0,$ we have
\begin{equation*}
	\begin{aligned}
	\lim_{N\to \infty}	\sup_{1\le{i}\le{N}}\hat{\mathbb{E}}[\sup_{t\in[0,T]}|X_t^{i,N}-X_t^i|^2]=0,
	\end{aligned}
\end{equation*}
where $X^i$ is  the unique solution of the system of equations
\begin{equation}\label{lim1}
	\left\{
	\begin{split}
		&X_t^i=x+\int_0^t b(s,\varphi(m_s))ds+\int_0^t \sigma(s,X_s^i,\psi(m_s))dB^i_s,\ t\in[0,T],\ i\geq1,\\
		&m_t=x+\int_0^t b(s,\varphi(m_s))ds,\ t\in[0,T].
	\end{split}
	\right.
\end{equation}
In particular, $\hat{\mathbb{E}}[X_t^i]=m_t,$ $t\in[0,T]$, and equation \eqref{lim1} can also be written as
a mean-field SDE driven by a $G$-Brownian motion:
\begin{equation}\label{lim11}
	\begin{aligned}
		X_t^i=x+\int_0^t b(s,\varphi(\hat{\mathbb{E}}[X_s^i]))ds+\int_0^t \sigma(s,X_s^i,\psi(\hat{\mathbb{E}}[X_s^i]))dB^i_s,\ t\in[0,T],\ i\geq1.
	\end{aligned}
\end{equation}
\end{theorem}
\begin{proof}
From equation \eqref{SDE1} we deduce that
\begin{equation}\label{th3-1-1}
		\overline{X}^N_t=x+\frac{1}{N}\sum_{i=1}^N\int_0^tb(s,\hat{\mathbb{E}}[\varphi(\overline{X}^N_s)|B^1,\cdots,B^i])ds
	+\frac{1}{N}\sum_{i=1}^N\zeta^{i,N}_t,~t\in[0,T],
\end{equation}
where $\zeta^{i,N}_t:=\int_0^t\sigma(s,X_s^{i,N},\hat{\mathbb{E}}[\psi(\overline{X}^N_s)|B^1,\cdots,B^i])dB^i_s,$
$t\in[0,T].$ Thanks to (H2)
and Lemma \ref{le-wp1}, we obtain that $\{\sigma(s,X_s^{i,N},\hat{\mathbb{E}}[\psi(\overline{X}^N_s)|B^1,\cdots,B^i])\}_{s\in[0,T]}\in{M}^{(i),2}_G(0,T).$ Hence, it follows from
Lemma \ref{le-cross} that
\begin{equation*}
	\begin{aligned}
		\hat{\mathbb{E}}[\zeta^{i,N}_t\zeta^{k,N}_t]
		=0,\mbox{ and }\hat{\mathbb{E}}[-\zeta^{i,N}_t\zeta^{k,N}_t]
		=0,~t\in[0,T],~i\neq k.
	\end{aligned}
\end{equation*}
Then, from the boundedness of $\sigma$, we obtain
\begin{equation}\label{th3-1-2}
	\begin{aligned}
		&\hat{\mathbb{E}}\Big[\Big|\frac{1}{N}\sum_{i=1}^N\zeta^{i,N}_t\Big|^2\Big]=\frac{1}{N^2}\hat{\mathbb{E}}\Big[\sum_{i,k=1}^N\zeta^{i,N}_t\zeta^{k,N}_t\Big]=\frac{1}{N^2}\hat{\mathbb{E}}\Big[\sum_{i=1}^N|\zeta^{i,N}_t|^2\Big]\\
		\le~&\frac{1}{N^2}\sum_{i=1}^N\hat{\mathbb{E}}[|\zeta^{i,N}_t|^2]
		\le\frac{C(L,T,\bar{\sigma})}{N},~t\in[0,T].
	\end{aligned}
\end{equation}
Consider now the ordinary differential equation (ODE):
\begin{equation}\label{ODE1}
	\begin{aligned}
		m_t=x+\int_0^t b(s,\varphi(m_s))ds,\ t\in[0,T].
	\end{aligned}
\end{equation}
Obviously,  ODE \eqref{ODE1} has a unique solution $m$.
By using Proposition \ref{prop3-2}, (H1) and \eqref{th3-1-2} as well as the fact that $m$ is deterministic, we get that
\begin{equation*}
	\begin{aligned}
		\hat{\mathbb{E}}[|\overline{X}^N_t-{m}_t|^2]
		&= \hat{\mathbb{E}}\[\Big|\frac{1}{N}\sum_{i=1}^N\int_0^t\!b(s,\hat{\mathbb{E}}[\varphi(\overline{X}^N_s)|B^1,\cdots,B^i])ds-\!\int_0^t\! b(s,\varphi(m_s))ds
		+\frac{1}{N}\sum_{i=1}^N\zeta^{i,N}_t \Big|^2\]\\
		&\le\hat{\mathbb{E}}\[\frac{C(L)}{N^2}\Big|\sum_{i=1}^N\int_0^t\hat{\mathbb{E}}[|\overline{X}^N_s-m_s||B^1,\cdots,B^i]ds\Big|^2\] +2\hat{\mathbb{E}}\[\Big|\frac{1}{N}\sum_{i=1}^N\zeta^{i,N}_t \Big|^2\]\\
		&\le{C(L,T)}\int_0^t\hat{\mathbb{E}}[|\overline{X}^N_s-m_s|^2]ds +\frac{C(L,T,\bar{\sigma})}{N},~t\in[0,T].
	\end{aligned}
\end{equation*}
This together with Gronwall's inequality implies that
\begin{equation}\label{th3-1-3}
	\begin{aligned}
		\sup_{t\in[0,T]}\hat{\mathbb{E}}[|\overline{X}^N_t-{m}_t|^2]
		\le{{C}(L,T,\bar{\sigma})}{N}^{-1},
	\end{aligned}
\end{equation}
and so
\begin{equation}\label{th3-1-4}
	\begin{aligned}
		\sup_{t\in[0,T]}\hat{\mathbb{E}}[|\hat{\mathbb{E}}[f(\overline{X}^N_t)|B^1,\cdots,B^i]-f(m_t)|^2]
		&\le{L}^2\sup_{t\in[0,T]}\hat{\mathbb{E}}[|\overline{X}^N_t-{m}_t|^2]\\
		&\le{{C}(L,T,\bar{\sigma})}{N}^{-1},~f=\varphi,~\psi.
	\end{aligned}
\end{equation}
Consequently, by using \eqref{th3-1-4} and  a  standard
estimate for $G$-SDEs, we obtain that
\begin{equation}\label{rate1}
\begin{aligned}
	\hat{\mathbb{E}}[\sup_{t\in[0,T]}|X_t^{i,N}-X_t^i|^2]
		\le{{C}(L,T,\bar{\sigma})}{N}^{-1},\mbox{ for all }1\le{i}\le{N}.
\end{aligned}
\end{equation}
Finally, since $b$ and $m$ are deterministic, we see that
$$
\hat{\mathbb{E}}[X_t^i]=x+\int_0^t b(s, \varphi(m_s))ds=m_t,~t\in[0,T],~i\ge1.
$$
The proof is complete now.
\end{proof}
\begin{remark}\label{re-fut}\rm
For more general  systems,
the treatment of the SDE terms
$$
\frac{1}{N}\sum_{i=1}^{N}b(s,X_s^{i,N},\hat{\mathbb{E}}[\varphi(\overline{X}^N_s)|B^1,\cdots,B^i])ds\mbox{ and }\frac{1}{N}\sum_{i=1}^{N}h(s,X_s^{i,N},\hat{\mathbb{E}}[\varphi(\overline{X}^N_s)|B^1,\cdots,B^i])d\langle{B}^i\rangle_s
$$
is an interesting and challenging problem, which we leave for future investigation.
\end{remark}

We next consider the setting with common noise. In view of the chronological structure inherent in Peng's notion of independence, it is natural to consider two distinct types of common-noise regimes.
Let us first consider the  following system:
\begin{equation}\label{SDE2}
\begin{aligned}
		X_t^{i,N}=x&+\int_0^t\(A_sX_s^{i,N}+b(s,\hat{\mathbb{E}}[\varphi_1(\overline{X}^N_s)|B^0,\cdots,B^i])\)ds\\
		&+\int_0^th_0(s,\hat{\mathbb{E}}[\varphi_2(\overline{
			X}^N_s)|B^0])d\langle{B}^0\rangle_s
		+\int_0^t\sigma_0(s,\hat{\mathbb{E}}[\varphi_3(\overline{X}^N_s)|B^0])dB^0_s\\
		&+\int_0^t\sigma(s,X_s^{i,N},\hat{\mathbb{E}}[\varphi_4(\overline{
			X}^N_s)|B^0,\cdots,B^i])dB^i_s,~t\in[0,T],~1\le{i}\le{N},
\end{aligned}
\end{equation}
where  ${B}^0$ is a common $G$-Brownian motion, and $\{B^i\}_{i\ge1}$ is independent of it. Moreover,
$A:[0,T]\to\mathbb{R}$ is a  Borel measurable function,
and $b,~h_0,~\sigma_0:[0,T]\times\mathbb{R}\to\mathbb{R}$,  $\sigma:[0,T]\times\mathbb{R}^2\to\mathbb{R}$, and $\varphi_k:\mathbb{R}\to\mathbb{R},$ $1\le{k}\le{4}$, are  given Borel measurable  functions satisfying the following assumption:
\begin{itemize}
\item[\bf{(H3)}]
There exists some positive constant $L$ such that, for all
$t\in [0,T],$ $x,~x',~y,~y'\in\mathbb{R}$,
\begin{equation*}
\begin{aligned}
	&|\sigma(t,x,y)-\sigma(t,x',y')|\leq L(|x-x'|+|y-y'|),~
	|A_t|\vee|\varphi_k(0)|\vee|\sigma(t,0,0)|\vee|f(t,0)|\le{L},\\
	&|\varphi_k(x)-\varphi_k(x')|\le{L}|x-x'|,~|f(t,x)-f(t,x')|\leq L|x-x'|,~1\le{k}\le{4},~f=b,~h_0,~\sigma_0.
\end{aligned}
\end{equation*}
\end{itemize}
\begin{remark}\label{re-com1}\rm
In \eqref{SDE2}, the common-noise coefficients are chosen to depend on the common noise alone. This ensures that the corresponding integrands belong to the stochastic integration space associated with $(B^0)$. Moreover, it makes the common terms measurable with respect to the common-noise coordinate and allows us to derive the closed equation \eqref{G-sde1}
for the conditional mean.
\end{remark}

Recall that, in our current setting,
\begin{equation*}
	\begin{aligned}
		L_{i p}(\Omega_{T})=\{&\varphi\big(
		(B^0_{t_{1}}, \cdots, B^0_{t_{n}}-B^0_{t_{n-1}}),(B^1_{t_{1}}, \cdots, B^1_{t_{n}}-B^1_{t_{n-1}}),\cdots,
		(B^m_{t_{1}}, \cdots, B^m_{t_{n}}-B^m_{t_{n-1}})\big):\\
		& m,~n \in \mathbb{N},
		~0 \leq t_{1}<t_{2} \cdots<t_{n} \leq T, ~\varphi \in C_{b . L i p}(\mathbb{R}^{(m+1)\times n})\}.
	\end{aligned}
\end{equation*}
\begin{equation*}
	\begin{aligned}
		L^{(i)}_{i p}(\Omega_{t}) :=\{&\varphi\big((B^0_{t_{1}}, \cdots, B^0_{t_{n}}-B^0_{t_{n-1}}),(B^1_{t_{1}},  \cdots, B^1_{t_{n}}-B^1_{t_{n-1}}),\cdots,(B^i_{t_{1}},  \cdots, B^i_{t_{n}}-B^i_{t_{n-1}})\big): \\
		&
		n \in \mathbb{N},~0 \leq t_{1}<t_{2} \cdots<t_{n} \leq t, ~\varphi \in C_{b . L i p}(\mathbb{R}^{(i+1)\times n})\},~t\in[0,T],~i\ge0,
	\end{aligned}
\end{equation*}
and
\begin{equation*}
	\begin{aligned}
		M_{G}^{(i),p,0}(0, T )&:=\{\eta_{s}(\omega)=\displaystyle{\sum}_{j=0}^{N-1} \xi^i_{j}(\omega) I_{(s_{j}, s_{j+1}]}(s): N\geq1,~s_{0}< \cdots< s_{N}\\
		&  \qquad\mbox{ partition of } [0,T],\ \xi^i_{j} \in L_{G}^{(i),p}(\Omega_{s_{j}}), 0\le j\le N-1\},~i\ge0,
	\end{aligned}
\end{equation*}
and  also refer to  the corresponding  definition of $L_{G}^{p}(\Omega_T)$, ${M}_{G}^{p}(0, T ),$ $L_{G}^{(i),p}(\Omega_{t})$, and ${M}_{G}^{(i),p}(0, T )$,  $i\ge0$, $p\ge1.$

Under (M1) and (H3), by a similar argument as that used for the
proof of Lemma \ref{le-wp1}, we get that for every $N\ge1$, system \eqref{SDE2} has a unique
solution $X^{i,N}\in{M}_{G}^{(i),2}(0,T;\mathbb{R}),$ $1\le{i}\le{N}.$
\begin{theorem}\label{th-com1}
Suppose that $(\rm M1)$ and $(\rm H2)$-$(\rm H3)$ hold true.  Then,  for all $T>0,$ we have
\begin{equation*}
	\begin{aligned}
		\lim_{N\to \infty}\sup_{1\le{i}\le{N}}\hat{\mathbb{E}}[\sup_{t\in[0,T]}|X_t^{i,N}-X_t^{i}|^2]=0,
	\end{aligned}
\end{equation*}
where $X^i$ is  the unique solution of the limit equation
\begin{equation}\label{lim2}
	\left\{
	\begin{split}
		&X_t^{i}=x+\int_0^t\{A_sX_s^{i}+b(s,\varphi_1(m_s))\}ds
		+\int_0^th_0(s,\varphi_2(m_s))d\langle{B}^0\rangle_s\\
		&\qquad
		+\int_0^t\sigma_0(s,\varphi_3(m_s))dB^0_s+\int_0^t\sigma(s,X_s^{i},\varphi_4(m_s))dB^i_s,~t\in[0,T],~i\geq1,\\
		&m_t=x+\int_0^t \{A_sm_s+b(s,\varphi_1(m_s))\}ds
		+\int_0^th_0(s,\varphi_2(m_s))d\langle{B}^0\rangle_s\\
		&\qquad
		+\int_0^t\sigma_0(s,\varphi_3(m_s))dB^0_s
		,~t\in[0,T].
	\end{split}
	\right.
\end{equation}
In particular, $\hat{\mathbb{E}}[X_t^{i}|B^0]=m_t,$ $t\in[0,T]$, and equation \eqref{lim2} can also be written as
a conditional mean-field $G$-SDE with common noise:
\begin{equation}\label{lim2-2}
	\begin{aligned}
		X_t^{i}&=x+\int_0^t\{A_sX_s^{i}+b(s,\varphi_1(\hat{\mathbb{E}}[X_s^{i}|B^0]))\}ds
		+\int_0^th_0(s,\varphi_2(\hat{\mathbb{E}}[X_s^{i}|B^0]))d\langle{B}^0\rangle_s\\
		&\quad
		+\int_0^t\sigma_0(s,\varphi_3(\hat{\mathbb{E}}[X_s^{i}|B^0]))dB^0_s+\int_0^t\sigma(s,X_s^{i},\varphi_4(\hat{\mathbb{E}}[X_s^{i}|B^0]))dB^i_s,~t\in[0,T],~i\geq1.
	\end{aligned}
\end{equation}
\end{theorem}
\begin{proof}
From  equation \eqref{SDE2} we obtain that
\begin{equation*}
\begin{aligned}
	\overline{X}^N_t&=x+\int_0^t\(A_s\overline{X}^N_s+\frac{1}{N}\sum_{i=1}^Nb(s,\hat{\mathbb{E}}[\varphi_1(\overline{X}^N_s)|B^0,\cdots,B^i])\)ds\\
	&\quad+\int_0^th_0(s,\hat{\mathbb{E}}[\varphi_2(\overline{
		X}^N_s)|B^0])d\langle{B}^0\rangle_s
	+\int_0^t\sigma_0(s,\hat{\mathbb{E}}[\varphi_3(\overline{X}^N_s)|B^0])dB^0_s
	+\frac{1}{N}\sum_{i=1}^N\zeta^{i,N}_t,~t\in[0,T],
\end{aligned}
\end{equation*}
where $\zeta^{i,N}_t:=\int_0^t\sigma(s,X_s^{i,N},\hat{\mathbb{E}}[\varphi_4(\overline{X}^N_s)|B^0,\cdots,B^i])dB^i_s,$
$t\in[0,T].$ By a similar argument as that used for the
proof of \eqref{th3-1-2}, we get
\begin{equation}\label{com1-1}
	\begin{aligned}
	\hat{\mathbb{E}}\Big[\Big|\frac{1}{N}\sum_{i=1}^N\zeta^{i,N}_t\Big|^2\Big]
	\le\frac{C(L,T,\bar{\sigma})}{N},~t\in[0,T].
	\end{aligned}
\end{equation}
Let us consider the $G$-SDE
\begin{equation}\label{G-sde1}
	\begin{aligned}
		m_t=x&+\int_0^t \{A_sm_s+b(s,\varphi_1(m_s))\}ds
		+\int_0^th_0(s,\varphi_2(m_s))d\langle{B}^0\rangle_s\\
		&
		+\int_0^t\sigma_0(s,\varphi_3(m_s))dB^0_s
		,~t\in[0,T].
	\end{aligned}
\end{equation}
It is easy to check that $G$-SDE \eqref{G-sde1} has a unique solution $m\in{M}^{(0),2}_G(0,T),$ and so
\begin{equation*}
	\begin{aligned}
\hat{\mathbb{E}}[\varphi_k(m_s)|B^0,\cdots,B^i]=\varphi_k(m_s),~k=1,4,
\mbox{ and }\hat{\mathbb{E}}[\varphi_k(m_s)|B^0]=\varphi_k(m_s),~k=2,3.
\end{aligned}
\end{equation*}
Thus,
by $G$-SDE standard estimates and \eqref{com1-1} we see that
\begin{equation}\label{m-lim-1}
		\sup_{t\in[0,T]}\hat{\mathbb{E}}[|\overline{X}^N_t-m_t|^2]
		\le{C(L,T,\bar{\sigma})}\sup_{t\in[0,T]}
		\hat{\mathbb{E}}\Big[\Big|\frac{1}{N}\sum_{i=1}^N\zeta^{i,N}_t\Big|^2\Big]
		\le{C(L,T,\bar{\sigma})}{N}^{-1},
\end{equation}
and
\begin{equation}\label{rate2}
\begin{aligned}
	\hat{\mathbb{E}}[\sup_{t\in[0,T]}|X_t^{i,N}-X_t^{i}|^2]
	\le{C}(L,T,\bar{\sigma})\sup_{t\in[0,T]}\hat{\mathbb{E}}[|\overline{X}^N_t-m_t|^2]
	\le{C(L,T,\bar{\sigma})}{N}^{-1},
\end{aligned}
\end{equation}
for all $1\le{i}\le{N}.$
On the other hand,
from \eqref{lim2} and \eqref{G-sde1} we obtain for $Y_t=\exp\{-\int_0^tA_sds\}$ that
\begin{equation*}
	\begin{aligned}
		Y_tX_t^{i}&=x+\int_0^tY_sb(s,\varphi_1(m_s))ds
		+\int_0^tY_sh_0(s,\varphi_2(m_s))d\langle{B}^0\rangle_s\\
		&\qquad
		+\int_0^tY_s\sigma_0(s,\varphi_3(m_s))dB^0_s+\int_0^tY_s\sigma(s,X_s^{i},\varphi_4(m_s))dB^i_s,~t\in[0,T],~i\geq1,
	\end{aligned}
\end{equation*}
and
\begin{equation*}
	\begin{aligned}
		Y_tm_t&=x+\int_0^tY_sb(s,\varphi_1(m_s))ds
		+\int_0^tY_sh_0(s,\varphi_2(m_s))d\langle{B}^0\rangle_s\\
		&\qquad
		+\int_0^tY_s\sigma_0(s,\varphi_3(m_s))dB^0_s,~t\in[0,T].
	\end{aligned}
\end{equation*}
Since $X^i\in{M}^{(i),2}_G(0,T)$ and $\sigma$ is bounded,
it follows  that $\{Y_s\sigma(s,X_s^{i},\varphi_4(m_s))\}_{s\in[0,T]}\in{M}^{(i),2}_G(0,T)$, for all
$i\ge1.$
This together with Propositions \ref{prop3-2}-\ref{prop3-3} and Lemma \ref{le-con-G} as well as the positivity of $Y_t$ 
implies that
\begin{equation*}
	\begin{aligned}
	&Y_t\hat{\mathbb{E}}[ X_t^{i}|B^0]=\hat{\mathbb{E}}[Y_t X_t^{i}|B^0]\\
	=~&x+\int_0^tY_sb(s,\varphi_1(m_s))ds
	+\int_0^tY_sh_0(s,\varphi_2(m_s))d\langle{B}^0\rangle_s
	+\int_0^tY_s\sigma_0(s,\varphi_3(m_s))dB^0_s=Y_t m_t,
	\end{aligned}
\end{equation*}
and so
$\hat{\mathbb{E}}[X_t^{i}|B^0]=m_t,$ $t\in[0,T]$.
The proof is complete now.
\end{proof}

We now consider another type of common-noise setting. More precisely, we investigate the following system:
\begin{equation}\label{SDE3}
	\begin{aligned}
		X_t^{i,N}=x&+\int_0^t\(A_sX_s^{i,N}+b(s,\hat{\mathbb{E}}[\varphi_1(\overline{X}^N_s)|B^1,\cdots,B^i])\)ds\\
		&+\int_0^t\(C_sX_s^{i,N}+h_0(s,\hat{\mathbb{E}}[\varphi_2(\overline{
			X}^N_s)|B^1,\cdots,B^i])\)d\langle\widetilde{B}\rangle_s\\
		&+\int_0^t\(D_sX_s^{i,N}+\sigma_0(s,\hat{\mathbb{E}}[\varphi_3(\overline{X}^N_s)|B^1,\cdots,B^i])\)d\widetilde{B}_s\\
		&+\int_0^t\sigma(s,\hat{\mathbb{E}}[\varphi_4(\overline{
			X}^N_s)|B^1,\cdots,B^i])dB^i_s,~t\in[0,T],~1\le{i}\le{N},
	\end{aligned}
\end{equation}
where  $\widetilde{B}$ is a common $G$-Brownian motion which is independent of $\{B^i\}_{i\ge1}.$ Also here $\{B^i\}_{i\ge1}$ denotes an i.i.d. sequence of $G$-Brownian motions. Moreover,
$A,~C,~D:[0,T]\to\mathbb{R}$ are  Borel measurable functions, 
and $b,~h_0,~\sigma_0,~\sigma:[0,T]\times\mathbb{R}\to\mathbb{R}$,
$\varphi_k:\mathbb{R}\to\mathbb{R},$ $1\le{k}\le{4}$, are  given Borel measurable  functions satisfying the following assumption:
\begin{itemize}
	\item[\bf{(H4)}]
	There exists some positive constant $L$ such that, for all
	$t\in [0,T],$ $x,~x'\in\mathbb{R}$,
	\begin{equation*}
		\begin{aligned}
			&|f(t,x)-f(t,x')|\leq L|x-x'|,~	|A_t|\vee|C_t|\vee|D_t|\vee|\varphi_k(0)|\vee|f(t,0)|\le{L},~f=b,~h_0,~\sigma_0,~\sigma,\\
			&|\varphi_k(x)-\varphi_k(x')|\le{L}|x-x'|,~1\le{k}\le{4}.
		\end{aligned}
	\end{equation*}
\end{itemize}
\begin{remark}\label{re-com2}\rm
We point out that unlike in  \eqref{SDE2}, where $\{B^i\}_{i\ge1}$
 is independent of the common $G$-noise $B^0,$ here the common $G$-noise $\widetilde{B}$ in \eqref{SDE3} is independent of $\{B^i\}_{i\ge1}$. 
 This changes radically the problem. So, in system \eqref{SDE3}, if $\sigma$  depended on $X_s^{i,N},$
 then the stochastic integral
 $$
 \int_0^t\sigma(s,X_s^{i,N},\hat{\mathbb{E}}[\varphi_4(\overline{
 	X}^N_s)|B^1,\cdots,B^i])dB^i_s
 $$
would  not be well defined.
Indeed,  $\widetilde{B}$ is independent of  $\{B^i\}_{i\ge1}$ but
$X_s^{i,N}$ depends namely on $\widetilde{B}_{\cdot\wedge{s}}$,
which implies that
$B_{s+\delta}^i-B_s^i$, $\delta>0,$ is not independent of $X_s^{i,N}$, $i\ge1.$
\end{remark}

Recall that, in our current setting,
\begin{equation*}
	\begin{aligned}
		L_{i p}(\Omega_{T})=\{&\varphi\big(
		(B^1_{t_{1}}, \cdots, B^1_{t_{n}}-B^1_{t_{n-1}}),\cdots,
		(B^m_{t_{1}}, \cdots, B^m_{t_{n}}-B^m_{t_{n-1}}),(\widetilde{B}_{t_{1}}, \cdots, \widetilde{B}_{t_{n}}-\widetilde{B}_{t_{n-1}})\big):\\
		& m,~n \in \mathbb{N},
		~0 \leq t_{1}<t_{2} \cdots<t_{n} \leq T, ~\varphi \in C_{b . L i p}(\mathbb{R}^{(m+1)\times n})\},
	\end{aligned}
\end{equation*}
\begin{equation*}
	\begin{aligned}
		L^{(i)}_{i p}(\Omega_{t}) :=\{&\varphi\big((B^1_{t_{1}},  \cdots, B^1_{t_{n}}-B^1_{t_{n-1}}),\cdots,(B^i_{t_{1}},  \cdots, B^i_{t_{n}}-B^i_{t_{n-1}}),(\widetilde{B}_{t_{1}}, \cdots, \widetilde{B}_{t_{n}}-\widetilde{B}_{t_{n-1}})\big): \\
		&
		n \in \mathbb{N},~0 \leq t_{1}<t_{2} \cdots<t_{n} \leq t, ~\varphi \in C_{b . L i p}(\mathbb{R}^{(i+1)\times n})\},~t\in[0,T],~i\ge1,
	\end{aligned}
\end{equation*}
and
\begin{equation*}
	\begin{aligned}
		M_{G}^{(i),p,0}(0, T )&:=\{\eta_{s}(\omega)=\displaystyle{\sum}_{j=0}^{N-1} \xi^i_{j}(\omega) I_{(s_{j}, s_{j+1}]}(s): N\geq1,~s_{0}< \cdots< s_{N}\\
		&  \qquad\mbox{ partition of } [0,T],\ \xi^i_{j} \in L_{G}^{(i),p}(\Omega_{s_{j}}), 0\le j\le N-1\},~i\ge1,
	\end{aligned}
\end{equation*}
and  also refer to  the corresponding  definition of $L_{G}^{p}(\Omega_T)$, ${M}_{G}^{p}(0, T ),$ $L_{G}^{(i),p}(\Omega_{t})$, and ${M}_{G}^{(i),p}(0, T )$,  $i\ge1$, $p\ge1.$

Let us define
\begin{equation*}
	\begin{aligned}
		\widetilde{L}_{i p}(\Omega_{T}):=\{\varphi(\widetilde{B}_{t_{1}},  \cdots, \widetilde{B}_{t_{n}}-\widetilde{B}_{t_{n-1}}):n \in \mathbb{N},
		~0 \leq t_{1}<t_{2} \cdots<t_{n} \leq T, ~\varphi \in C_{b . L i p}(\mathbb{R}^{1\times n})\}.
	\end{aligned}
\end{equation*}
For every $p \geq 1$, we denote by $\widetilde{L}_{G}^{p}(\Omega_{t})$  the completion of $\widetilde{L}_{i p}(\Omega_{t})$  under the norm $\|X\|_{p}:=(\hat{\mathbb{E}}[|X|^{p}])^{1 / p} .$
We shall also introduce the space

$\begin{array}{lll}
	\widetilde{M}_{G}^{p,0}(0, T )&=&\{\eta_{s}(\omega)=\displaystyle{\sum}_{i=0}^{N-1} \xi_{i}(\omega) I_{(s_{i}, s_{i+1}]}(s): N\geq1,~s_{0}< \cdots< s_{N}\\
	& & \qquad\mbox{ partition of } [0,T],\ \xi_{i} \in \widetilde{L}_{G}^p(\Omega_{s_{i}}), 0\le i\le N-1\},
\end{array}$

\noindent and we denote by  $\widetilde{M}_{G}^{p}(0, T )$ the completion of $\widetilde{M}_{G}^{p,0}(0, T )$ under the norm  $\| \cdot \|_{{M}_{G}^{p}}:= (\int_{0}^{T} \hat{\mathbb{E}}[|\cdot |^{p} ]d s)^{\frac{1}{p}}.$

Under (M1) and (H4), by a similar argument as that used for the
proof of Lemma \ref{le-wp1}, we can show that, for every $N\ge1$, system \eqref{SDE3} has a unique
solution $X^{i,N}\in{M}_{G}^{2}(0,T;\mathbb{R}),$ $1\le{i}\le{N}.$
\begin{theorem}\label{th-com2}
Suppose that $(\rm M1)$ and $(\rm H4)$ hold true.  Then,  for all $T>0,$ we have
\begin{equation*}
	\begin{aligned}
		\lim_{N\to \infty}\sup_{1\le{i}\le{N}}\hat{\mathbb{E}}[\sup_{t\in[0,T]}|X_t^{i,N}-X_t^{i}|^2]=0,
	\end{aligned}
\end{equation*}
where $X^i$ is  the unique solution of the limit equation
\begin{equation}\label{lim3}
	\left\{
	\begin{split}
		&X_t^{i}=x+\int_0^t\{A_sX_s^{i}+b(s,\hat{\mathbb{E}}[\varphi_1(m_s)])\}ds
		+\int_0^t\{C_sX_s^{i}+h_0(s,\hat{\mathbb{E}}[\varphi_2(m_s)])\}d\langle\widetilde{B}\rangle_s\\
		&\qquad
		+\int_0^t\!\{D_sX_s^{i}+\sigma_0(s,\hat{\mathbb{E}}[\varphi_3(m_s)])\}d\widetilde{B}_s+\int_0^t\!\sigma(s,\hat{\mathbb{E}}[\varphi_4(m_s)])dB^i_s,~t\in[0,T],~i\geq1,\\
		&m_t=x+\int_0^t \{A_sm_s+b(s,\hat{\mathbb{E}}[\varphi_1(m_s)])\}ds
		+\int_0^t\{C_sm_s+h_0(s,\hat{\mathbb{E}}[\varphi_2(m_s)])\}d\langle\widetilde{B}\rangle_s\\
		&\qquad
		+\int_0^t\{D_sm_s+\sigma_0(s,\hat{\mathbb{E}}[\varphi_3(m_s)])\}d\widetilde{B}_s
		,~t\in[0,T].
	\end{split}
	\right.
\end{equation}
\end{theorem}
\begin{proof}
From  equation \eqref{SDE3} we see that
\begin{equation*}
	\begin{aligned}
		\overline{X}^N_t=x&+\int_0^t\(A_s\overline{X}^N_s+\frac{1}{N}\sum_{i=1}^Nb(s,\hat{\mathbb{E}}[\varphi_1(\overline{X}^N_s)|B^1,\cdots,B^i])\)ds\\
		&+\int_0^t\(C_s\overline{X}^N_s+\frac{1}{N}\sum_{i=1}^Nh_0(s,\hat{\mathbb{E}}[\varphi_2(\overline{
			X}^N_s)|B^1,\cdots,B^i])\)d\langle\widetilde{B}\rangle_s\\
		&+\int_0^t\(D_s\overline{X}^N_s+\frac{1}{N}\sum_{i=1}^N\sigma_0(s,\hat{\mathbb{E}}[\varphi_3(\overline{X}^N_s)|B^1,\cdots,B^i])\)d\widetilde{B}_s
		+\frac{1}{N}\sum_{i=1}^N\zeta^{i,N}_t,~t\in[0,T],
	\end{aligned}
\end{equation*}
where $\zeta^{i,N}_t:=\int_0^t\sigma(s,\hat{\mathbb{E}}[\varphi_4(\overline{X}^N_s)|B^1,\cdots,B^i])dB^i_s,$
$t\in[0,T].$
Note that, thanks to (H4),
\begin{equation*}
	\begin{aligned}
		&\hat{\mathbb{E}}\Big[\Big|\frac{1}{N}\sum_{i=1}^N\zeta^{i,N}_t\Big|^2\Big]\le\frac{1}{N}\sum_{i=1}^N\hat{\mathbb{E}}\Big[|\zeta^{i,N}_t|^2\Big]\le\frac{\overline{\sigma}^2}{N}\sum_{i=1}^N\hat{\mathbb{E}}\Big[\int_0^t|\sigma(s,\hat{\mathbb{E}}[\varphi_4(\overline{X}^N_s)|B^1,\cdots,B^i])|^2ds\Big]\\
		\le~&{C(L,T,\bar{\sigma})}+C(L,\bar{\sigma})\int_0^t \hat{\mathbb{E}}[|\overline{X}^N_s|^2] ds,~t\in[0,T].
	\end{aligned}
\end{equation*}
Then, we deduce from (H4) that
\begin{equation*}
	\begin{aligned}
		\hat{\mathbb{E}}[|\overline{X}^N_t|^2]\le{C(L,T,\bar{\sigma},x)}+C(L,T,\bar{\sigma})\int_0^t \hat{\mathbb{E}}[|\overline{X}^N_s|^2] ds,~t\in[0,T],
	\end{aligned}
\end{equation*}
which together with Gronwall's inequality implies that
\begin{equation}\label{com2-1}
	\begin{aligned}
		\sup_{t\in[0,T]}\hat{\mathbb{E}}[|\overline{X}^N_t|^2]\le{C(L,T,\bar{\sigma},x)}.
	\end{aligned}
\end{equation}
Consequently, it follows from (H4) and \eqref{com2-1} that
\begin{equation*}
	\begin{aligned}
		\int_0^T\hat{\mathbb{E}}[|\sigma(s,\hat{\mathbb{E}}[\varphi_4(\overline{X}^N_s)|B^1,\cdots,B^i])|^2]ds
		\le
		{C(L,T)}+C(L)\int_0^T \hat{\mathbb{E}}[|\overline{X}^N_s|^2] ds
		\le{C(L,T,\bar{\sigma},x)},~i\ge1.
		\end{aligned}
\end{equation*}
This implies that $\{\sigma(s,\hat{\mathbb{E}}[\varphi_4(\overline{X}^N_s)|B^1,\cdots,B^i])\}_{s\in[0,T]}$, $i\ge1,$ is bounded in ${M}^{(i),2}_G(0,T).$  Hence,
by a similar argument as that used for the
proof of \eqref{th3-1-2}, we get
\begin{equation}\label{com2-2}
	\begin{aligned}
		\hat{\mathbb{E}}\Big[\Big|\frac{1}{N}\sum_{i=1}^N\zeta^{i,N}_t\Big|^2\Big]
		\le\frac{C(L,T,\bar{\sigma},x)}{N},~t\in[0,T],~N\ge1.
	\end{aligned}
\end{equation}
Let us consider the $G$-SDE
\begin{equation}\label{G-sde2}
	\begin{aligned}
		m_t=x&+\int_0^t \{A_sm_s+b(s,\hat{\mathbb{E}}[\varphi_1(m_s)])\}ds
		+\int_0^t\{C_sm_s+h_0(s,\hat{\mathbb{E}}[\varphi_2(m_s)])\}d\langle\widetilde{B}\rangle_s\\
		&
		+\int_0^t\{D_sm_s+\sigma_0(s,\hat{\mathbb{E}}[\varphi_3(m_s)])\}d\widetilde{B}_s
		,~t\in[0,T].
	\end{aligned}
\end{equation}
It is easy to check that $G$-SDE \eqref{G-sde2} has a unique solution $m\in\widetilde{M}^{2}_G(0,T)$. As $\widetilde{B}$ is independent of  $\{B^i\}_{i\ge1}$, 
$\hat{\mathbb{E}}[\varphi_j(m_s)|B^1,\cdots,B^i]
=\hat{\mathbb{E}}[\varphi_j(m_s)]$, $j=1,2,3,4$ (Indeed, we use the definition of $\hat{\mathbb{E}}[\cdot|B^1,\cdots,B^i]$).
This allows us to estimate $\hat{\mathbb{E}}[|\overline{X}^N_t-m_t|^2].$
Indeed, for $\psi_1=b,$ $\psi_2=h_0,$ $\psi_3=\sigma_0,$ resp., we have
\begin{equation*}
	\begin{aligned}
		&\hat{\mathbb{E}}\[\Big|\frac{1}{N}\sum_{i=1}^N\psi_j(s,\hat{\mathbb{E}}[\varphi_j(\overline{X}^N_s)|B^1,\cdots,B^i])
		-\psi_j(s,\hat{\mathbb{E}}[\varphi_j(m_s)]) \Big|^2\]\\
		\le~&\frac{1}{N}\sum_{i=1}^N\hat{\mathbb{E}}\[\Big|\psi_j(s,\hat{\mathbb{E}}[\varphi_j(\overline{X}^N_s)|B^1,\cdots,B^i])
		-\psi_j(s,\hat{\mathbb{E}}[\varphi_j(m_s)|B^1,\cdots,B^i]) \Big|^2\]\\
		\le~&C(L)\frac{1}{N}\sum_{i=1}^N\hat{\mathbb{E}}\[ \hat{\mathbb{E}}[|\overline{X}^N_s-m_s|^2 |B^1,\cdots,B^i]\]\\
		=~&C(L) \hat{\mathbb{E}}[|\overline{X}^N_s-m_s|^2],~s\in[0,T],~j=1,2,3.
	\end{aligned}
\end{equation*}
Hence, by using $G$-SDE standard estimates and \eqref{com2-2}, we obtain that
\begin{equation}\label{m-lim}
	\sup_{t\in[0,T]}\hat{\mathbb{E}}[|\overline{X}^N_t-m_t|^2]
	\le{C(L,T,\bar{\sigma})}\sup_{t\in[0,T]}
	\hat{\mathbb{E}}\Big[\Big|\frac{1}{N}\sum_{i=1}^N\zeta^{i,N}_t\Big|^2\Big]
	\le{C(L,T,\bar{\sigma},x)}{N}^{-1},
\end{equation}
and so
\begin{equation}\label{rate3}
	\begin{aligned}
		\hat{\mathbb{E}}[\sup_{t\in[0,T]}|X_t^{i,N}-X_t^{i}|^2]
		\le{C}(L,T,\bar{\sigma})\sup_{t\in[0,T]}\hat{\mathbb{E}}[|\overline{X}^N_t-m_t|^2]
		\le{C(L,T,\bar{\sigma},x)}{N}^{-1},
	\end{aligned}
\end{equation}
for all $1\le{i}\le{N}.$
The proof is complete now.
\end{proof}
%%%%%%%%%%%%%%%%%%%%%%%%%%%%%%%%%%%%%%%%%%%%%%%%%%%%%%%%%%%%%%%%%%%%%%%
%%%%%%%%%%%%%%%%%%%%%%%%%%%%%%%%%%%%%%%%%%%%%%%%%%%%%%%%%%%%%%%%%%%%%%%
%%%%%%%%%%%%%%%%%%%%%%%%%%%%%%%%%%%%%%%%%%%%%%%%%%%%%%%%%%%%%%%%%%%%%%%
%%%%%%%%%%%%%%%%%%%%%%%%%%%%%%%%%%%%%%%%%%%%%%%%%%%%%%%%%%%%%%%%%%%%%%%
\section{Large stochastic systems with mean-field interaction.}\label{sec4}
Unlike the previous section, in this section the interaction
of the individuals of the different generations
in the system is studied   in the mean-field sense with interaction through
the distribution of their empirical measure. This has the consequence 
that under the $G$-expectation the  i.i.d. assumption in Peng's sense for $B^i,~i\geq1,$ implies that also the dynamics of the individuals
$\{X^{i,N}\}_{i=1}^N$ and $\{X^{i}\}_{i=1}^\infty$ are i.i.d. ($X^{i,N}$ and $X^{i}$ are defined in \eqref{SDE4} and \eqref{lim4}, respectively), so that    Peng's law of large numbers under the $G$-expectation can be applied.

\subsection{Well-posedness of the limit equation.}\label{sec4-1}
Let ${\Theta}^l:={Lip}(\mathbb{R}^{l};\mathbb{R})
\times{{Lip}}(\mathbb{R};\mathbb{R})$ and ${\Theta}^{l,0}_1:={{Lip}^0_1}(\mathbb{R}^{l};\mathbb{R})
\times{{Lip^0_1}}(\mathbb{R};\mathbb{R})$,
where $Lip(\mathbb{R}^{l};\mathbb{R})$ denotes the space of all Lipschitz functions $\varphi:\mathbb{R}^l\to\mathbb{R}$, and
${Lip^0_1}(\mathbb{R}^{l};\mathbb{R})$ denotes that of all Lipschitz functions $\varphi:\mathbb{R}^l\to\mathbb{R}$ with Lipschitz constant 1 and $\varphi({0})=0$.
We denote by $\mathfrak{F}^l$ the set of all functionals $\mathbb{F}: \Theta^l \to \mathbb{R}$ satisfying
$
\sup_{(\varphi, \psi) \in \Theta_1^{l,0}} |\mathbb{F}(\varphi, \psi)| < \infty
$
and the following two compatibility properties:

\medskip

\noindent (i)  $\mathbb{F}(\varphi, a\psi + b) = a\mathbb{F}(\varphi, \psi) + b,$ for all $(\varphi, \psi) \in \Theta^l$, $a \geq 0$ and $b \in \mathbb{R};$

\medskip

\noindent (ii)  $\mathbb{F}(a\varphi + b, \psi) = \mathbb{F}(\varphi, \psi(a \cdot + b)),$ for all $(\varphi, \psi) \in \Theta^l$ and $a,~ b \in \mathbb{R}$.

\noindent Here $\psi(a \cdot + b)$ denotes the function $y \mapsto \psi(ay + b)$.
Let us introduce a metric in $\mathfrak{F}^l$ by setting
\begin{equation}\label{d}
{d}(\mathbb{F},\mathbb{F}')
:=\sup_{(\varphi,\psi)\in{\Theta}^{l,0}_1}|\mathbb{F}(\varphi,\psi)-\mathbb{F}'(\varphi,\psi)|,
\end{equation}
for $\mathbb{F},~\mathbb{F}'\in\mathfrak{F}^l.$
For convenience, we write  $\Theta={\Theta}^1$,   ${\Theta}^{0}_1={\Theta}^{1,0}_1$ and
$\mathfrak{F}=\mathfrak{F}^1$.
We shall also define
 $\mathbb{F}_\xi:{\Theta}^{l}\to\mathbb{R}$,
$$
\mathbb{F}_\xi(\varphi,\psi):=\sup_{P\in\mathcal{P}}\psi(E_P[\varphi(\xi)]),
~(\varphi,\psi)\in{\Theta}^{l},
$$
where $\xi\in{L}^1_G(\Omega;\mathbb{R}^l)$.
Obviously, $\mathbb{F}_\xi\in\mathfrak{F}^{l}$ for all $\xi\in{L}^1_G(\Omega_T;\mathbb{R}^l)$,
and $F_\xi(\varphi)=\mathbb{F}_\xi(\varphi,\psi)$ when we choose
$\varphi\in{L}ip(\mathbb{R}^{l};\mathbb{R})$ and $\psi(x)=x,$ $x\in\mathbb{R}.$ Here ${F}_\xi$ denotes
Peng's $G$-distribution.
Notice that, if $\psi$ is  increasing, then
$\mathbb{F}_\xi(\varphi,\psi)
=\psi(\hat{\mathbb{E}}[\varphi(\xi)])
=\psi({F}_\xi(\varphi)).$
Recalling \eqref{d}, we also observe that
\begin{equation}\label{1-d}
	\begin{aligned}
{d}(\mathbb{F}_\xi,\mathbb{F}_\eta)
&=\sup_{(\varphi,\psi)\in{\Theta}^{l,0}_1}|\sup_{P\in\mathcal{P}}\psi(E_P[\varphi(\xi)])
-\sup_{P\in\mathcal{P}}\psi(E_P[\varphi(\eta)])|\\
&\le\hat{\mathbb{E}}[|\xi-\eta|],~\xi,~\eta\in{L}^1_G(\Omega_T;\mathbb{R}^l).
	\end{aligned}
\end{equation}

The key role  in our approach in this section is played by a mean-field $G$-SDE of the following  form:
\begin{equation}\label{2-MFGSDE}
\left\{\begin{split}
d X_{t}&=b(t,X_t,\mathbb{F}_{X_t}) d t
           + h(t,X_t,\mathbb{F}_{X_t}) d\langle B\rangle_{t}
           + \sigma(t,X_t,\mathbb{F}_{X_t})d B_{t},\ t\in[0, T],\\
X_{0}&=x\in\mathbb{R},
\end{split}\right.
\end{equation}
where $b, ~h,~ \sigma: \Omega_T \times[0, T] \times\mathbb{R}\times{\mathfrak{F}} \rightarrow \mathbb{R}$ are given  functions satisfying the assumptions:
\begin{itemize}
\item[\bf{(A3)}]
$(b,h,\sigma)(\cdot,x,\mathbb{F})\in({M}_G^2(0,T))^3$, for all $(x,\mathbb{F})\in\mathbb{R}\times{\mathfrak{F}}$.

\item[\bf{(A4)}] There exists a constant $L>0$ such that for all $(x,\mathbb{F}),~(x',\mathbb{F}') \in \mathbb{R}\times{\mathfrak{F}}$, $t\in[0,T]$,
\begin{equation*}
\begin{aligned}
|f(t,x,\mathbb{F})-f(t,x',\mathbb{F}')|
\leq{L}(|x-x'|+{d}(\mathbb{F},\mathbb{F}')),~f=b,~h,~\sigma.\\
\end{aligned}
 \end{equation*}
\end{itemize}

We begin our studies with an a  priori estimate for mean-field $G$-SDE \eqref{2-MFGSDE}.
\begin{lemma}\label{le4-1}
Let $b^{i}$, $h^{i}$, $\sigma^i$ satisfy {\rm(A3)} and {\rm(A4)}, $i=1,2$. Assume that
$X^{i}\in {S}_{G}^{2 }(0,T)$  is the solution of equation \eqref{2-MFGSDE} corresponding to $(b^i,h^i,\sigma^i,x^i)$, $i=1,2,$ and set $\hat{x}:=x^{1}-x^{2},$ $\hat{X}_{t}:=X_{t}^{1}-X_{t}^{2},$
$\hat{f}_t:=f^1(t,X^2_t,\mathbb{F}_{X^2_t})-f^2(t,X^2_t,\mathbb{F}_{X^2_t}),$ $f=b,~h,~\sigma$. Then we have
\begin{equation*}
\begin{aligned}
\hat{\mathbb{E}}[\sup _{t \in[0, T]}|\hat{X}_{t}|^{2}]\leq{C}\Big\{|\hat{x}|^2+\hat{\mathbb{E}}\[\Big(\int_0^T(|\hat{b}_t|+|\hat{h}_t|)dt\Big)^{2}
+\int_0^T|\hat{\sigma}_t|^2dt\]\Big\},
\end{aligned}
\end{equation*}
for some constant $C>0$ only depending on $L,~T,~\bar{\sigma}$.
\end{lemma}
\begin{proof}
From (A4) and \eqref{1-d} we deduce that
\begin{equation}\label{pri}
\begin{aligned}
|f^1(t,X^1_t,\mathbb{F}_{X^1_t})-f^1(t,X^2_t,\mathbb{F}_{X^2_t})|
\le{L}(|\hat{X}_t|+d(\mathbb{F}_{X^1_t},\mathbb{F}_{X^2_t}))
\le{L}(|\hat{X}_t|+\hat{\mathbb{E}}[|\hat{X}_t|]),
\end{aligned}
\end{equation}
for $f=b,~h,~\sigma.$ Moreover, we remark that
\begin{equation*}
\begin{aligned}
\hat{X}_t=\hat{x}&+\int_0^t(\bar{b}_s+\hat{b}_s)ds
+\int_0^t(\bar{h}_s+\hat{h}_s)d\langle{B}\rangle_s
+\int_0^t(\bar{\sigma}_s+\hat{\sigma}_s)d{B}_s,~t\in[0,T],
\end{aligned}
\end{equation*}
where $\bar{f}_t:=f^1(t,X^1_t,\mathbb{F}_{X^1_t})-f^1(t,X^2_t,\mathbb{F}_{X^2_t}),$ $f=b,~h,~\sigma$.
By a standard estimate for $G$-SDEs  and \eqref{pri} we obtain that
\begin{equation*}
\begin{aligned}
\hat{\mathbb{E}}[\sup_{s\in[0,t]}|\hat{X}_s|^2]
\le{C}(L,T,\bar{\sigma})\Big\{&\int_0^t  \hat{\mathbb{E}}[\sup_{r\in[0,s]}|\hat{X}_r|^2]ds
+|\hat{x}|^2\\
&+\hat{\mathbb{E}}\[\Big(\int_0^T(|\hat{b}_s|+|\hat{h}_s|)ds\Big)^{2}
+\int_0^T|\hat{\sigma}_s|^2ds\]\Big\}.
\end{aligned}
 \end{equation*}
This together with Gronwall's inequality implies  the stated result.
The proof is complete now.
\end{proof}

\begin{theorem}\label{th4-1}
Assume that  $(\rm A3)$ and $(\rm A4)$ hold true. Then the mean-field  $G$-SDE \eqref{2-MFGSDE} has a unique solution $(X_{t})_{t \in[0, T]} \in{S}_{G}^{2}(0, T )$. Moreover,  we have
\begin{equation}\label{2-lp}
\begin{aligned}
\hat{\mathbb{E}}[\sup _{t \in[0, T]}|X_{t}|^{2}] 
\leq{C}\Big\{|{x}|^2+\hat{\mathbb{E}}\[\Big(\int_0^T\!\!(|b(t,0,\mathbb{F}_{0})|+|{h}(t,0,\mathbb{F}_{0})|)dt\Big)^{2}
+\int_0^T\!|{\sigma}(t,0,\mathbb{F}_{0})|^2dt\]\Big\},
\end{aligned}
 \end{equation}
 for some constant $C$ only depending on $L,~T,~\bar{\sigma}$.
\end{theorem}
\begin{proof}
By Lemma \ref{le4-1} we  obtain immediately the uniqueness of the solution.
Let us now construct the solution by using Picard iteration. We set
$X^{0}:=0$ and, for $k\geq 1$, we define
\begin{equation}\label{2-k}
\begin{aligned}
X_{t}^{k}:=x&+\int_{0}^{t}
b(s, X^{k-1}_s, \mathbb{F}_{X^{k-1}_s})ds+\int_{0}^{t}
h(s, X^{k-1}_s, \mathbb{F}_{X^{k-1}_s})d\langle{B}\rangle_s\\
&+\int_{0}^{t}
\sigma(s, X^{k-1}_s, \mathbb{F}_{X^{k-1}_s})dB_s,~t\in[0,T].
\end{aligned}
\end{equation}
First of all, we prove by induction that the process $X^k$ defined by $G$-SDE \eqref{2-k} belongs to  ${S}_{G}^{2}(0, T )$, $k\ge1$. When $k=1$, \eqref{2-k} takes the form
\begin{equation}\label{2-k-1}
\begin{aligned}
X_{t}^{1}:=x+\int_{0}^{t}
b(s, 0, \mathbb{F}_{0})ds+\int_{0}^{t}
h(s, 0, \mathbb{F}_{0})d\langle{B}\rangle_s+\int_{0}^{t}
\sigma(s, 0, \mathbb{F}_{0})dB_s,~t\in[0,T].
\end{aligned}
\end{equation}
Note that $\mathbb{F}_{0}$ does not depends on $t$. Thus,  $G$-SDE \eqref{2-k-1} defines a process $X^{1}\in {S}_{G}^{2}(0,T)$. We now assume that $G$-SDE \eqref{2-k} defines a process  $X^{k}\in {S}_{G}^{2}(0,T)$, when $k\le{n}$, and  we prove that  $X^{n+1}\in {S}_{G}^{2}(0,T)$. Indeed, from a standard estimate for $G$-SDEs, \eqref{1-d} and assumptions (A3)-(A4), we get that
 $\mathbb{{F}}_{{X}^n_t}$ is continuous with respect to $t$ under $d$ and, hence, the coefficients of \eqref{2-k} are  measurable.
On the other hand, again by $G$-SDEs standard estimates, we deduce that
\begin{equation*}
\begin{aligned}
\hat{\mathbb{E}}[\sup _{t \in[0,T]}|{X}^{n+1}_{t}|^{2}]
\le{C}(L,T,\bar\sigma)\Big\{&\hat{\mathbb{E}}\[\Big(\int_0^T(|b(t,0,\mathbb{F}_{0})|+|{h}(t,0,\mathbb{F}_{0})|)dt\Big)^{2}
+\int_0^T|{\sigma}(t,0,\mathbb{F}_{0})|^2dt\]\\
&+|x|^2+\hat{\mathbb{E}}[\sup _{t \in[0,T]}|{X}^{n}_{t}|^{2}]\Big\}.
\end{aligned}
 \end{equation*}
This and the fact that $X^{n}\in {S}_{G}^{2}(0,T)$, imply  that $X^{n+1}\in {S}_{G}^{2}(0,T)$, and so, by induction, $(X^k)_{k\ge1}\subset{S}_{G}^{2}(0,T).$
Now we put $\Delta X^{1}_t:=X^{1}_{t}$ and $\Delta X^{k}_t:=X^{k}_{t}-X^{k-1}_{t},\ k\geq2.$ Then, we get that
\begin{equation}\label{2-Pi-1}
\begin{aligned}
\Delta X_{t}^{k}=
\int_{0}^{t}b^{k-1}_sds
+\int_{0}^{t}h^{k-1}_sd\langle{B}\rangle_s+
\int_{0}^{t}\sigma^{k-1}_sdB_s,~t\in[0,T],
\end{aligned}
\end{equation}
where $f^{k-1}_s=f(s, X^{k-1}_s,\mathbb{F}_{X^{k-1}_s})-f(s, X^{k-2}_s,\mathbb{F}_{X^{k-2}_s})$,
$f=b,~h,~\sigma.$
By assumption (A4) and the Burkholder-Davis-Gundy inequality, we conclude that
\begin{equation*}
\begin{aligned}
\hat{\mathbb{E}}[\sup_{s\in[0,t]}|\Delta X_{s}^{k}|^{2}]\le
C(L,\bar\sigma)(T+1)\int_{0}^{t}\hat{\mathbb{E}}[\sup_{0\leq r\leq s}|\Delta X_{r}^{k-1}|^{2}]ds,\ t\in[0,T],~k\ge3.
\end{aligned}
\end{equation*}
Consequently, by iteration we see
\begin{equation*}
	\begin{aligned}
		\hat{\mathbb{E}}[\sup_{t\in[0,T]}|\Delta X_{t}^{k}|^{2}]\leq \frac{(C(L,\bar\sigma)(T+1)T)^{k-2}}{(k-2)!} \hat{\mathbb{E}}[\sup_{t\in[0,T]}|\Delta X_{t}^{2}|^{2}],~k\ge3.
	\end{aligned}
\end{equation*}
This proves that $(X^k)_{k\ge1}\subset{S}_{G}^{2}(0,T)$ is a Cauchy sequence.
Hence, there exists $X\in {S}_{G}^{2}(0, T )$  such that
\begin{equation*}
	\hat{\mathbb{E}}[\sup_{t\in[0,T]}|X_{t}^{k}-X_{t}|^{2}]\rightarrow  0,\ \mbox{as}\ k\rightarrow\infty.
\end{equation*}
This allows to take the limit in \eqref{2-k} and shows that $X$ solves \eqref{2-MFGSDE}.  Finally, from Lemma \ref{le4-1}
we get \eqref{2-lp}.
 The proof is complete now.
\end{proof}

Let us now consider  a special case of
$(\mathfrak{F}^l,{d})$  given by
$
\hat{\mathfrak{F}}^l:=\{{F}_\xi~|~\xi\in{L}^1_G(\Omega_T;\mathbb{R}^l)\}
$
where ${F}_{\xi}$  is the distribution of $\xi$ {under} $\hat{\mathbb{E}}$,
and
$$
{d}^*({F}_\xi,{F}_\eta)
=\sup_{\varphi\in{Lip^0_1}(\mathbb{R}^{l};\mathbb{R})}|\hat{\mathbb{E}}[\varphi(\xi)]
-\hat{\mathbb{E}}[\varphi(\eta)]|,~\text{for}~\xi,~\eta\in{L}^1_G(\Omega_T;\mathbb{R}^l).
$$

It is worth noting that
we can not guarantee that the metric space  $(\hat{\mathfrak{F}}^l,d^*)$ is  complete. So we shall embed 
$(\hat{\mathfrak{F}}^l,d^*)$
isometrically into a complete metric space. More precisely,
 we  define
$
\bar{\mathfrak{F}}^l:=\{\mathbb{F}:{Lip}(\mathbb{R}^l)\to\mathbb{R}~|~\mathbb{F}$ is a sublinear expectation defined on $(\mathbb{R}^l,{Lip}(\mathbb{R}^l))$
with $\sup_{\varphi\in{Lip^0_1}(\mathbb{R}^l)}|
\mathbb{F}(\varphi)|<+\infty\},
$
and extend $d^*$ by putting
$
d^*(\mathbb{F},\mathbb{F}')
:=\sup_{\varphi\in{Lip^0_1}(\mathbb{R}^l)}|\mathbb{F}(\varphi)-\mathbb{F}'(\varphi)|,
$
for $\mathbb{F},~\mathbb{F}'\in\bar{\mathfrak{F}}^l.$
\begin{remark}\label{re4-1}\rm
	We observe that ${F}_{X}$ belongs to $\bar{\mathfrak{F}}^l,$
	for all sublinear expectation space $(\Omega, \mathcal{H}, \hat{\mathbb{E}})$ and $X\in\mathcal{H}$, where ${F}_{X}$ is the distribution of $X$ under  $\hat{\mathbb{E}}$. However, it seems to be difficult to find a ``sufficiently large" sublinear expectation space $(\Omega, \mathcal{H}, \hat{\mathbb{E}})$ such that for every $\mathbb{F}\in\bar{\mathfrak{F}}^l$, there exists a random variable $\xi\in\mathcal{H}$ satisfying $\mathbb{F}={F}_\xi.$
\end{remark}
\begin{lemma}\label{le4-2}
	$(\bar{\mathfrak{F}}^l,d^*)$ is a complete metric space.
\end{lemma}
\begin{proof}
We suppose that $\{\mathbb{F}^n\}_{n=1}^{\infty}$ is a Cauchy sequence in $(\bar{\mathfrak{F}}^l,d^*).$  Then, for any $\varepsilon>0$, there exists $N:=N_\varepsilon > 0$ such that for all $n,~m \ge N$,
\begin{equation}\label{le4-2-1}
	d^*\mathbb{F}^n,\mathbb{F}^m)=\sup_{\varphi\in{Lip^0_1}(\mathbb{R}^l)}|\mathbb{F}^n(\varphi)
	-\mathbb{F}^m(\varphi)|\le\varepsilon.
\end{equation}
This, in particular, implies that, for all $\varphi\in{Lip^0_1}(\mathbb{R}^l),$ $\{\mathbb{F}^n(\varphi)\}_{n=1}^{\infty}$ is a Cauchy sequence in $\mathbb{R}$.  For  $\varphi\in{Lip}(\mathbb{R}^l)$, we set $\overline\varphi(x)=\frac{\varphi(x)-\varphi({0})}{L^\varphi\vee1}$,
$x\in\mathbb{R}^l$,  where $L^\varphi$ denotes the Lipschitz constant of $\varphi.$
Obviously, $\overline\varphi\in{Lip^0_1}(\mathbb{R}^l)$.
Recall that, for all $n\ge1$,  $\mathbb{F}^n$ is a sublinear expectation. Thus,
for all $\varphi\in{Lip}(\mathbb{R}^l),$
\begin{equation*}
	\{\mathbb{F}^n(\varphi)\}_{n=1}^{\infty}=\{\mathbb{F}^n((L^\varphi\vee1)\overline\varphi+\varphi({0}))\}_{n=1}^{\infty}
	=\{(L^\varphi\vee1)\mathbb{F}^n(\overline\varphi)+\varphi({0})\}_{n=1}^{\infty},
\end{equation*}
is a Cauchy sequence in $\mathbb{R}$.
Let $\mathbb{F}(\varphi)$ denote the limit of $\{\mathbb{F}^n(\varphi)\}_{n=1}^{\infty}$, that is,
\begin{equation}\label{le4-2-2}
	\mathbb{F}(\varphi)=\lim_{n\to\infty}\mathbb{F}^n(\varphi),~\varphi\in{Lip}(\mathbb{R}^l).
\end{equation}
It is straightforward that $\mathbb{F}$ is a sublinear expectation defined on $(\mathbb{R}^l,{Lip}(\mathbb{R}^l)).$
Finally, with the help of  \eqref{le4-2-1} and \eqref{le4-2-2} it is easy to check that
$\mathbb{F}^n\to\mathbb{F},$ $n\to\infty$ in $(\bar{\mathfrak{F}}^l,d^*).$
The proof is complete now.
\end{proof}

\subsection{Mean-field approximation under $G$-expectation.}\label{sec4-2}
Let $\mathcal{P}(\mathbb{R}^l)$ be the set of probability measures on $(\mathbb{R}^l,\mathcal{B}(\mathbb{R}^l))$ and $\mathcal{P}_p(\mathbb{R}^l):=\{\mu\in\mathcal{P}(\mathbb{R}^l)\mid \int_{\mathbb{R}^l}{|x|}^{p}\mu(dx)<+\infty\}$, $p\ge1.$ We endow
the space $\mathcal{P}_p(\mathbb{R}^l)$ with the $p$-Warsserstein metric:
\begin{equation*}
	\begin{split}
		\noindent
		W_p(\mu,\nu):= \inf\bigg\{ &\Big(\int_{\mathbb{R}^l\times\mathbb{R}^l}|x-y|^p\rho(dxdy)\Big)^{\frac{1}{p}},\ \rho\in\mathcal{P}_p(\mathbb{R}^{2l}),\\ &\mbox{such that},\ \rho(\cdot\times\mathbb{R}^l)=\mu,\ \rho(\mathbb{R}^l\times\cdot)=\nu\bigg\},~\mu,\ \nu\in\mathcal{P}_p(\mathbb{R}^l).
	\end{split}
\end{equation*}
For $p=1$, due to the Kantorovich-Rubinstein Theorem (refer to \cite{D1989}),
we have
\begin{equation}\label{W1}
	\begin{aligned}
		\displaystyle W_{1}(\mu,\mu')
		=\sup \Big\{ \big| \int_{\mathbb{R}^{l}} \phi d\mu-\int_{\mathbb{R}^{l}} \phi d\mu' \big|,\ \phi\in Lip^0_{1}(\mathbb{R}^{l})\Big\},\ \mu,\ \mu'\in\mathcal{P}_{1}(\mathbb{R}^{l}).
	\end{aligned}
\end{equation}
We also introduce the following class of finitely supported random probability measures:
\begin{equation*}
	\begin{aligned}
\mathcal{L}^1_G(\Omega_T;\mathbb{R}^l):= \Big\{\mu = \sum_{j=1}^{n} a_{j} \delta_{Y_{j}} : n \in \mathbb{N}, ~ a_{j} \geq 0, ~ \sum_{j=1}^{n} a_{j} = 1, ~
 Y_{j} 
\in L_{G}^{1}(\Omega_{T};\mathbb{R}^{l}), ~ 1 \leq j \leq n \Big\},
\end{aligned}
\end{equation*}
where the weights 
$a_{j}$ are deterministic and $\delta_{y}$ denotes the Dirac measure at $y \in \mathbb{R}^{l}$.
An example for such a random measure is given by the
empirical measure $m^N_t:=\frac{1}{N}\sum_{ j=1}^N\delta_{X_t^{j,N}}$
where  $X^{j,N}$ is defined in \eqref{SDE4}.
In particular,
$W_1(m^N_t,\delta_0)=\frac{1}{N}\sum_{j=1}^N|X_t^{j,N}|\in{L}^1_G(\Omega_T).$

Recall that ${F}_{X}[\varphi]:=\hat{\mathbb{E}}[\varphi(X)], ~ \varphi \in {{Lip}}(\mathbb{R}).$ In the same spirit we define
the distribution  ${F}_{\mu}:\Theta^l\to\mathbb{R}$   of $\mu\in\mathcal{L}^1_G(\Omega_T;\mathbb{R}^l)$ by setting
${F}_{\langle\mu,\varphi\rangle}[\psi]=\hat{\mathbb{E}}[\psi(\langle{\mu,\varphi}\rangle)]$, and we introduce the set $\mathfrak{D}^l:=\{{F}_{\mu}:\mu\in{\mathcal{L}}^1_G(\Omega_T;\mathbb{R}^l)\}$. Obviously, $\mathfrak{D}^l\subset\mathfrak{F}^l$, and, in particular,
$$
{F}_{\langle{m^N_t,\varphi}\rangle}[\psi]=\hat{\mathbb{E}}[\psi(\langle{m^N_t,\varphi}\rangle)]
=\hat{\mathbb{E}}\[\psi\big(\frac{1}{N}\sum_{j=1}^N\varphi(X_t^{j,N})\big)\],~(\varphi,\psi)\in\Theta^l.
$$
It follows from \eqref{W1} that
\begin{equation}\label{metric}
\begin{aligned}
{d}({F}_{\mu},{F}_{\mu'}):&=\sup_{(\varphi,\psi)\in{\Theta}^{l,0}_1}
|{F}_{\langle\mu,\varphi\rangle}[\psi]
-{F}_{\langle\mu',\varphi\rangle}[\psi]|\\
&\le\sup_{\varphi\in{{Lip}^0_1}(\mathbb{R}^l;\mathbb{R})}\hat{\mathbb{E}}[|\langle{(\mu-\mu'),
	\varphi}\rangle|]
\le\hat{\mathbb{E}}[W_1(\mu,\mu')],~\mu,~\mu'\in\mathcal{L}^1_G(\Omega_T;\mathbb{R}^l).
\end{aligned}
\end{equation}

We now study the following large stochastic  system describing the
mean-field interaction between individuals of different generations:
\begin{equation}\label{SDE4}
             \begin{split}
           X_t^{i,N}=x&+\int_0^tb(s,X_s^{i,N},{F}_{m^N_s})ds
           +\int_0^th(s,X_s^{i,N},{F}_{m^N_s})d\langle{B^i}\rangle_s\\
          &+\int_0^t\sigma(s,X_s^{i,N},{F}_{m^N_s})dB^i_s,~t\in[0,T],~1\le{i}\le{N},
             \end{split}
\end{equation}
where $b,~h,~\sigma:[0,T]\times\mathbb{R}\times\mathfrak{F}\to\mathbb{R}$ are  given Borel measurable functions satisfying the following assumption:
\begin{itemize}
\item[\bf{(H5)}]
There exists some positive constant $L$ such that for all $t\in [0,T],~x,~x'\in\mathbb{R}$, $\mathbb{F},~\mathbb{F}'\in\mathfrak{F}$,
\begin{equation*}
|f(t,x,\mathbb{F})-f(t,x',\mathbb{F}')|\leq L(|x-x'|+{d}(\mathbb{F},\mathbb{F}')),~
|f(t,0,\mathbb{F}_0)|\le{L},~f=b,~h,~\sigma.
 \end{equation*}
\end{itemize}

Our objective is to investigate  the behavior of individual  $X^{i,N}$ of the $i$-th generation in \eqref{SDE4}, as  $N$ tends to infinity. For this we first give two auxiliary results.
\begin{lemma}\label{le-wp2}
Suppose that  ${\rm (M1)}$ and $(\rm H5)$ hold true. Then, for every $N\ge1$, system \eqref{SDE4} has a unique
 solution $X=(X^{1,N},\cdots,X^{N,N})\in{M}_{G}^{2}(0,T;\mathbb{R}^N).$
\end{lemma}
\begin{proof}
For every fixed $N\ge1,$ we give a classical fixed point argument on the space ${{M}}_G^2(0,T;\mathbb{R}^N).$ Let us define the map $I:{M}_G^2(0,T;\mathbb{R}^N)\rightarrow{{M}}_G^2(0,T;\mathbb{R}^N)$ by putting $I(\alpha)=X$, for $\alpha=(\alpha^{1,N},\cdots,\alpha^{N,N})\in{M}_G^2(0,T;\mathbb{R}^N),$
and $X=(X^{1,N},\cdots,X^{N,N})$ solves
\begin{equation}\label{aux-1}
	\begin{split}
		X_t^{i,N}=x&+\int_0^tb(s,X_s^{i,N},{F}_{m^\alpha_s})ds
		+\int_0^th(s,X_s^{i,N},{F}_{m^\alpha_s})d\langle{B^i}\rangle_s\\
		&+\int_0^t\sigma(s,X_s^{i,N},{F}_{m^\alpha_s})dB^i_s,~t\in[0,T],~1\le{i}\le{N},
	\end{split}
\end{equation}
where $m^\alpha_s:=\frac{1}{N}\sum_{ j=1}^N\delta_{\alpha_s^{j,N}}.$
Now, for  arbitrarily given  
$$
\alpha=(\alpha^{1,N},\cdots,\alpha^{N,N}),~\beta=(\beta^{1,N},\cdots,\beta^{N,N})\in{M}_G^2(0,T;\mathbb{R}^N),
$$
let
$
X=(X^{1,N},\cdots,X^{N,N})=I(\alpha),~
Y=(Y^{1,N},\cdots,Y^{N,N})=I(\beta),
$ and put
$$
\hat{f}^i_s:=f(s,X_s^{i,N},{F}_{m^\alpha_s})
-f(s,Y_s^{i,N},{F}_{m^\beta_s}),~f=b,~h,~\sigma,
$$
where again $m^\beta_s:=\frac{1}{N}\sum_{ j=1}^N\delta_{\beta_s^{j,N}}.$
Then we have
\begin{equation}\label{aux-2}
	\begin{split}
		X_t^{i,N}-Y_t^{i,N}=\int_0^t\hat{b}^i_sds
		+\int_0^t\hat{h}^i_sd\langle{B^i}\rangle_s
		+\int_0^t\hat{\sigma}^i_sdB^i_s,~t\in[0,T],~1\le{i}\le{N}.
	\end{split}
\end{equation}
On the other hand, we deduce from (H5) and \eqref{metric} that
\begin{equation}\label{aux-3}
	\begin{aligned}
		|\hat{f}^i_s|
		&\le{L}|X_s^{i,N}-Y_s^{i,N}|+L\hat{\mathbb{E}}\[W_1\({\frac{1}{N}\sum_{ j=1}^N\delta_{\alpha_s^{j}}},{\frac{1}{N}\sum_{ j=1}^N\delta_{\beta_s^{j}}}\)\]\\
		&\le{L}|X_s^{i,N}-Y_s^{i,N}|+
		{L}\hat{\mathbb{E}}\[\frac{1}{N}\sum_{ j=1}^N|\alpha_s^{j,N}-\beta_s^{j,N}|\]\\
		&\le{L}|X_s^{i,N}-Y_s^{i,N}|+\frac{L}{\sqrt{N}}\(\hat{\mathbb{E}}[|\alpha_s-\beta_s|^2]\)^{\frac{1}{2}},~f=b,~h,~\sigma,
	\end{aligned}
\end{equation}
which together with \eqref{aux-2} and Gronwall's inequality  implies that
\begin{equation*}
	\begin{split}
		\hat{\mathbb{E}}[|X_t^{i,N}-Y_t^{i,N}|^2]
		\le\frac{C(L,T,\sigma)}{{N}}\int_0^t\hat{\mathbb{E}}[|\alpha_s-\beta_s|^2]ds,~t\in[0,T],~1\le{i}\le{N}.
	\end{split}
\end{equation*}
Hence,
\begin{equation}\label{aux-4}
	\begin{split}
		&\int_0^Te^{-2C(L,T,\sigma)t}\hat{\mathbb{E}}[|X_t-Y_t|^2]dt
		\le\sum_{i=1}^N\int_0^Te^{-2C(L,T,\sigma)t}\hat{\mathbb{E}}[|X_t^{i,N}-Y^{i,N}_t|^2]dt\\
		\le~&{C(L,T,\sigma)}\int_0^Te^{-2C(L,T,\sigma)t}
		\int_0^t\hat{\mathbb{E}}[|\alpha_s-\beta_s|^2]dsdt
		\le\frac{1}{2}\int_0^Te^{-2C(L,T,\sigma)s}\hat{\mathbb{E}}[|\alpha_s-\beta_s|^2]ds.
	\end{split}
\end{equation}
This proves that for ${M}_G^2(0,T;\mathbb{R}^N)$ endowed with the norm
$$
||X||:=\(\int_0^Te^{-2C(L,T,\sigma)s}\hat{\mathbb{E}}[|X_s|^2]ds\)^{\frac{1}{2}},~X\in{M}_G^2(0,T;\mathbb{R}^N),
$$
the mapping
$I$
is a contraction, and its unique fixed point $X=(X^{1,N},\cdots,X^{N,N})$ is the unique solution of \eqref{SDE4}.
The proof is complete now.
\end{proof}
In what follows we need the following technical result.
\begin{lemma}\label{le-aux}
Let $\xi\in{L}^1_G(\Omega_T).$  Then we have
$$
\sup_{P\in\mathcal{P}}\psi(E_P[\xi])=\sup_{\mu\in[\underline\mu,\bar{\mu}]}\psi(\mu),~\text{for all}~\psi\in{Lip}(\mathbb{R}),
$$
where $\underline\mu=-\hat{\mathbb{E}}[-\xi]$
and $\bar{\mu}=\hat{\mathbb{E}}[\xi]$.
\end{lemma}
\begin{proof}
On the one hand, by Theorem \ref{th-rep}, we get that
\begin{equation*}
\begin{aligned}
-\hat{\mathbb{E}}[-\xi]=\inf_{P\in\mathcal{P}}E_P[\xi]
\le{E}_P[\xi]\le\sup_{P\in\mathcal{P}}E_P[\xi]=\hat{\mathbb{E}}[\xi],
\end{aligned}
\end{equation*}
for all $P\in\mathcal{P}.$ Thus,
\begin{equation}\label{geq}
\begin{aligned}
\sup_{\mu\in[-\hat{\mathbb{E}}[-\xi],\hat{\mathbb{E}}[\xi]]}\psi(\mu)\ge\sup_{P\in\mathcal{P}}\psi(E_P[\xi]).
\end{aligned}
\end{equation}
On the other hand, we recall that, for every fixed $\xi\in{L}^1_G(\Omega_T)$,  there exists $P \in \mathcal{P}$ such that
$\hat{\mathbb{E}}[\xi]=E_{P}[\xi]$ (see \cite{P19}). Thus, there exists $P_{\underline\mu},~ P_{\bar\mu}\in \mathcal{P}$ such that
$\hat{\mathbb{E}}[-\xi]=E_{P_{\underline\mu}}[-\xi]$ and  $\hat{\mathbb{E}}[\xi]=E_{P_{\bar\mu}}[\xi]$, and we have $-\hat{\mathbb{E}}[-\xi]=E_{P_{\underline\mu}}[\xi].$  Note that, for every fixed   $\mu\in[\underline\mu,\bar{\mu}]$, there exists $\lambda\in[0,1]$ such that $\mu=\lambda\underline\mu+(1-\lambda)\bar{\mu}$. Now  we define $P_{\mu}=\lambda{P}_{\underline\mu}+(1-\lambda)P_{\bar\mu}$, and it follows from the convexity of $\mathcal{P}$ that $P_{\mu}\in\mathcal{P}$. Hence, we have
$$
E_{P_{\mu}}[\xi]=\lambda{E}_{{P}_{\underline\mu}}[\xi]+(1-\lambda)E_{P_{\bar\mu}}[\xi]
=\lambda\underline\mu+(1-\lambda)\bar{\mu}=\mu,
$$
which implies that
\begin{equation}\label{leq}
\begin{aligned}
\sup_{\mu\in[-\hat{\mathbb{E}}[-\xi],\hat{\mathbb{E}}[\xi]]}\psi(\mu)
\le\sup_{P\in\mathcal{P}}\psi(E_P[\xi]).
\end{aligned}
\end{equation}
 Consequently, by combining  inequalities
\eqref{geq} and \eqref{leq}, we  get the stated result.
The proof is complete now.
\end{proof}

\begin{theorem}\label{th4-2}
Suppose that $(\rm M1)$ and $(\rm H5)$  hold true. Then, for all $T>0,$
we have the uniform $L^2_G(\Omega_T)$-convergence of  system \eqref{SDE4}
\begin{equation*}
	\begin{aligned}
		\lim_{N\to \infty}\sup_{1\le{i}\le{N}}\hat{\mathbb{E}}[\sup_{t\in[0,T]}|X_t^{i,N}-X_t^i|^2]=0,
	\end{aligned}
\end{equation*}
as well as the uniform  convergence in $G$-distribution of the
empirical measures
\begin{equation*}
	\begin{aligned}
		\sup_{1\le{i}\le{N}}\sup_{t\in[0,T]}{d}({F}_{{{m}}^N_t},\mathbb{F}_{X_t^i})\le{C(L,T,\bar\sigma,x)}N^{-\frac{1}{2}},\ N\ge1.
	\end{aligned}
\end{equation*}
 Here $X^{i}$ is the unique solution of the  limit equation
 \begin{equation}\label{lim4}
\begin{aligned}
           X_t^i=x&+\int_0^t b(s,X_s^i,\mathbb{F}_{X_s^i})ds+\int_0^t h(s,X_s^i,\mathbb{F}_{X_s^i})d\langle{B^i}\rangle_s\\
           &+\int_0^t \sigma(s,X_s^i,\mathbb{F}_{X_s^i})dB^i_s,\ t\in[0,T],\ i\geq1,
             \end{aligned}
\end{equation}
and $\mathbb{F}_{X_s^i}\in{\mathfrak{F}}$ denotes the function $\mathbb{F}_{X_s^i}(\varphi,\psi)
=\sup_{P\in\mathcal{P}}\psi(E_P[\varphi(X_s^i)])$,  $(\varphi,\psi)\in\Theta$. Moreover, 
$$
\mathbb{F}_{X_s^i}(\varphi,\psi)
%=\sup_{P\in\mathcal{P}}\psi(E_P[\varphi(X_s^i)])
=\sup_{y\in[-\hat{\mathbb{E}}[-\varphi(X_s^i)],\hat{\mathbb{E}}[\varphi(X_s^i)]]}\psi(y),
~s\in[0,T],~(\varphi,\psi)\in\Theta.
$$
\end{theorem}
\begin{proof}
First, by using Theorem \ref{th4-1}, we obtain that mean-field  $G$-SDE (\ref{lim4}) has a unique solution $(X^i_{t})_{t \in[0, T]} \in{S}_{G}^{2}(0, T )$, $i\ge1.$
Then, from a standard estimate for $G$-SDEs, we deduce from \eqref{SDE4} and \eqref{lim4} that
\begin{equation}\label{IV-1}
\begin{aligned}
&\hat{\mathbb{E}}[\sup_{s\in[0,t]}|X_s^{i,N}-X_s^{i}|^2]\\
\le~&{C(L,T,\bar{\sigma})}\int_0^t\{\hat{\mathbb{E}}[\sup_{r\in[0,s]}|X_r^{i,N}-X_r^{i}|^2] +{d}({F}_{m^N_s},\mathbb{F}_{X_s^i})^2\}ds\\
\le~&{C(L,T,\bar{\sigma})}\int_0^t\!\{\hat{\mathbb{E}}[\sup_{r\in[0,s]}|X_r^{i,N}-X_r^{i}|^2] +{d}({F}_{m^N_s},{F}_{{\overline{m}}^N_s})^2+{d}({F}_{{\overline{m}}^N_s},
\mathbb{F}_{X_s^i})^2\}ds,~t\in[0,T],
\end{aligned}
\end{equation}
where ${\overline{m}}^{N}_s:=\frac{1}{N}\sum_{ j=1}^N\delta_{X_s^{j}}$.
Thanks to \eqref{metric} we obtain
\begin{equation}\label{IV-2}
\begin{aligned}
		&{d}({F}_{m^N_s},{F}_{{\overline{m}}^N_s})^2\le(\hat{\mathbb{E}}[W_1(m^N_s,{\overline{m}}^N_s)])^2\\
		\le~&\(\hat{\mathbb{E}}\[\frac{1}{N}\sum_{ j=1}^N|{X_s^{j,N}}-{X_s^{j}}|\]\)^2
		\le\frac{1}{N}\sum_{ j=1}^N\hat{\mathbb{E}}[|{X_s^{j,N}}-{X_s^{j}}|^2],
\end{aligned}
\end{equation}
which together with \eqref{IV-1} implies that
\begin{equation}\label{IV-3}
	\begin{aligned}
		&\frac{1}{N}\sum_{i=1}^N\hat{\mathbb{E}}[\sup_{s\in[0,t]}|X_s^{i,N}-X_s^{i}|^2]\\
		\le~&{C(L,T,\bar{\sigma})}\int_0^t\Big\{\frac{1}{N}\sum_{i=1}^N\hat{\mathbb{E}}[\sup_{r\in[0,s]}|X_r^{i,N}-X_r^{i}|^2]
		+\frac{1}{N}\sum_{i=1}^N{d}({F}_{{\overline{m}}^N_s},
		\mathbb{F}_{X_s^i})^2\Big\}ds,~t\in[0,T].
	\end{aligned}
\end{equation}
On the other hand, as
$\{{\varphi}(X^{i})\}_{i\ge1}$ is i.i.d. in Peng's sense,   by using  Theorem \ref{th-err}, we have
\begin{equation}\label{IV-4}
	\begin{aligned}
		\Big|\hat{\mathbb{E}}[\psi(\frac{1}{N}\sum_{j=1}^N\varphi(X_s^{j}))]
		-\sup_{y\in[-\hat{\mathbb{E}}[-\varphi(X_s^i)],\hat{\mathbb{E}}[\varphi(X_s^i)]]}\psi(y)\Big|
		\le{C(L,T,\bar\sigma,x)}N^{-\frac{1}{2}},\ N\ge1,
	\end{aligned}
\end{equation}
for all $(\varphi,\psi)\in\Theta^0_1={{Lip}^0_1}(\mathbb{R};\mathbb{R})
\times{{Lip^0_1}}(\mathbb{R};\mathbb{R})$, $s\in[0,T]$. Hence, from Lemma \ref{le-aux} and \eqref{IV-4}, we see 
\begin{equation}\label{IV-5}
	\begin{aligned}
		{d}({F}_{{\overline{m}}^N_s},\mathbb{F}_{X_s^i})
		&=\sup_{(\varphi,\psi)\in\Theta^0_1}\Big|\hat{\mathbb{E}}\[\psi\(\frac{1}{N}\sum_{j=1}^N\varphi(X_s^{j})\)\]
		-\sup_{P\in\mathcal{P}}\psi(E_P[\varphi(X_s^i)])\Big|\\
		&=\sup_{(\varphi,\psi)\in\Theta^0_1}\Big|\hat{\mathbb{E}}\[\psi\(\frac{1}{N}\sum_{j=1}^N\varphi(X_s^{j})\)\]
		-\sup_{y\in[-\hat{\mathbb{E}}[-\varphi(X_s^i)],\hat{\mathbb{E}}[\varphi(X_s^i)]]}
		\psi(y)\Big|\\
		&\le{C(L,T,\bar\sigma,x)}N^{-\frac{1}{2}},~s\in[0,T].
	\end{aligned}
\end{equation}
Thus, by combining this estimate  with
\eqref{IV-3} and by using Gronwall's inequality, we get 
\begin{equation}\label{IV-6}
	\begin{aligned}
		\frac{1}{N}\sum_{i=1}^N\hat{\mathbb{E}}[\sup_{t\in[0,T]}|X_t^{i,N}-X_t^{i}|^2]\le{C(L,T,\bar\sigma,x)}N^{-1},~N\ge1.
	\end{aligned}
\end{equation}
This together with \eqref{IV-2} implies that
\begin{equation}\label{IV-7}
	\begin{aligned}
		{d}({F}_{m^N_s},{F}_{{\overline{m}}^N_s})\le{C(L,T,\bar\sigma,x)}N^{-\frac{1}{2}},~s\in[0,T],~N\ge1.
	\end{aligned}
\end{equation}
Consequently, by combining the inequalities  \eqref{IV-1}, \eqref{IV-5} and \eqref{IV-7} we have
\begin{equation}\label{rate4}
\begin{aligned}
\sup_{1\le{i}\le{N}}\hat{\mathbb{E}}[\sup_{t\in[0,T]}|X_t^{i,N}-X_t^i|^2]\le{C(L,T,\bar\sigma,x)}N^{-1},\ N\ge1.
\end{aligned}
 \end{equation}
 On the other hand, we deduce from \eqref{IV-5} and \eqref{IV-7} that
 \begin{equation*}
 	\begin{aligned}
 		{d}({F}_{m^N_s},\mathbb{F}_{X_s^i})
 		\le{d}({F}_{m^N_s},{F}_{{\overline{m}}^N_s})+{d}({F}_{{\overline{m}}^N_s},\mathbb{F}_{X_s^i})
 		\le{C(L,T,\bar\sigma,x)}N^{-\frac{1}{2}},
 	\end{aligned}
 \end{equation*}
 for all $s\in[0,T]$ and $1\le{i}\le{N}$.
 This finishes the proof.
\end{proof}

Next, we give two examples to illustrate our results.
\begin{example}\label{ex4-1}\rm
We consider the following system:
\begin{equation}\label{ex1-SDE}
             \begin{split}
           X_t^{i,N}=x&+\int_0^tb(s,X_s^{i,N},{F}_{\langle{m^N_s,\varphi_1}\rangle}[\psi_1])ds
           +\int_0^th(s,X_s^{i,N},{F}_{\langle{m^N_s,\varphi_2}\rangle}[\psi_2])d\langle{B^i}\rangle_s\\
          &+\int_0^t\sigma(s,X_s^{i,N},{F}_{\langle{m^N_s,\varphi_3}\rangle}[\psi_3])
          dB^i_s,~t\in[0,T],~1\le{i}\le{N},
             \end{split}
\end{equation}
where $\varphi_l,~\psi_l:\mathbb{R}\to\mathbb{R}$, $l=1,2,3,$  and
$b,~h,~\sigma:[0,T]\times\mathbb{R}^2\to\mathbb{R}$ are  given Borel measurable functions satisfying the following assumption:
\begin{itemize}
	\item[\bf{(H6)}]
	There exists some positive constant $L$ such that 	for all $t\in [0,T],~x,~x',~y,~y'\in\mathbb{R}$,
\begin{equation*}
	\begin{aligned}
&|f(t,x,y)-f(t,x',y')|\leq L(|x-x'|+|y-y'|),~|\varphi_l(x)-\varphi_l(x')|\le{L}|x-x'|,\\
&|\psi_l(x)-\psi_l(x')|\le{L}|x-x'|,~|\varphi_l(0)|\vee|\psi_l(0)|\vee
|f(t,0,0)|\le{L},~f=b,~h,~\sigma,~l=1,2,3.
\end{aligned}
\end{equation*}
\end{itemize}
Thanks to Theorem \ref{th4-2}, we get
\begin{equation*}
\begin{aligned}
\lim_{N\to \infty}\sup_{1\le{i}\le{N}}\hat{\mathbb{E}}[\sup_{t\in[0,T]}|X_t^{i,N}-X_t^i|^2]= 0,
\end{aligned}
 \end{equation*}
 for all $T>0,$ where the limit equation is
 \begin{equation}\label{ex1-lim}
 	\begin{aligned}
 		X_t^{i}=x&+\int_0^t\! b\big(s,X_s^{i},\sup_{P\in\mathcal{P}}\psi_1(E_P[\varphi_1(X_s^i)])\big)ds+\int_0^t\!h\big(s,X_s^{i},\sup_{P\in\mathcal{P}}\psi_2(E_P[\varphi_2(X_s^i)])\big)d\langle{B^i}\rangle_s\\
 		& +\int_0^t\sigma\big(s,X_s^{i},\sup_{P\in\mathcal{P}}\psi_3(E_P[\varphi_3(X_s^i)])\big)dB^i_s,\ t\in[0,T],~i\ge1.
 	\end{aligned}
 \end{equation}
Next, we consider the special case $\varphi_l(x)=x$, $x\in\mathbb{R}$, $\psi_l\in{Lip}(\mathbb{R})$, $l=1,2,3$. In this case, system \eqref{ex1-SDE} takes the form
\begin{equation}\label{ex1-SDE-1}
            \begin{split}
           X_t^{i,N}=x&+\int_0^tb(s,X_s^{i,N},\hat{\mathbb{E}}[\psi_1(\overline{X}^N_s)])ds
           +\int_0^th(s,X_s^{i,N},\hat{\mathbb{E}}[\psi_2(\overline{X}^N_s)])d\langle{B^i}\rangle_s\\
           &+\int_0^t\sigma(s,X_s^{i,N},\hat{\mathbb{E}}[\psi_3(\overline{X}^N_s)])dB^i_s,~t\in[0,T],~1\le{i}\le{N},
             \end{split}
\end{equation}
where $\overline{X}^N_t:=\frac{1}{N}\sum_{j=1}^{N}X_t^{j,N}$, and the limit equation is
\begin{equation}\label{ex1-lim-1}
    \begin{aligned}
    	X_t^{i}=x&+\int_0^t b\big(s,X_s^{i},\sup_{P\in\mathcal{P}}\psi_1(E_P[X_s^i])\big)ds+\int_0^th\big(s,X_s^{i},\sup_{P\in\mathcal{P}}\psi_2(E_P[X_s^i])\big)d\langle{B^i}\rangle_s\\
    	& +\int_0^t\sigma\big(s,X_s^{i},\sup_{P\in\mathcal{P}}\psi_3(E_P[X_s^i])\big)dB^i_s,~t\in[0,T],~i\ge1.
    \end{aligned}
\end{equation}
\end{example}

\begin{example}\label{ex4-2}\rm
Let $\Theta':=Lip(\mathbb{R})\times\{\psi\}$ for fixed $\psi(x)=x$. Obviously, we have $\Theta'\subset\Theta$. We define ${F}_{m^N_t}|_{\Theta'}:Lip(\mathbb{R})\to\mathbb{R}$ by setting
$
{F}_{\langle{m^N_t,\varphi}\rangle}[\psi]|_{\Theta'}:=\hat{\mathbb{E}}[\frac{1}{N}\sum_{j=1}^N\varphi(X_t^{j,N})],
$
for $\varphi\in{Lip}(\mathbb{R})$, and we consider the system
\begin{equation}\label{ex5-SDE}
             \begin{split}
           X_t^{i,N}=x&+\int_0^t b(s,X_s^{i,N},{F}_{m^N_s}|_{\Theta'})ds
           +\int_0^th(s,X_s^{i,N},{F}_{m^N_s}|_{\Theta'})d\langle{B^i}\rangle_s\\
          &+\int_0^t\sigma(s,X_s^{i,N},{F}_{m^N_s}|_{\Theta'})
          dB^i_s,~t\in[0,T],~1\le{i}\le{N},
             \end{split}
\end{equation}
which can be regarded as a special case of \eqref{SDE4}. Then, from Theorem \ref{th4-2}, we get that
\begin{equation*}
\begin{aligned}
\lim_{N\to \infty}\sup_{1\le{i}\le{N}}\hat{\mathbb{E}}[\sup_{t\in[0,T]}|X_t^{i,N}-X_t^{i}|^2]=0,
\end{aligned}
 \end{equation*}
 for all $T>0,$ where  the limit equation is
\begin{equation}\label{ex5-lim}
           X_t^i=x+\int_0^t b(s,X_s^i,\mathbb{F}_{X_s^i})ds+\int_0^t h(s,X_s^i,\mathbb{F}_{X_s^i})d\langle{B^i}\rangle_s
           +\int_0^t \sigma(s,X_s^i,\mathbb{F}_{X_s^i})dB^i_s,~t\in[0,T].
\end{equation}
Here $\mathbb{F}_{X_s^i}\in\mathfrak{F}$ with
$\mathbb{F}_{X_s^i}(\varphi,\psi)=\mathbb{F}_{X_s^i}(\varphi)=\hat{\mathbb{E}}[\varphi(X_s^i)]$, for $\varphi\in{Lip}(\mathbb{R})$,
is the distribution of $X_s^i$ under $\hat{\mathbb{E}}$.
 In particular, as $\{\varphi(X_s^{j,N})\}_{1\le{j}\le{N}}$ is i.i.d. in Peng's sense, we have
 ${F}_{\langle{m^N_s,\varphi}\rangle}[\psi]|_{\Theta'}
 =\hat{\mathbb{E}}[
 \varphi(X_s^{i,N})]={F}_{X_s^{i,N}}(\varphi).$  
 But this implies that
 \eqref{ex5-SDE} and \eqref{ex5-lim} are the same $G$-SDE, and so
 $X_t^{i,N}=X_t^{i},$ $t\in[0,T],$ q.s., $1\le{i}\le{N}.$

A special case is given by
\begin{equation*}
	\begin{aligned}
	f(s,X_s^{i,N},{F}_{m^N_s}|_{\Theta'})
	&=f(s,X_s^{i,N},{F}_{\langle{m^N_s,\varphi}\rangle}[\psi]|_{\Theta'})
	=f\(s,X_s^{i,N},\hat{\mathbb{E}}\[\frac{1}{N}\sum_{j=1}^N\varphi(X_s^{j,N})\]\),~f=b,~h,~\sigma,
	\end{aligned}
\end{equation*}
where,  here too,  the fact that
$ \hat{\mathbb{E}}[\frac{1}{N}\sum_{j=1}^N
\varphi(X_s^{j,N})]=\hat{\mathbb{E}}[
\varphi(X_s^{i,N})]$, makes that the equations for $X^{i,N}$ and $X^{i}$
coincide.
\end{example}

Finally, let us  study a system which is slightly more complex than \eqref{ex1-SDE} but not included in \eqref{SDE4}.
More precisely, for every $N\ge2,$ we consider the following system:
\begin{equation}\label{SDE5}
\left\{
\begin{aligned}
X_t^{i,N}&=x+\int_0^tb\(s,X_s^{i,N},\hat{\mathbb{E}}\[\psi_1\(\frac{1}{N-i}\sum_{j=i+1}^{N}
          {\varphi}_1(X_s^{i,N},X_s^{j,N})\)\]\)ds\\
          &~+\int_0^th\(s,X_s^{i,N},\hat{\mathbb{E}}\[\psi_2\(\frac{1}{N-i}\sum_{j=i+1}^{N}
          {\varphi}_2(X_s^{i,N},X_s^{j,N})\)\]\)d\langle{B^i}\rangle_s\\
          &~ +\int_0^t\sigma\(s,X_s^{i,N},\hat{\mathbb{E}}\[\psi_3\(\frac{1}{N-i}\sum_{j=i+1}^{N}
           {\varphi}_3(X_s^{i,N},X_s^{j,N})\)\]\)dB^i_s,~t\in[0,T],~1\le{i}\le{N-1},\\
X_t^{N,N}&=x+\int_0^tb(s,X_s^{N,N},0)ds
+\int_0^th(s,X_s^{N,N},0)d\langle{B^N}\rangle_s
+\int_0^t\sigma(s,X_s^{N,N},0)dB^N_s,~t\in[0,T],
\end{aligned}
\right.
 \end{equation}
where $\psi_l:\mathbb{R}\to\mathbb{R},$ and ${\varphi}_l:\mathbb{R}^2\to\mathbb{R}$, $l=1,2,3,$ are Lipschitz functions. Under  assumption (H6), it is easy to check that, for every $N\ge2$, system \eqref{SDE5} has a unique
 solution $X^{i,N}\in{S}_G^2(0,T),$ $1\le{i}\le{N}.$ Also here we are interested in the behavior of  the dynamic $X^{i,N}$ in \eqref{SDE5}, $1\le{i}\le{N-1}$,  as  $N\to\infty$.
 \begin{remark}\label{re4-3}\rm
 For tagged-particle interactions, the full empirical average can fail to produce the proposed limit because Peng's independence is chronological.
 This leads us to consider system \eqref{SDE5} instead of system
 \begin{equation*}
 \begin{aligned}
 	X_t^{i,N}=x&+\int_0^tb\(s,X_s^{i,N},\hat{\mathbb{E}}\[\psi_1\(\frac{1}{N}\sum_{j=1}^{N}
 	{\varphi}_1(X_s^{i,N},X_s^{j,N})\)\]\)ds\\
 	&+\int_0^th\(s,X_s^{i,N},\hat{\mathbb{E}}\[\psi_2\(\frac{1}{N}\sum_{j=1}^{N}
 	{\varphi}_2(X_s^{i,N},X_s^{j,N})\)\]\)d\langle{B^i}\rangle_s\\
 	& +\int_0^t\sigma\(s,X_s^{i,N},\hat{\mathbb{E}}\[\psi_3\(\frac{1}{N}\sum_{j=1}^{N}
 	{\varphi}_3(X_s^{i,N},X_s^{j,N})\)\]\)dB^i_s,~t\in[0,T],~1\le{i}\le{N}.
 \end{aligned}
 \end{equation*}
 \end{remark}
\begin{theorem}\label{th4-3}
Suppose that $(\rm M1)$ and $(\rm H6)$ hold true and that ${\varphi}_l,$ $l=1,2,3,$ are
bounded by $L$.  Then, we have
\begin{equation}\label{rate5}
	\begin{aligned}
		\hat{\mathbb{E}}[\sup_{t\in[0,T]}|X_t^{i,N}-X_t^i|^2]\le{C(L,T,\bar{\sigma})}(N-i)^{-1},~N\ge2,~1\le{i}<N,
	\end{aligned}
\end{equation}
 for all $T>0,$ where the limit equation is given by
\begin{equation}\label{lim5}
\begin{aligned}
\!X_t^{i}=x&+\int_0^t b\Big(s,X_s^{i},\hat{\mathbb{E}}\big[\gamma_1(-\hat{\mathbb{E}}[-{\varphi}_1(z,{X}^i_s)],
 \hat{\mathbb{E}}[{\varphi}_1(z,{X}^i_s)])|_{z=X_s^{i}}\big]\Big)ds\\
           &+\int_0^t h\Big(s,X_s^{i},\hat{\mathbb{E}}\big[\gamma_2(-\hat{\mathbb{E}}[-{\varphi}_2(z,{X}^i_s)],
 \hat{\mathbb{E}}[{\varphi}_2(z,{X}^i_s)])|_{z=X_s^{i}}\big]\Big)d\langle{B^i}\rangle_s\\
           & +\int_0^t\sigma\Big(s,X_s^{i},\hat{\mathbb{E}}\big[\gamma_3(-\hat{\mathbb{E}}[-{\varphi}_3(z,{X}^i_s)],
 \hat{\mathbb{E}}[{\varphi}_3(z,{X}^i_s)])|_{z=X_s^{i}}\big]\Big)dB^i_s,\ t\in[0,T],~i\ge1.
\end{aligned}
 \end{equation}
Here $\gamma_{l}({\underline\mu},\bar\mu):=\sup_{y\in[{\underline\mu},\bar\mu]}\psi_l(y),\ l=1,2,3.$
 \end{theorem}
\begin{proof}
We claim that $({\underline\mu},\bar\mu)\to\gamma_{l}({\underline\mu},\bar\mu)$ is Lipschitz.
Indeed, for $a\le{x}\le{x'},$  let us first consider $\bar{\gamma}_l(x):=\sup_{y\in[a,x]}\psi_l(y).$ Then, we get
\begin{equation*}
	\begin{aligned}
		0&\leq \bar{\gamma}_l(x')-\bar{\gamma}_l(x)
		= \sup_{y\in[a,x']}\psi_l(y)-\bar{\gamma}_l(x)
		= \big(\bar{\gamma}_l(x) \vee\sup_{y\in[x,x']}\psi_l(y)\big)-\bar{\gamma}_l(x)\\
		&\leq \(\bar{\gamma}_l(x) \vee\big(\sup_{y\in[x,x']}|\psi_l(y)-\psi_l(x)|+\psi_l(x)\big)\)-\bar{\gamma}_l(x)\\
		&\leq \(\bar{\gamma}_l(x) \vee\big(L|x'-x|+\psi_l(x)\big)\)-\bar{\gamma}_l(x)
		\leq \(\bar{\gamma}_l(x) \vee\big(L|x'-x|+\bar{\gamma}_l(x)\big)\)-\bar{\gamma}_l(x),
	\end{aligned}
\end{equation*}
which implies that $|\bar{\gamma}_l(x')-\bar{\gamma}_l(x)|\leq L|x'-x|.$
A symmetric argument allows to show that: $({\underline\mu},\bar\mu)\to\gamma_{l}({\underline\mu},\bar\mu)$ is Lipschitz. Now, having this, it is easy to check that the mean-field $G$-SDE \eqref{lim5} has a unique solution
 $X^i\in S_{G}^{2}(0, T ),\ i\ge1,$ and by a $G$-SDEs standard estimate, we obtain
\begin{equation}\label{V-1}
\begin{aligned}
&\hat{\mathbb{E}}[\sup_{s\in[0,t]}|X_s^{i,N}-X_s^{i}|^2]\\
\leq~& C\Big\{
\sum_{l=1}^3\int_0^t\Big|\hat{\mathbb{E}}\[\psi_l\(\frac{1}{N-i}\sum_{j=i+1}^{N}
           {\varphi}_l(X_s^{i,N},X_s^{j,N})\)\]-\hat{\mathbb{E}}\big[\gamma_l(-\hat{\mathbb{E}}[-{\varphi}_l(z,{X}^i_s)],
 \hat{\mathbb{E}}[{\varphi}_l(z,{X}^i_s)])|_{z=X_s^{i}}\big]\Big|^2ds\\
 &\quad\qquad+\int_0^t\hat{\mathbb{E}}[\sup_{r\in[0,s]}|X_r^{i,N}-X_r^{i}|^2]ds\Big\}\\
 \leq~& C\Big\{
 \sum_{l=1}^3\int_0^t\Big(\Big|\hat{\mathbb{E}}\[\psi_l\(\frac{1}{N-i}\sum_{j=i+1}^{N}
 {\varphi}_l(X_s^{i,N},X_s^{j,N})\)\]-\hat{\mathbb{E}}\[\psi_l\(\frac{1}{N-i}\sum_{j=i+1}^{N}
 {\varphi}_l(X_s^{i},X_s^{j})\)\]\Big|^2\\
 &\quad\qquad+\Big|\hat{\mathbb{E}}\[\psi_l\(\frac{1}{N-i}\sum_{j=i+1}^{N}
 {\varphi}_l(X_s^{i},X_s^{j})\)\]-\hat{\mathbb{E}}\big[\gamma_l(-\hat{\mathbb{E}}[-{\varphi}_l(z,{X}^i_s)],
 \hat{\mathbb{E}}[{\varphi}_l(z,{X}^i_s)])|_{z=X_s^{i}}\big]\Big|^2\Big)ds\\
 &\quad\qquad+\int_0^t\hat{\mathbb{E}}[\sup_{r\in[0,s]}|X_r^{i,N}-X_r^{i}|^2]ds\Big\},~t\in[0,T],~1\le{i}\le{N-1},
\end{aligned}
 \end{equation}
for some constant $C>0$ only depending on $L,~T,~\bar{\sigma}.$
Recall that $\{X^{i}\}_{i\ge1}$ is i.i.d. in Peng's sense. Hence, $X^{j},~{j\ge{i+1}},$ are independent of $X^i$,
which implies that
$$
\hat{\mathbb{E}}\[\psi_l\(\frac{1}{N-i}\sum_{j=i+1}^{N}
{\varphi}_l(X_t^{i},X_t^{j})\)\]=\hat{\mathbb{E}}\[\hat{\mathbb{E}}\[\psi_l\(\frac{1}{N-i}\sum_{j=i+1}^{N}
{\varphi}_l(z,X_t^{j})\)\]\Big|_{z=X_t^{i}}\].
$$
Now, since $\{{\varphi}_l(z,X_t^{j})\}_{j\ge{i}+1}$ is i.i.d. in Peng's sense,
we deduce from Theorem \ref{th-err} and the boundedness of ${\varphi}_l,$
the existence of a positive constant $C(L,T,\bar\sigma)$ independent of $t$ and $z$ such that
\begin{equation}\label{z-independent}
		\Big|\hat{\mathbb{E}}\[\psi_l\(\frac{1}{N-i}\sum_{j=i+1}^{N}
		{\varphi}_l(z,X_t^{j})\)\]\!-\!\gamma_l(-\hat{\mathbb{E}}[-{\varphi}_l(z,X_t^{i})],
		\hat{\mathbb{E}}[{\varphi}_l(z,X_t^{i})])\Big|
		\le{C(L,T,\bar\sigma)}(N-i)^{-\frac{1}{2}}.
\end{equation}
Hence,
\begin{equation}\label{V-2}
	\begin{aligned}
		& \Big|\hat{\mathbb{E}}\[\psi_l\(\frac{1}{N-i}\sum_{j=i+1}^{N}
		{\varphi}_l(X_t^{i},X_t^{j})\)\]
		-\hat{\mathbb{E}}\big[\gamma_l(-\hat{\mathbb{E}}[-{\varphi}_l(z,{X}^i_t)],
		\hat{\mathbb{E}}[{\varphi}_l(z,{X}^i_t)])|_{z=X_t^{i}}\big]\Big|\\
		\le~&\hat{\mathbb{E}}\[\Big|\hat{\mathbb{E}}\[\psi_l\(\frac{1}{N-i}\sum_{j=i+1}^{N}
		{\varphi}_l(z,X_t^{j})\)\]|_{z=X_t^{i}}
		-\gamma_l(-\hat{\mathbb{E}}[-{\varphi}_l(z,{X}^{i}_t)],
		\hat{\mathbb{E}}[{\varphi}_l(z,{X}^{i}_t)])|_{z=X_t^{i}}\Big|\]\\
		\le~&{C(L,T,\bar\sigma)}(N-i)^{-\frac{1}{2}},~1\le{i}\le{N-1},~N\ge2.
	\end{aligned}
\end{equation}
On the other hand, since ${\psi}_l$ and ${\varphi}_l$  are Lipschitz functions, and ${\varphi}_l,$ $l=1,2,3,$ is bounded, we deduce that
\begin{equation}\label{V-3}
	\begin{aligned}
		&\Big|\hat{\mathbb{E}}\[\psi_l\(\frac{1}{N-i}\sum_{j=i+1}^{N}
		{\varphi}_l(X_s^{i,N},X_s^{j,N})\)\]-\hat{\mathbb{E}}\[\psi_l\(\frac{1}{N-i}\sum_{j=i+1}^{N}
		{\varphi}_l(X_s^{i},X_s^{j})\)\]\Big|^2\\
		\le~&C(L)\hat{\mathbb{E}}[|X_s^{i,N}-X_s^{i}|^2]+C(L)\(\frac{1}{N-i}\sum_{j=i+1}^N\hat{\mathbb{E}}[|X_s^{j,N}-X_s^{j}|]\)^2.
	\end{aligned}
\end{equation}
This combined with \eqref{V-1} and \eqref{V-2} yields
\begin{equation}\label{V-4}
		e_{i}(t)
		\leq C(L,T,\bar\sigma)\Big\{\int_0^t\(e_{i}(s)+\(\frac{1}{m_i}\sum_{j=i+1}^N \sqrt{e_{j}(s)}\)^2+\frac{1}{m_i}\)ds\Big\},~t\in[0,T],~1\le{i}\le{N-1},
\end{equation}
where $m_i:=N-i$ and
\begin{equation*}
	\begin{aligned}
	e_{i}(t) := 
	\hat{\mathbb{E}}[\sup_{r \in [0,t]} |X_{r}^{i,N} - X_{r}^{i}|^{2}], ~ t \in [0,T], ~ 1 \leq i \leq N.
	\end{aligned}
\end{equation*}
On the other hand, by a $G$-SDEs standard estimate, we see that
\begin{equation}\label{V-5}
\sup_{t \in [0,T]} e_{N}(t) \le
C_{0},
\end{equation}
 for some constant $C_0>0$ only depending on $L,~T,~\bar{\sigma}.$
Let us define 
$$
D_{N}(t) := \max_{1 \leq i < N} (N-i) e_{i}(t), ~ t \in
[0,T].
$$
For $j < N$,  $\sqrt{e_j(s)} \leq \sqrt{D_N(s)}(N-j)^{-1/2}$. 
By using \eqref{V-5} and the elementary estimate $\sum_{k=1}^{m_i-1} k^{-1/2} \leq 2\sqrt{m_i}$ (with the empty sum interpreted as zero), we deduce that
$$
\begin{aligned}
	\frac{1}{m_i}\sum_{j=i+1}^{N}\sqrt{e_j(s)} \leq \frac{\sqrt{C_0}}{m_i} + \frac{\sqrt{D_N(s)}}{m_i}\sum_{k=1}^{m_i-1}k^{-1/2} 
	\leq \frac{\sqrt{C_0}}{m_i} + \frac{2\sqrt{D_N(s)}}{\sqrt{m_i}}.
\end{aligned}
$$
Consequently,
\begin{equation}\label{V-6}
	m_i\(\frac{1}{m_i}\sum_{j=i+1}^{N}\sqrt{e_j(s)}\)^2 \leq \frac{2C_0}{m_i} + 8D_N(s) \leq 2C_0 + 8D_N(s),~s\in[0,T].
\end{equation}
Combining \eqref{V-4} with \eqref{V-6}, we obtain
$$
(N-i)e_i(t) \leq C(L,T,\bar\sigma) \int_0^t\{1 + D_N(s)\}ds,~t\in[0,T].
$$
Taking the maximum over $1 \leq i < N$, we obtain
$$
D_N(t) \leq C\int_0^t\{1 + D_N(s)\}ds,~t\in[0,T].
$$
Gronwall's inequality implies that $D_N(t) \leq C(L, T, \bar{\sigma})$, $t\in[0,T]$. 
This together with \eqref{V-4} and \eqref{V-6} implies that
\begin{equation}\label{V-7}
\begin{aligned}
	e_{i}(t)
	&\leq C(L,T,\bar\sigma)\Big\{\int_0^t\(e_{i}(s)+\frac{1}{m_i}\)ds\Big\},~t\in[0,T],~1\le{i}\le{N-1}.
\end{aligned}
\end{equation}
Finally, by using \eqref{V-7} and Gronwall's inequality, we obtain \eqref{rate5}.
This completes the proof.
\end{proof}

\begin{remark}\label{re4-4}\rm
(i) In the proof of Theorem \ref{th4-3}, in order to ensure that the constant $C(L,T,\bar\sigma)$ in \eqref{z-independent} is independent of $z$,
            we use the boundedness of  ${\varphi}_l$, $l=1,2,3.$

(ii) Different from the previous convergence case, it follows from \eqref{rate5} that the convergence rate depends on  $i$ in Theorem \ref{th4-3}. This is related to the fact that the definition of the independence in Peng's sense is not symmetric.
\end{remark}

%\end{CJK*}

\end{document}